\documentclass[11pt,a4paper]{article}
\usepackage[margin=26mm,top=25mm,bottom=26mm]{geometry}
\usepackage{lmodern}
\usepackage{amsmath,amssymb,amsthm}
\usepackage[expansion=false]{microtype}
\usepackage[title,titletoc]{appendix}
\usepackage{aliascnt}
\usepackage{xcolor,hyperref}

\hypersetup{colorlinks=true,linkcolor=blue,citecolor=blue,urlcolor=blue,
	pdftitle={On Berger's conjecture},bookmarksnumbered=true}

\newcommand{\Z}{\mathbf Z}
\newcommand{\Q}{\mathbf Q}
\newcommand{\F}{\mathbf F}
\newcommand{\C}{\mathbf C_K}
\newcommand{\R}{\mathcal R}
\newcommand{\E}{\mathcal E}
\newcommand{\cA}{\mathcal A}
\newcommand{\cO}{\mathcal O}
\newcommand{\cM}{\mathcal M}
\newcommand{\Wr}{\mathcal W}
\newcommand{\Gal}{\operatorname{Gal}}
\newcommand{\GL}{\operatorname{GL}}
\newcommand{\Frac}{\operatorname{Frac}}
\newcommand{\FrR}{\Frac\R}
\newcommand{\Inv}[2]{(\Frac\R_{#1})^{#2=1}}
\newcommand{\Nm}{\operatorname{N}}
\newcommand{\Tr}{\operatorname{Tr}}
\newcommand{\ord}{\operatorname{ord}}
\newcommand{\wideg}{\operatorname{wideg}}
\newcommand{\Ainf}{\mathbf A_{\mathrm{inf}}}
\newcommand{\tA}{\widetilde{\mathbf A}}
\newcommand{\tE}{\widetilde{\mathbf E}}
\newcommand{\vflat}{v_{\tE}}
\newcommand{\Cp}{\mathbf C_p}
\newcommand{\vp}{v_p}
\newcommand{\ph}{\varphi}
\newcommand{\Kac}{K_{\mathrm{ac}}}
\newcommand{\Kcyc}{K_{\mathrm{cyc}}}
\newcommand{\vL}{v_L}
\newcommand{\vac}{v_{\mathrm{ac}}}
\newcommand{\vcyc}{v_{\mathrm{cyc}}}
\newcommand{\tLT}{t_{\rm LT}}

\newtheorem{main}{Theorem}

\newtheorem{theorem}{Theorem}[section]

\newaliascnt{lemma}{theorem}
\newtheorem{lemma}[lemma]{Lemma}
\aliascntresetthe{lemma}

\newaliascnt{prop}{theorem}
\newtheorem{prop}[prop]{Proposition}
\aliascntresetthe{prop}

\newaliascnt{cor}{theorem}
\newtheorem{cor}[cor]{Corollary}
\aliascntresetthe{cor}

\newtheorem*{conj}{Conjecture}

\theoremstyle{definition}

\newaliascnt{remark}{theorem}
\newtheorem{remark}[remark]{Remark}
\aliascntresetthe{remark}

\newtheorem*{shortremark}{Remark}

\newaliascnt{example}{theorem}
\newtheorem{example}[example]{Example}
\aliascntresetthe{example}

\numberwithin{equation}{section}

\allowdisplaybreaks[1]
\hypersetup{bookmarksdepth=2,linktoc=all}
\title{On Berger's conjecture}
\author{Xiangsheng Wei}
\date{December 28, 2026}

\begin{document}
\maketitle
\thispagestyle{empty}

\begin{abstract}
Let $k$ be a perfect field of characteristic $p$, let $K$ be a finite
totally ramified extension of $W(k)[1/p]$, and let $\R_K$ be the Robba ring
over $K$. For an overconvergent substitution $s$, let $\ph_s$ denote the map $f\mapsto f\circ s$.
Berger conjectured that $(\Frac\R_K)^{\ph_s=1}=K$ for every such $s$. We show that
$(\Frac\R_K)^{\ph_s=1}$ is either
$K$ or a rational function field in one variable over $K$. We then construct a
Frobenius lift $s(T)=T^p+p\,\omega(T)/T$ over $\Q_p$
and a meromorphic function $h$ on the open unit disk such that
$\ph_s(h)=\frac{1}{ph}$, and we show that
$(\Frac\R_K)^{\ph_s=1}=K(h+\frac{1}{ph})$ for this $s$, which gives a counterexample
to the conjecture. We also interpret $h$ as a quotient of Lubin--Tate periods over the
unramified quadratic extension of $\Q_p$. For odd $p$ this leads to an
overconvergent lift of the field of norms of the anticyclotomic
$\Z_p$-extension.

On the other hand, we prove Berger's conjecture in the case where $s$ is a rational
function, and we give some applications of this positive result.
\end{abstract}
\medskip
\tableofcontents

\section{Introduction}

\subsection{Berger's conjecture}
We follow the notation of Berger \cite[Introduction]{B}.
Fix a prime $p$ and a perfect field $k$ of characteristic $p$. Put
$K_0=W(k)[1/p]$ and let $K/K_0$ be a finite totally ramified extension.
We write $\cO_K$ for the ring of integers of $K$ and
$\mathfrak m_K=(\pi_K)$ for its maximal ideal.
Let $\C=\widehat{\overline K}$ be the completion of an algebraic closure
of $K$ for the extension of the $p$-adic absolute value, normalized by
$|x|=p^{-v_p(x)}$ with $v_p(p)=1$. If $K$ is finite over $\Q_p$, we identify
$\C$ with $\Cp$.

Let us first recall the rings that appear in the conjecture. For an interval
$I\subset[0,1)$ we put, as in \cite[\S1]{B},
\[
             \cA(I)=\{x\in\C:|x|\in I\}.
\]
For simplicity of notation, we often omit the outer parentheses. Thus $\cA[0,1)$ is the open unit disk,
$\cA(r,1)$ is an open annulus and $\cA[a,b]$ is a closed annulus.
The annuli $\cA(r,1)$ with $0<r<1$ are called \emph{outer annuli}.
The \emph{Robba ring} $\R_K$ consists of the Laurent series $f=\sum_{i\in\Z}f_iT^i$
with $f_i\in K$ that converge on some outer annulus, and
$\R_K^+$ is the ring of power series over $K$ that converge on
the open unit disk $\cA[0,1)$. Let $\cO_{\E_K}$ be the $\pi_K$-adic completion of
$\cO_K[[T]][1/T]$ and put
\[
 \E_K=\cO_{\E_K}[1/\pi_K],\qquad
 \E_K^\dagger=\E_K\cap\R_K,\qquad
 \cO_{\E_K}^\dagger=\cO_{\E_K}\cap\R_K .
\]
Thus $\E_K^\dagger$ is the field of bounded elements of $\R_K$, and its
valuation ring $\cO_{\E_K}^\dagger$ consists of the series in $\R_K$ with
coefficients in $\cO_K$. The residue field of $\cO_{\E_K}^\dagger$ is
$k((T))$.

We can now introduce the maps we are interested in. An \emph{overconvergent substitution}
is a series $s\in\cO_{\E_K}^\dagger$ whose reduction satisfies
$0\ne\bar s\in T^2k[[T]]$. Its Weierstrass degree is
\[
             d=\wideg(s)=\ord_T(\bar s)\ge2.
\]
The map $\ph_s\colon f\mapsto f\circ s$ is an injective $K$-algebra
endomorphism of $\R_K$ \cite[Prop.~2.2]{B}, and it extends to $\FrR_K$.
For $\mu\in\FrR_K$ we put
\[
 (\FrR_K)^{\ph_s=\mu}=\{f\in\FrR_K:\ph_s(f)=\mu f\},\qquad
 \R_K^{\ph_s=\mu}=\R_K\cap(\FrR_K)^{\ph_s=\mu}.
\]
Extending the terminology of \cite[\S3]{B}, we say that $\mu$ is an \emph{eigenvalue} of $\ph_s$ if
there is a nonzero
$f\in\FrR_K$ with $\ph_s(f)=\mu f$. In this case $f$ is called an \emph{eigenvector} of $\ph_s$ for
the eigenvalue $\mu$, and the $K$-vector space $(\FrR_K)^{\ph_s=\mu}$ is called the
\emph{eigenspace} of $\mu$. This is a slight abuse of language, since $\mu$ need not be constant,
while $\ph_s$ is linear over $K$ but only semilinear over $\FrR_K$. In particular $1$ is an
eigenvalue of $\ph_s$, and its eigenspace $\Inv{K}{\ph_s}$ is a field containing $K$.

The most important examples are the lifts of Frobenius maps. Following
\cite[\S2]{B}, we call $s$ a \emph{Frobenius lift} if
$\bar s=T^q$ for some power $q>1$ of $p$. The induced map on $k((T))$
sends $\sum b_iT^i$ to $\sum b_i T^{qi}$ and fixes $k$ pointwise, so it agrees
with the $q$-power Frobenius precisely when $k\subseteq\F_q$. More generally, a
\emph{$p$-power lift} in the sense of \cite[\S3]{B} is only required to
satisfy $\bar s\in k[[T^p]]$.

Such substitutions arise naturally in the theory of $(\ph,\Gamma)$-modules. In the
cyclotomic theory over $\Q_p$, the Frobenius
$\ph$ and the elements $g\in\Gamma=\Gal(\Q_p(\mu_{p^\infty})/\Q_p)$ act on the Robba ring by
\[
   \ph(T)=(1+T)^p-1,\qquad g(T)=(1+T)^{\chi_{\rm cyc}(g)}-1,
\]
where $\chi_{\rm cyc}$ is the cyclotomic character. More generally, let $K$ be
a finite extension of $\Q_p$ with residue field of cardinality $q$, let
$K_\infty/K$ be an infinite totally ramified Galois $p$-adic Lie extension with group
$\Gamma=\Gal(K_\infty/K)$, and let $X_K(K_\infty)$ be its field of norms.
Following \cite[\S1]{B14}, one says that the action of $\Gamma$ is \emph{liftable} if
there are series $\{F_g\}_{g\in\Gamma}$ and $P$ in $\cO_{\E_K}$ and a
uniformizer $x$ of $X_K(K_\infty)$ with
\[
  \bar F_g(x)=g(x),\qquad \bar P(x)=x^q,\qquad F_g\circ P=P\circ F_g,\qquad
  F_g\circ F_{g'}=F_{g'g}.
\]
If in addition $P$ is overconvergent, then these data are called an \emph{overconvergent
lift of the field of norms} \cite[\S5]{P}\footnote{Both references allow coefficients in $\cO_E$
for a finite extension $E/\Q_p$ with the same residue field as $K$. We only
need $E=K$.}. In this case, $P$ is an overconvergent substitution, and one obtains
$(\ph_q,\Gamma)$-modules with $\ph_q(T)=P(T)$ and $g(T)=F_g(T)$.

We now return to an arbitrary overconvergent substitution $s$. Berger proved that
$\R_K^{\ph_s=1}=K$ \cite[Prop.~3.4]{B}, that is, every eigenvector of $\ph_s$ in $\R_K$ for the
eigenvalue $1$ is constant. An element of $\FrR_K$, however, may have infinitely many poles,
accumulating at the outer boundary $|T|=1$. For the eigenspace of $1$ in this larger field
Berger proposed the following:

\begin{conj}[{\cite[Conj.~3.1]{B}}]
For every overconvergent substitution $s$, one has
\[ \Inv{K}{\ph_s}=K. \]
\end{conj}

He proved the conjecture for substitutions of finite height, that is,
for $s\in T\cO_K[[T]]$ \cite[Th.~6.8]{B}, generalizing results of Kedlaya,
Colmez and others. He also showed that, for a given $s$,
the conjecture is equivalent to the bound $\dim_K\R_K^{\ph_s=\mu}\le1$ for every
eigenvalue $\mu\in\R_K$, and he bounded these dimensions for $p$-power lifts and
$\mu\in\cO_{\E_K}^\dagger$ \cite[Props.~3.2 and 3.5]{B}.
Finally, for substitutions of finite height he proposed a convergence
criterion at the largest absolute value $\rho(s)$ of a zero of $s$ in
$\cA[0,1)$ \cite[Conj.~8.1]{B}, and proved it for $s=(1+T)^p-1$
\cite[Prop.~8.2]{B}. The precise statement will be recalled in
Theorem~\ref{main:C}.

\subsection{Main results}
Our first result is a counterexample to the conjecture.

\begin{main}\label{main:A}
There exist $\omega=\sum_{i\in\Z}\omega_iT^i\in\cO_{\E_{\Q_p}}^\dagger$
with $\omega_0\in\Z_p^\times$ and $\Phi_0,\Phi_1\in\R_{\Q_p}^+$ such that
$h=\Phi_0/\Phi_1$ has a simple pole at the origin and satisfies $\ph_s(h)=\frac{1}{ph}$
for $s=T^p+p\omega/T$. For any $n\ge1$,
\[
   \Inv{K}{\ph_s^{n}}=
   \begin{cases}
       K(h) &\text{if $n$ is even},\\
       K\bigl(h+\frac{1}{ph}\bigr) &\text{if $n$ is odd}.
   \end{cases}
\]
In particular $\Inv{K}{\ph_s}\supsetneq K$. Put $r_0=|p|^{p/(p+1)}$. The series $s$
converges on $\cA(r_0,1)$ and admits no meromorphic continuation to an
annulus containing the circle $|T|=r_0$ in its interior.
\end{main}

The construction is given in Section~\ref{sec:counter}, and it starts with the matrices
\begin{equation}\label{eq:matrices}
  A(T)=\begin{pmatrix}T&p\\1&0\end{pmatrix},\qquad J=A(0),\qquad
  M(T)=\lim_{n\to\infty} A(T)A(T^p)\cdots A(T^{p^{n-1}})J^{-n}.
\end{equation}
The limit exists and is analytic on $\cA[0,1)$, and it satisfies
$M(T)J=A(T)M(T^p)$. The entries $\Phi_0$ and $\Phi_1$ of the first row of $M(T)$ are the homogeneous
coordinates of the Gross--Hopkins period map in height two, see Remark~\ref{rem:GH}, so that
$h=\Phi_0/\Phi_1$ is this map in an affine coordinate. Now the relation
$\ph_s(h)=\frac{1}{ph}$ means that
the first rows of $M(T)J$ and $M(s(T))$ are proportional. For $s=T^p+p\omega/T$ this condition turns
into a fixed point
equation for $\omega$, which we solve by a
contraction on the unit ball of the ring of analytic functions on each
closed annulus $\cA[a,b]\subset\cA(r_0,1)$.

Although the conjecture is false in general, the eigenspace of $\ph_s$ for the eigenvalue $1$
is always a field of a very simple kind. This is the content of our second result:

\begin{main}\label{main:B}
Let $s$ be an overconvergent substitution over $K$. Then
$\Inv{K}{\ph_s}$ is either $K$ or a rational function field in one
variable over $K$. There exists an integer $N\ge1$ such that
\[
  \bigcup_{n\ge1}\Inv{K}{\ph_s^n}=\Inv{K}{\ph_s^N},
  \qquad
  \Inv{K}{\ph_s^n}=\Inv{K}{\ph_s^{\gcd(n,N)}}\quad(n\ge1).
\]
The field $\Inv{K}{\ph_s^N}$ is a cyclic extension of
$\Inv{K}{\ph_s}$ of degree $N$. Its Galois group is generated by
the restriction of $\ph_s$. If $\Inv{K}{\ph_s}=K$, then $N=1$.
\end{main}

We next turn to substitutions for which the conjecture is true. Note that Berger's theorem
\cite[Th.~6.8]{B} extends to every overconvergent substitution
$s\in\cO_K[[T]]$, because such an $s$ has a fixed point $a\in\mathfrak m_K$ and
$s(T+a)-a$ is of finite height \cite[Rem.~4.1]{B}. The next theorem treats
rational functions, which may have poles in $\cA[0,1)$, and it also resolves Conjecture~8.1 of
\cite{B} affirmatively.

\begin{main}\label{main:C}
Let $s$ be an overconvergent substitution.
\begin{enumerate}
\item If $s$ is the Laurent expansion near $|T|=1$ of a rational
function in $K(T)$, then $\Inv{K}{\ph_s^{n}}=K$ for every $n\ge1$.
\item \textup{(Berger's Conjecture~8.1)} Let $s\in T\cO_K[[T]]$ and $f\in\R_K$.
If the Laurent series of $\ph_s(f)$ converges on $\cA[\rho(s),1)$,
then $f\in\R_K^+$.
\end{enumerate}
\end{main}

Part~(1) covers every Laurent polynomial $s\in T^q+\pi_K\cO_K[T,T^{-1}]$, where
$q>1$ is a power of $p$, for example $s=T^p+pT^{-1}$. It does not extend, however, to
substitutions that are only algebraic over $K(T)$, as we show in the
\hyperref[sec:counterex]{Appendix} by a second counterexample. Part~(2) will be
proved in a more precise
form, see Proposition~\ref{prop:largest}, which computes the growth of the
coefficients of $\ph_s(f)$ in negative degrees in terms of those of $f$.
As applications of part~(1), in Section~\ref{sec:applications} we give a class of nonrational
substitutions for which the conjecture holds, bound the dimension of spaces of solutions
of linear difference equations, and study the centralizer of $s$.

Finally, we relate our counterexample to Lubin--Tate theory. For this we specialize to
$K=\Q_{p^2}=W(\F_{p^2})[1/p]$, the unramified quadratic extension of $\Q_p$, and put $q=p^2$. We
write $G_E=\Gal(\overline{\Q}_p/E)$ for any algebraic extension $E/\Q_p$ in $\overline{\Q}_p$. Let
$\iota$ be the nontrivial element of $\Gal(K/\Q_p)$, let $\chi_{\rm LT}\colon G_K\to\cO_K^\times$
be the Lubin--Tate character attached to the uniformizer $p$, and let $L$ be the abelian extension
of $K$ cut out by the character $\eta=\chi_{\rm LT}/(\iota\circ\chi_{\rm LT})$. Then
$\chi_{\rm LT}$ identifies $\Gal(L/K)$ with $\cO_K^\times/\Z_p^\times$, and we write $g_\alpha$
for the element of $\Gal(L/K)$ corresponding to $\alpha$. The torsion subgroup $\Delta$ of
$\Gal(L/K)$ is cyclic of order $p+1$ for odd $p$ and of order six for $p=2$. Following the
notation of \cite[\S1, p.~5]{P}, we write $\Kac=L^\Delta$ for the anticyclotomic $\Z_p$-extension
of $K$.

In the next theorem, $s$ and $h$ are the functions constructed in Section~\ref{sec:counter}. Note
that Theorem~\ref{main:A} does not determine them, since it also holds, for instance, for
$u^{-1}\circ s\circ u$ and $h\circ u$ with $u=T+pT^2$, whereas part~(2) below depends on the
choice of the coordinate $T$.

\begin{main}\label{main:D}
Let $s$ and $h$ be as in Theorem~\ref{thm:invariant}, and let $K=\Q_{p^2}$.
\begin{enumerate}
\item There are power series $\gamma_\alpha\in T\cO_K[[T]]$, for
$\alpha\in\cO_K^\times/\Z_p^\times$, such that
\[
     \ph_q(T)=(s\circ s)(T)\qquad \text{and}\qquad g_\alpha(T)=\gamma_\alpha(T)
\]
define an overconvergent lift of the field of norms of $L/K$. Moreover
$\Inv{K}{\ph_q}=K(h)$.
\item Let $p$ be odd and put $X=T^{p+1}$. There are an overconvergent
substitution $S$ over $\Q_p$ and power series $G_\alpha\in X\cO_K[[X]]$ with
$S(T^{p+1})=s(T)^{p+1}$ and $G_\alpha(T^{p+1})=\gamma_\alpha(T)^{p+1}$. Then
$\ph_q(X)=(S\circ S)(X)$ and $g_\alpha(X)=G_\alpha(X)$ define an
overconvergent lift of the field of norms of $\Kac/K$, where $g_\alpha$ now
denotes the image in $\Gal(\Kac/K)$, and
\[
      \Inv{K}{\ph_q}=K(H), \qquad H(T^{p+1})=h(T)^{p+1}.
\]
\end{enumerate}
In particular, for odd $p$ the anticyclotomic $\Z_p$-extension of $\Q_{p^2}$ has an
overconvergent lift of the field of norms, and Berger's conjecture fails for
the corresponding $\ph_q$.
\end{main}

By contrast, Berger proved that the anticyclotomic extension has no lift
with $\ph_q(T)\in\cO_K[[T]]$ \cite[Cor.~4.8]{B14}. Negative powers of
the variable are therefore unavoidable here.

The function $h$ also has an interpretation in terms of $p$-adic periods.
Let $\tE=\Cp^\flat$ be the tilt of $\Cp$, put $\tA=W(\tE)$ and let
$\tA^\dagger\subset\tA$ be the subring of overconvergent Witt vectors.
As in \cite[\S3]{B14}, we write $\vL\in\tA$ for the image of $T$
under the embedding associated with the lift of Theorem~\ref{main:D}(1).
It satisfies $\ph(\vL)=s(\vL)$ for the Witt vector Frobenius $\ph$.
In Proposition~\ref{prop:period} we prove the following identity in the
fraction field of the Fargues--Fontaine ring $\mathbf B$,
\[
      h(\vL)=\frac{c}{\iota(c)}\cdot\frac{\tLT}{\ph(\tLT)}\qquad(c\in K^\times),
\]
where $\tLT$ is the Lubin--Tate period for $K$ and $p$. The quotient
$\tLT/\ph(\tLT)$ is fixed by $\ph_q=\ph^2$, and $G_K$ acts on it through
$\eta$. It is therefore fixed by $G_L$, and its $m$-th power is fixed by
$G_{\Kac}$ exactly when $|\Delta|$ divides $m$. We will also see that it does not lie in
$\Frac(\tA^\dagger)$. For $p=2$, Theorem~\ref{main:D} concerns only
the extension $L$.

\subsection{Methods}
We briefly describe the main ideas of the proofs. The construction for Theorem~\ref{main:A}
was explained above, so we begin with Theorem~\ref{main:B}. First let $f$ be an eigenvector of
$\ph_s$ for a constant eigenvalue. By means of a trace, the functional equation allows us to
extend $f$ to an annulus that depends only on $s$. An element of $\Inv{K}{\ph_s}$ without poles
on a suitable closed annulus $U$ is constant, and by counting principal parts on $U$ we see that
$\Inv{K}{\ph_s}$, if it is different from $K$, is the function field of a curve $C$ over $K$. We
then show that $C$ has genus zero. Indeed, a regular differential on $C$ can be written as
$a(T)\,\mathrm dT$ with $a\in\R_K$, and it does not change if we substitute $s(T)$ for $T$. It
follows that its residue
vanishes, so that it has a primitive in $\R_K$, and this primitive must be constant. Since $C$
also has a closed point of odd degree, it is a projective line. Finally, we apply this result to all
iterates
of $s$. After a finite extension of $K$, each of the fields $\Inv{K}{\ph_s^n}$ is generated by an
eigenvector of $\ph_s$ whose eigenvalue is a root of unity. The order of this root of unity is
bounded by the local degrees of a single nonconstant element of $\Inv{K}{\ph_s}$ on $U$, and this
implies that the fields stabilize.

For Theorem~\ref{main:C}(1), suppose that $f\in\Inv{K}{\ph_s}$ is not constant. The difficulty is
that $f$ is only defined on an outer annulus, while the poles of the rational function $s$ may
lie anywhere in the open unit disk. We compare the multiplicities with which $f$ takes its values
on the fibers of an iterate $s^{\circ n}$ over two different annuli. In this way we obtain a
factorization of the polynomial $Z-f$ on two disks that cover the projective line. The
factorization is unique, and by taking norms along $s$ we can therefore count the poles of $s$ in
the open unit disk. It turns out that there are none. Thus $s$ is a power series, and Berger's
theorem applies. Part~(2) follows from an elementary estimate. We multiply $\ph_s(f)$ by powers of
$s$ and
evaluate the result at a zero of $s$ of absolute value $\rho(s)$, and in this way we recover the
coefficients
of $f$ in negative degrees.

For Theorem~\ref{main:D}, we use the Gross--Hopkins period map
\cite{HG}. The zeros of $\Phi_0$ and $\Phi_1$ correspond to the quasi-canonical liftings,
whose fields of definition are described by Yu \cite{Yu}. We show that
$s$ maps the zeros of level $n+1$ to the zeros of level $n$, and that it commutes with the action
of $\cO_K^\times$ on the deformation disk up to the conjugation $\iota$. Thus the zeros give a
compatible system of uniformizers in the tower $L/K$. By means of Wintenberger's embedding of the
field of norms into the tilt
of $\Cp$ \cite{W}, in the form given by Cais and Davis \cite{CD}, this system defines the desired
parameter.

\subsection{Relation with work of Poyeton and Kedlaya}
For odd $p$, Poyeton relates overconvergent lifts of $\Z_p$-extensions to nontrivial locally
analytic vectors \cite[Th.~0.2]{P}, and his
Theorem~8.5 asserts that no such lift exists for the anticyclotomic tower. The explicit lift of
Theorem~\ref{main:D}(2) gives the opposite conclusion. Two points in the proof require attention.
First, the character $\eta$ is trivial on $G_L$ but not on $G_{\Kac}$. Second, on $L$ the function
used in the differentiation argument has double zeros. In Section~\ref{sec:poyeton} we explain
both points, and we exhibit a nonconstant vector in $(\tA^\dagger)^{G_{\Kac}}$ that is locally
analytic in the sense of \cite[Def.~2.2]{P}, where this notion is defined by an integral condition
on Mahler coefficients. This invalidates an input to the proof of \cite[Th.~9.2]{P}, but it does
not decide its conclusion.

We also comment on a conjecture of Kedlaya \cite[Conj.~12.13]{K}. It asserts that the module
$(\Lambda\otimes_{\Z_p}\tA^{\dagger,r})^{G_{K_\infty}}$ attached to a finite free
$\Z_p$-representation $\Lambda$ of $G_K$, where $\tA^{\dagger,r}$ is a ring of overconvergent Witt
vectors, is generated by its locally analytic vectors. Here one has to distinguish between locally
analytic and pro-analytic vectors of a Fr\'echet representation \cite[\S2]{Bmv}. In
Section~\ref{sec:kedlaya} we show that the conjecture fails if one uses locally analytic vectors
in the strict sense, already for a quadratic character and an extension $K_\infty$ contained in
the cyclotomic extension of $\Q_3$. Our example addresses neither the formulation in terms of
pro-analytic vectors nor the one in \cite[Conj.~3.10]{P}, which uses the integral condition
mentioned above.

\subsection{Organization}
Section~\ref{sec:prelim} recalls the facts we need from \cite{BPR}, \cite{B} and
\cite{La}. In Section~\ref{sec:counter} we construct the counterexample of
Theorem~\ref{main:A}. Section~\ref{sec:positive} is devoted to the proof of
Theorem~\ref{main:C} and its applications.
In Section~\ref{sec:structure} we prove Theorem~\ref{main:B}, and for the counterexample we
compute the fields $\Inv{K}{\ph_s^n}$ and the eigenspaces of the powers of $-s'$.
Section~\ref{sec:tower} contains the proof of Theorem~\ref{main:D}. In
Section~\ref{sec:periods} we identify $h$ with a quotient of Lubin--Tate periods and compare our
results with those of Poyeton and Kedlaya. Finally, the \hyperref[sec:counterex]{Appendix} gives
a counterexample for $p=3$ that is algebraic over $K(T)$.

\section{Preliminaries}\label{sec:prelim}

In this section we recall the facts that we need on the Robba ring and on overconvergent
substitutions. Most of them can be found in \cite[\S\S1--2]{B} and go back to Lazard \cite{La}.

\subsection{The rings}
For an interval $I\subset[0,1)$ let $\R_K^I$ be the ring of Laurent series
$f=\sum_i f_iT^i$ with $f_i\in K$ such that
\[
       |f_i|\rho^i\longrightarrow0\quad(i\to\pm\infty)
       \qquad\text{for every real }\rho\in I,\ \rho>0 ,
\]
where we also require $f_i=0$ for $i<0$ if $0\in I$. We then say that $f$ converges on the annulus
$\cA(I)$. If an end point $\rho>0$ of $I$ belongs to $I$ but not to $|\C^\times|=p^{\Q}$, this is
stronger than convergence at all points of $\cA(I)$, because the circle $|T|=\rho$ has no
$\C$-points. With this notation, we have
\[
 \R_K^+=\R_K^{[0,1)},\qquad
 \R_K=\bigcup_{0<r<1}\R_K^{[r,1)}.
\]
The reduction of an element of $\cO_{\E_K}$ is taken modulo $\mathfrak m_K$ and is denoted by a bar.

Let $f=\sum_i f_iT^i$ be a series over $\C$ that converges at a positive radius $\rho$. Its Gauss
norm $\|f\|_\rho=\max_i|f_i|\rho^i$ is defined for every real radius of convergence, and it is
multiplicative. For $\rho\in p^{\Q}$ we have $\|f\|_\rho=\sup_{|x|=\rho}|f(x)|$. For $f\ne0$, the
function $\log\|f\|_\rho$ is convex in $\log\rho$ \cite[(1.9)]{La}, \cite[\S1]{B}. A monomial
$f_jT^j$ is called \emph{strictly dominant} at $\rho$ if $|f_j|\rho^j>|f_i|\rho^i$ for all
$i\ne j$. By the theory of Newton polygons, the positive radii at which a nonzero series has no
strictly dominant monomial are exactly the absolute values of its nonzero zeros, and they form a
discrete subset of the interval of convergence. Finally, the norm
$|f|_1=\sup_i|f_i|=\lim_{\rho\to1}\|f\|_\rho$ is multiplicative on $\E_K^\dagger$.

A \emph{geometric point} will mean a point whose coordinate lies in $\overline K$. We regard a
meromorphic function $f$ as a map to $\mathbf P^1$. Its \emph{local degree} at a point $x$, that is, its
ramification index, is therefore the order of the zero of $f-f(x)$ at $x$ if $f(x)\ne\infty$, and
the order of the pole of $f$ at $x$ if $f(x)=\infty$. The local degree of a composition is the
product of the local degrees.

\begin{lemma}\label{lem:basic}
\begin{enumerate}
\item $K$ is algebraically closed in $\FrR_K$, and the kernel of the differential operator $\mathrm
d/\mathrm dT$ on
$\FrR_K$ is $K$.
\item Let $E/K$ be a finite extension. Then $\R_E=E\otimes_K\R_K$ and
$\FrR_E=E\otimes_K\FrR_K$. For every overconvergent substitution $s$ over $K$
we have $\Inv{E}{\ph_s}=E\otimes_K\Inv{K}{\ph_s}$.
\item On every closed annulus inside its domain, a nonzero element of $\FrR_K$
has finitely many zeros and poles, and they are algebraic over $K$.
\end{enumerate}
\end{lemma}

\begin{proof}
Assertion~(3) follows from \cite[Prop.~4]{La}, and we use it in the proof of~(1).

(1) Let $f=g_1/g_2$ with $g_1,g_2\in\R_K$ and $g_2\ne0$, and suppose that $f'=0$. By~(3) there is
a closed annulus of positive width on which $g_2$ has no zeros. There $f$ is given by a Laurent
series over $K$, and since $K$ has characteristic zero, $f'=0$ implies that all coefficients of
nonzero degree vanish. Thus there is $c\in K$ such that $g_1=cg_2$ on this annulus. By the
uniqueness of Laurent expansions this equality holds in $\R_K$, and therefore $f=c$. Now let
$f\in\FrR_K$ be algebraic over $K$, with minimal polynomial $P$. Then $P'(f)f'=0$ and $P'(f)\ne0$.
It follows that $f'=0$, so that $f\in K$ by what we have just proved.

(2) If we expand the coefficients of a series in a $K$-basis of $E$, we get
$\R_E=E\otimes_K\R_K$. The second equality is \cite[Rem.~1.9]{B}.
Since $\ph_s$ acts $E$-linearly on $E\otimes_K\FrR_K$, the last assertion follows by
taking the kernel of $\ph_s-1$.
\end{proof}

\subsection{Overconvergent substitutions}
From now on we use the rigid analytic structure on disks and annuli over $\C$.
In particular, connected components and coverings of affinoid domains
are understood in the rigid analytic sense. We also need annuli whose center is not
the origin. For $\beta\in\C$ and an interval $I\subset[0,\infty]$ we put
\[
   \cA_\beta(I)=\{x\in\mathbf P^1(\C):|x-\beta|\in I\},
\]
with the convention $|\infty-\beta|=\infty$. Thus $\cA_0(I)=\cA(I)$ in the
notation of the introduction, and
$\cA_\beta[a,b]$ is the closed annulus with center $\beta$ and radii $a\le b$.

For a closed annulus $U=\cA_\beta[a,b]$ with $\beta\in\C$ and
$a,b\in|\C^\times|$, $a\le b$, let $\cO(U)$ be the algebra of
Laurent series over $\C$ in $T-\beta$
converging on $U$, with the norm $\|f\|_U=\max(\|f\|_a,\|f\|_b)$. We write
$\cM(U)=\Frac\cO(U)$ for its field of meromorphic functions. We will often use the
\emph{identity theorem} \cite[Lemma~2.1.4]{Con}: if an analytic function on a disk or on an annulus
vanishes on a nonempty open subdomain, then it vanishes everywhere. The same is then true for
meromorphic functions.

We now describe the maps between closed annuli that will occur in this paper. Let
$U=\cA[a,b]$ with $a,b\in|\C^\times|$, and let $Y\in\cO(U)$ be a function of the form
\[
   Y=\beta+cT^j(1+w),\qquad \beta,c\in\C,\ c\ne0,\ j\in\Z\setminus\{0\},\
   w\in\cO(U),\ \|w\|_U<1 .
\]
In other words, the monomial of degree $j$ is strictly dominant in $Y-\beta$ at every radius
in $[a,b]$. In most applications, $Y$ will be the restriction to $U$ of an iterate
$s^{\circ n}$ of an overconvergent substitution $s$. For $x\in U$ we have $|w(x)|<1$, and
therefore
\[
   |Y(x)-\beta|=|c|\,|x|^j .
\]
Let $V=\cA_\beta(I)$, where $I$ is the closed interval with end points $|c|a^j$ and
$|c|b^j$. It follows that $x\mapsto Y(x)$ defines a morphism of affinoid spaces
$Y\colon U\to V$, which maps the circle $|x|=\rho$ into the circle with center $\beta$ and
radius $|c|\rho^j$. If we also write $Y$ for the coordinate on $V$, then the corresponding
homomorphism of affinoid algebras is the substitution
\[
   \cO(V)\longrightarrow\cO(U),\qquad
   f=\sum_if_i(Y-\beta)^i\longmapsto f\circ Y=\sum_if_i\,\bigl(cT^j(1+w)\bigr)^i .
\]
For $w=0$, the morphism $Y$ is the covering $x\mapsto\beta+cx^j$ of degree $|j|$, where $|j|$ is the
ordinary absolute value of the integer $j$. The next lemma says that the general case is a small
perturbation of this one. We include the short proof, since we will
need the explicit basis when we compute traces.

\begin{lemma}[{cf.~\cite[Prop.~2.2(2)]{BPR}}]\label{lem:finite}
The morphism $Y\colon U\to V$ is finite and flat of degree $|j|$. More precisely, the functions
$1,T,\ldots,T^{|j|-1}$ form a basis of $\cO(U)$ over $\cO(V)$. Moreover, we have
\begin{equation}\label{eq:isometry}
   \|f\circ Y\|_\rho=\|f\|_{|c|\rho^j}\qquad(f\in\cO(V),\ a\le\rho\le b),
\end{equation}
where the norm on the right is taken in the variable $Y-\beta$.
\end{lemma}

\begin{proof}
Let $\Lambda$ be the linear map on Laurent polynomials defined by
\[
  \Lambda(T^{i+jm})=T^i\left(\frac{Y-\beta}{c}\right)^m
       =T^{i+jm}(1+w)^m,\qquad 0\le i<|j|,\quad m\in\Z .
\]
By the binomial expansion we have $\|(1+w)^m-1\|_\rho\le\|w\|_\rho$, and it follows that
$\|\Lambda(g)-g\|_\rho\le\|w\|_\rho\|g\|_\rho$ for every radius $\rho\in[a,b]$. Since
$\|w\|_\rho<1$, this implies that $\|\Lambda(g)\|_\rho=\|g\|_\rho$, and that $\Lambda$ extends to a
bijective continuous map of the Banach space $\cO(U)$ to itself, whose inverse is given by the
geometric series.

Now let $0\le i<|j|$. We claim that $\Lambda$ maps the series in $\cO(U)$ with exponents in $i+j\Z$
bijectively onto $T^i\cO(V)$. Indeed, we have
$\Lambda(\sum_mg_mT^{i+jm})=T^i(f\circ Y)$ with $f=\sum_mg_mc^{-m}(Y-\beta)^m$, and $f$ converges on
$V$ exactly when $\sum_mg_mT^{i+jm}$ converges on $U$. Since $\cO(U)$ is the direct sum of the spaces of
series with exponents in $i+j\Z$, we get $\cO(U)=\bigoplus_{i}T^i\cO(V)$. For $i=0$, the same
computation gives $\|f\circ Y\|_\rho=\|\sum_mg_mT^{jm}\|_\rho=\|f\|_{|c|\rho^j}$. In particular
the substitution is injective, and the lemma follows.
\end{proof}

Let us note some consequences. Every point of $V$ has exactly $|j|$ preimages in $U$, counted with
multiplicity. The field $\cM(U)$ is an extension of $\cM(V)$ with the same basis, and its trace maps
$\cO(U)$ into $\cO(V)$. If $\beta$ and the coefficients of $Y$ lie in $K$, then the lemma also holds,
with the same proof, for Laurent series with coefficients in $K$. Finally, we can replace $U$ by a
smaller
closed annulus with center $0$ without changing the basis. It follows that the trace preserves the
field of
coefficients and commutes with the restriction to a smaller annulus.

We now turn to overconvergent substitutions. The next result shows that $s$ behaves like the
monomial $T^d$ near the boundary $|T|=1$.

\begin{lemma}[{\cite[Prop.~2.2]{B}}]\label{lem:subst}
Let $s$ be an overconvergent substitution of Weierstrass degree $d$. Then there is
$r_s\in(0,1)$ such that $s=cT^d(1+w)$ with $|c|=1$, $w\in\cO_{\E_K}^\dagger$
and $\|w\|_\rho<1$ for all $r_s\le\rho<1$. For $r_s\le r<1$, the following hold:
\begin{enumerate}
\item $|s(x)|=|x|^d\ge r$ whenever $r^{1/d}\le|x|<1$.
\item $\ph_s$ maps $\R_K^{[r,1)}$ into $\R_K^{[r^{1/d},1)}$, and
$\|\ph_s(f)\|_{r^{1/d}}=\|f\|_r$ for every $f\in\R_K^{[r,1)}$.
\item For $r\le a\le b<1$ with $a,b\in|\C^\times|$, the map $s$ sends
$\cA[a^{1/d},b^{1/d}]$ finitely and flatly, of degree $d$, onto
$\cA[a,b]$.
\end{enumerate}
Moreover, $\ph_s$ preserves $\cO_{\E_K}^\dagger$, and
$\overline{\ph_s(f)}=\bar f\circ\bar s$ for $f$ in this ring.
In particular, $s^{\circ n}$ is an overconvergent substitution of
Weierstrass degree $d^n$, and $\ph_s^n=\ph_{s^{\circ n}}$.
\end{lemma}

Here~(3) is Lemma~\ref{lem:finite} with $\beta=0$ and $j=d$. Let us also explain the assertion on
reductions. If we let $r$ tend to $1$ in~(2), we get $|\ph_s(f)|_1=|f|_1$ for
$f\in\cO_{\E_K}^\dagger$. Thus $\ph_s$ preserves $\cO_{\E_K}^\dagger$ and its maximal ideal. Since
$f_i\to0$ for $i\to-\infty$, we may therefore assume that $f=\sum_{i\ge-m}f_iT^i$ for some integer $m$.
Fix $\rho\in[r_s,1)$. The coefficient of $T^n$ in $s^i$ has absolute value at most $\rho^{di-n}$, which
tends to $0$ for $i\to\infty$. It follows that, modulo $\mathfrak m_K$, only finitely many $i$
contribute to the coefficient of $T^n$ in $\ph_s(f)=\sum_if_is^i$, and hence we can reduce this
sum term by term.

\section{A counterexample to Berger's conjecture}\label{sec:counter}

In this section we construct the substitution $s$ of Theorem~\ref{main:A} and a nonconstant
eigenvector of $\ph_s$ for the eigenvalue $1$. We first study the matrix $M(T)$ of
\eqref{eq:matrices} and the function $h$ defined by its first row. We then explain why one should look
for a Frobenius lift $s$ with $\ph_s(h)=\frac1{ph}$. In order to find it, we write
$s=T^p+p\omega/T$ and solve an equation for $\omega$. The main result is
Theorem~\ref{thm:invariant}. All series in the construction have coefficients
in $\Q_p$, and the inclusion $\R_{\Q_p}\hookrightarrow\R_K$ carries the identities
below to every coefficient field $K$ as in the introduction.

\subsection{The Gross--Hopkins period map}\label{sec:matrix}
Let $A(T)$, $J$ and $M(T)$ be as in \eqref{eq:matrices}. Thus
$M(T)=\lim_{n\to\infty}M_n(T)J^{-n}$ with
\[
 M_n(T)=A(T)A(T^p)\cdots A(T^{p^{n-1}}),\qquad M_0=I.
\]
The matrix $M(T)$ has a simple meaning in terms of $\ph$-modules over $\R_{\Q_p}^+$, where
$\ph(T)=T^p$. By the relation $M(T)J=A(T)M(T^p)$, it is the matrix of an isomorphism between the
constant $\ph$-module defined by $J=A(0)$ and the $\ph$-module defined by $A(T)$. The existence
of such an isomorphism is known as Dwork's trick, cf.\ \cite[Prop.~4.3]{KdJ}. We give a direct
proof, because we need the explicit limit. We write $E_{ij}$ for the matrix units.

\begin{lemma}\label{lem:matrix}
The limit $M(T)$ exists entrywise and is
analytic on $\cA[0,1)$. It satisfies
\begin{equation}\label{fe}
 \det M=1,\qquad M(0)=I,\qquad M'(0)=E_{12},\qquad M(T)J=A(T)M(T^p).
\end{equation}
\end{lemma}

\begin{proof}
Since $A(T)=J+TE_{11}$ and $E_{11}J^{-1}=E_{12}$, we have
$A(T)J^{-1}=I+TE_{12}$. It follows that
\[
 M_{n+1}(T)J^{-n-1}-M_n(T)J^{-n}=T^{p^n}M_n(T)E_{12}J^{-n}.
\]
Let $\rho<1$. On $\cA[0,\rho]$ the entries of $M_n$ have norm at most one, while
$J^{-n}$ has norm at most $p^{\lceil n/2\rceil}$ because $J^2=pI$. Thus the difference
above has norm at most $\rho^{p^n}p^{\lceil n/2\rceil}$, which tends
to zero as $n\to\infty$. This implies that the limit exists and is analytic on $\cA[0,1)$.

It remains to prove \eqref{fe}. We have $\det M_n=(-p)^n=\det J^n$, and therefore
$\det M=1$. Similarly, $M_n(0)=J^n$ gives $M(0)=I$. Since $p\ge2$, only the first
factor of $M_n$ contributes to the derivative at $0$. Hence
$M_n'(0)=E_{11}J^{n-1}$ for $n\ge1$, which implies that
$M'(0)=E_{11}J^{-1}=E_{12}$. Finally, from $M_{n+1}(T)=A(T)M_n(T^p)$ we get
\[
 M_{n+1}(T)J^{-n-1}\cdot J=A(T)\cdot M_n(T^p)J^{-n}.
\]
Letting $n\to\infty$, we obtain the functional equation, as desired.
\end{proof}

Let $(\Phi_0,\Phi_1)$ be the first row of $M$ and put $h=\Phi_0/\Phi_1$. If we compare the second rows
in the functional equation $M(T)J=A(T)M(T^p)$, we see that $M$ is determined by its first row, namely
\begin{equation*}
   M(T)=\begin{pmatrix}\Phi_0(T)&\Phi_1(T)\\ p^{-1}\Phi_1(T^p)&\Phi_0(T^p)\end{pmatrix}.
\end{equation*}
The functions $\Phi_0$ and $\Phi_1$ can be computed by a simple recursion. Indeed, put $a_{-1}=0$ and
$a_n(T)=(M_n(T))_{11}$ for $n\ge0$. From $M_{n+1}(T)=M_n(T)A(T^{p^n})$ we get
$(M_n)_{12}=pa_{n-1}$, and therefore
\begin{equation}\label{eq:recursion}
          a_0=1,\qquad a_{n+1}=T^{p^n}a_n+p\,a_{n-1}\quad(n\ge0).
\end{equation}
Since $J^{-2m}=p^{-m}I$, we obtain
\begin{equation}\label{eq:periodlimits}
          \Phi_0=\lim_{m\to\infty}p^{-m}a_{2m},\qquad
          \Phi_1=\lim_{m\to\infty}p^{-m}a_{2m+1}.
\end{equation}
For example, we have $a_1=T$, $a_2=T^{p+1}+p$ and $a_3=T^{p^2+p+1}+pT^{p^2}+pT$, and the two series
begin with
\[
   \Phi_0=1+\frac{T^{p+1}}p+\cdots,\qquad
   \Phi_1=T+T^{p^2}+\frac{T^{p^2+p+1}}p+\cdots .
\]
We also note that $a_n$ has coefficients in $\Z_p$, and that \eqref{eq:recursion} implies
\[
    a_n\equiv T^{\ell_n}\bmod p,\qquad\text{where }\ell_n=1+p+\cdots+p^{n-1}=\frac{p^n-1}{p-1} .
\]

\begin{remark}\label{rem:GH}
The functions $\Phi_0$ and $\Phi_1$ are well known. Indeed, put $b_j=p^{-j}a_j$. Then we have
$b_0=1$, $pb_1=T$ and
$pb_j=T^{p^{j-1}}b_{j-1}+b_{j-2}$ for $j\ge2$, which
is Hazewinkel's recursion for the coefficients of the logarithm of the
$p$-typical formal group with parameters $v_1=T$, $v_2=1$ and $v_i=0$ for $i>2$.
In the normalization of \cite[\S11, pp.~310--311]{Yu}, it follows that the map
\[
          [\Phi_0:\Phi_1]\colon\cA[0,1)\longrightarrow\mathbf P^1
\]
is the Gross--Hopkins period map in height two for the field $\Q_p$ and the uniformizer $p$.
More precisely, we have
$\Phi_0=\lim_m p^m b_{2m}$ and $\Phi_1=\lim_m p^{m+1}b_{2m+1}$. An explicit formula for all
coefficients of $\Phi_0$ and $\Phi_1$ can be found in \cite[Lemma~8 and Prop.~8]{Yu}.
Thus $h$ is the period map in an affine coordinate, and we call $\Phi_0$ and $\Phi_1$ the
\emph{Gross--Hopkins periods}. We will use this identification in Section~\ref{sec:tower}.
\end{remark}

The period map is \'etale, cf.\ \cite[Prop.~9]{Yu}. In our situation this follows from an explicit
formula for the Wronskian of the two periods, which we will need again later.

\begin{lemma}\label{lem:Wronskian}
The Wronskian $\Wr=\Phi_0\Phi_1'-\Phi_0'\Phi_1$ is given by
\begin{equation}\label{Wunit}
       \Wr=\sum_{j\ge0}(-1)^jT^{p^j-1}a_j(T)^2\in1+T\Z_p[[T]],
\end{equation}
and its reduction is $\Theta:=\sum_{n\ge0}(-1)^nT^{(p+1)\ell_n}$. In particular
$\Wr$ has no zero in $\cA[0,1)$, $h'=-\Wr/\Phi_1^2$ and $(1/h)'=\Wr/\Phi_0^2$, so that
$h\colon\cA[0,1)\to\mathbf P^1$ is \'etale. In other words, $h$ has local degree one at every
point of $\cA[0,1)$.
\end{lemma}

\begin{proof}
We compute the $(1,2)$-entry of $M'M^{-1}$ in two ways. On the one hand, since $\det M=1$, the
inverse of $M$ is its adjugate, and therefore this entry is equal to
$\Phi_0\Phi_1'-\Phi_0'\Phi_1=\Wr$. On the other hand, $M'M^{-1}$ is the limit of
\[
 M_n'M_n^{-1}=\sum_{j<n}M_j\Bigl(\tfrac{\mathrm d}{\mathrm dT}A(T^{p^j})\Bigr)
            A(T^{p^j})^{-1}M_j^{-1}
            =\sum_{j<n}p^jT^{p^j-1}M_jE_{12}M_j^{-1},
\]
where we used $A'(T)=E_{11}$ and $E_{11}A(T)^{-1}=E_{12}$. The $(1,2)$-entry
of $M_jE_{12}M_j^{-1}$ is $(M_j)_{11}(M_j^{-1})_{22}=a_j^2/(-p)^j$. This proves
the formula \eqref{Wunit}. In this formula the term for $j=0$ is $1$, and all the others are
divisible by $T$, which implies that $\Wr\in1+T\Z_p[[T]]$. To compute the reduction, we recall
that $a_j\equiv T^{\ell_j}$ modulo $p$. Since $p^j-1+2\ell_j=(p+1)\ell_j$, it follows that
$\Wr$ reduces to $\Theta$.

We can now deduce the remaining assertions. Since $\Wr$ is a unit in $\Z_p[[T]]$, it has no
zero in $\cA[0,1)$. The formulas
for $h'$ and $(1/h)'$ are clear. Moreover, the functions $\Phi_0$ and
$\Phi_1$ have no common zero because $\det M=1$. Therefore, at every point of $\cA[0,1)$, one
of the functions $h$ and $1/h$ is analytic with nonzero derivative. This means that $h$ has
local degree one there, as desired.
\end{proof}

\subsection{\texorpdfstring{The functional equation of $h$}{The functional equation of h}}
We can now explain how the relation $\ph_s(h)=\frac1{ph}$ arises. By the formula for $M(T)$ above, the
identity $\det M=1$ says that
$\Phi_0(T)\Phi_0(T^p)-p^{-1}\Phi_1(T)\Phi_1(T^p)=1$. Dividing by $\Phi_0(T)\Phi_1(T^p)$, we get
\[
       h(T^p)=\frac1{p\,h(T)}+\frac1{\Phi_0(T)\,\Phi_1(T^p)} .
\]
Thus the substitution $T\mapsto T^p$ sends $h$ to $\frac1{ph}$ up to an explicit error term. The
idea is to
remove this error term by a small change of $T^p$. In other words, we look for a Frobenius lift $s$
such that $\ph_s(h)=\frac1{ph}$ holds exactly. In this case $\ph_s$ exchanges $h$ and $\frac1{ph}$, and
it follows that $h+\frac1{ph}$ is an eigenvector of $\ph_s$ for the eigenvalue $1$.

Let us see to first order how $T^p$ has to be changed. Since $h'=-\Wr/\Phi_1^2$ by
Lemma~\ref{lem:Wronskian}, we have to add approximately
$\Phi_1(T^p)/\bigl(\Wr(T^p)\,\Phi_0(T)\bigr)$. Now the first row
of $M(T)J=A(T)M(T^p)$ gives $p\,\Phi_0(T)=T\,\Phi_1(T^p)+p\,\Phi_0(T^{p^2})$, and near the boundary
$|T|=1$ the last
term has smaller Gauss norm than the left side. It follows that the correction is $p/T$ times a
function of Gauss norm one. We will
therefore look for a solution of the form $s=T^p+p\omega/T$.

\subsection{\texorpdfstring{The equation for $\omega$}{The equation for omega}}\label{sec:branch}
Put $Y=T^p+p\omega/T$, where $\omega$ is an undetermined function
of norm at most one, and set
\[
    B(T,\omega)=\Phi_0(T)\Phi_0(Y)-p^{-1}\Phi_1(T)\Phi_1(Y) .
\]
Since $\Phi_0$ and $\Phi_1$ have no common zero, the equation $B(T,\omega)=0$ is equivalent to
$h(Y)=\frac1{p\,h(T)}$. To solve it, we first write $B(T,\omega)$ as an explicit series.

\begin{lemma}\label{lem:tele}
For $T,Y\in\cA[0,1)$ with $T\ne0$ we have
\begin{equation}\label{tele}
 B(T,\omega)=1-\omega+\sum_{n\ge1}B_n,\qquad
 B_n=(-1)^{n+1}a_{n+1}(T)\,a_n(Y)\,\frac{Y^{p^n}-T^{p^{n+1}}}{p^{n+1}} .
\end{equation}
\end{lemma}

\begin{proof}
We write $B(T,\omega)$ as the limit of a sequence whose successive differences are the $B_n$. For
$n\ge0$ put
\[
     D_n=(-p)^{-n}\bigl(a_n(T)a_n(Y)-a_{n+1}(T)a_{n-1}(Y)\bigr).
\]
Then $D_0=1$ because $a_{-1}=0$, and \eqref{eq:periodlimits} implies that $D_{2m}$ tends to
$B(T,\omega)$ as $m\to\infty$. We define $B_0$ by the same formula as $B_n$ for $n\ge1$, and we claim
that $D_{n+1}-D_n=B_n$ for all $n\ge0$. Indeed, by \eqref{eq:recursion} we have
$a_{n+1}(Y)=Y^{p^n}a_n(Y)+p\,a_{n-1}(Y)$ and $a_{n+2}(T)=T^{p^{n+1}}a_{n+1}(T)+p\,a_n(T)$. It
follows that
\begin{multline*}
   a_{n+1}(T)a_{n+1}(Y)-a_{n+2}(T)a_n(Y)\\
     =a_{n+1}(T)a_n(Y)\bigl(Y^{p^n}-T^{p^{n+1}}\bigr)
        -p\,\bigl(a_n(T)a_n(Y)-a_{n+1}(T)a_{n-1}(Y)\bigr),
\end{multline*}
and dividing by $(-p)^{n+1}$ we obtain the claim.

Now $B_0=-T(Y-T^p)/p=-\omega$. Moreover, $B_n$ tends to zero as $n\to\infty$, since $|T|<1$ and
$|Y|<1$. Therefore we have $B(T,\omega)=1+\sum_{n\ge0}B_n$, as desired.
\end{proof}

Recall that $r_0=|p|^{p/(p+1)}$. We now show that the equation $B(T,\omega)=0$ has a unique
solution on every closed annulus inside $\cA(r_0,1)$.

\begin{prop}\label{prop:branch}
Let $U=\cA[a,b]$ with $r_0<a\le b<1$ and
$a,b\in|\C^\times|$. The equation $B(T,\omega)=0$ has a unique
solution $\omega\in\cO(U)$ with $\|\omega\|_U\le1$. It satisfies
$\|\omega-1\|_U<1$.
\end{prop}

\begin{proof}
We rewrite the equation as a fixed point equation and solve it by a contraction. If
$\omega\in\cO(U)$ satisfies $\|\omega\|_U\le1$, then we have
$\|Y\|_U\le\max(b^p,|p|/a)<1$, so that Lemma~\ref{lem:tele} applies. By \eqref{tele}, the
equation $B(T,\omega)=0$ is therefore equivalent to
\[
      \omega=\Psi(\omega),\qquad \Psi(\omega)=1+\sum_{n\ge1}B_n(T,\omega).
\]
We want to estimate the terms $B_n$ uniformly in $\omega$. For this purpose we regard $\omega$
for the moment as an indeterminate, so that $B_n$ becomes a polynomial in $T$, $T^{-1}$ and
$\omega$ over $\Q_p$, and we write $\|\cdot\|_\rho$ for the Gauss norm with $\|T\|_\rho=\rho$ and
$\|\omega\|_\rho=1$. We claim that there is a constant $c_U<1$ such that $\|B_n\|_\rho\le c_U$
for all $n\ge1$ and all $\rho\in[a,b]$, and that $\|B_n\|_\rho$ tends to zero uniformly in
$\rho$ as $n\to\infty$.

Let us first show that the claim implies the proposition. By the claim, the series
$\Psi(\omega)$ converges for every $\omega$ in the closed unit ball of $\cO(U)$, and it
satisfies $\|\Psi(\omega)-1\|_U\le c_U$. If $\omega$ and $\omega'$ are two elements of this
ball, then we have $\|\omega^j-(\omega')^j\|_U\le\|\omega-\omega'\|_U$ for all $j\ge1$, which
implies that
\[
 \|\Psi(\omega)-\Psi(\omega')\|_U\le c_U\|\omega-\omega'\|_U.
\]
Thus $\Psi$ is a contraction of the closed unit ball of $\cO(U)$. Since $\cO(U)$ is complete,
it follows that $\Psi$ has a unique fixed point $\omega$ in this ball. Moreover, we have
$\|\omega-1\|_U=\|\Psi(\omega)-1\|_U\le c_U<1$, as desired.

It remains to prove the claim. All radii $\rho\in[a,b]$ lie strictly between $r_0$ and $1$, and
$\log\|B_n\|_\rho$ is a convex function of $\log\rho$. It therefore suffices to estimate $B_n$ at
the two
radii $1$ and $r_0$ and to interpolate.

At the radius $1$ we have $\|B_n\|_1\le1$, that is, the coefficients of $B_n$ are
integral. This is clear for $a_{n+1}(T)$ and $a_n(Y)$. For the last factor in \eqref{tele} we
use that $Y\equiv T^p$ modulo $p$, which implies that $Y^{p^n}\equiv T^{p^{n+1}}$ modulo
$p^{n+1}$.

We next consider the radius $r_0=|p|^{p/(p+1)}$. Here $T^p$ has norm $|p|^{p^2/(p+1)}$ and
$p\omega/T$ has norm $|p|^{1/(p+1)}$, and therefore $\|Y\|_{r_0}=|p|^{1/(p+1)}$. We claim that
\begin{equation}\label{pairweights}
 \|a_n(T)\|_{r_0}\le|p|^{\frac n2},\qquad
 \|a_n(Y)\|_{r_0}\le|p|^{\frac n2-\frac{p-1}{2(p+1)}}\qquad(n\ge0) .
\end{equation}
Indeed, since $\frac p{p+1}\ge\frac12$, we have $\|T^{p^n}\|_{r_0}\le|p|^{1/2}$ for $n\ge0$ and
$\|Y^{p^n}\|_{r_0}\le|p|^{1/2}$ for $n\ge1$. Thus both inequalities follow from the recursion
\eqref{eq:recursion} by induction on $n$. The induction starts with $a_0=1$ and, for the second
inequality, also with $a_1(Y)=Y$, whose norm is
$|p|^{\frac1{p+1}}=|p|^{\frac12-\frac{p-1}{2(p+1)}}$.

Since we also have $\|Y^{p^n}-T^{p^{n+1}}\|_{r_0}\le|p|^{p^n/(p+1)}$, we can combine these
estimates and obtain
\begin{equation}\label{wtBn}
                \|B_n\|_{r_0}\le|p|^{(p^n-p)/(p+1)} .
\end{equation}

Now let $\rho=r_0^t$ with $0<t<1$. By convexity, the two estimates imply that
$\|B_n\|_\rho\le|p|^{t(p^n-p)/(p+1)}$. When $\rho$ runs through $[a,b]$, the parameter $t$ stays
in a compact subinterval of $(0,1)$. It follows that, for $n\ge2$, the norms $\|B_n\|_\rho$ are
bounded by a constant smaller than one and tend to zero uniformly in $\rho$.

For $n=1$ we need a more precise argument, because \eqref{wtBn} only gives $\|B_1\|_{r_0}\le1$.
Let us determine the monomials of norm one at the radius $r_0$ in
$B_1=(T^{p+1}+p)\,Y\,(Y^p-T^{p^2})/p^2$. Such a monomial can only occur if all the estimates
above are equalities. This means that it is the product of the term $p$ of
$a_2(T)=T^{p+1}+p$, the term $p\omega/T$ of $Y$ and the term $(p\omega/T)^p$ of $Y^p-T^{p^2}$,
divided by $p^2$. Thus the only such monomial is
\begin{equation}\label{innermonomial}
                    p^pT^{-p-1}\omega^{p+1},
\end{equation}
and its norm $(r_0/\rho)^{p+1}$ is smaller than one at every radius $\rho>r_0$. Any other monomial
of $B_1$ has norm at most one at the radius $1$ and norm smaller than one at the radius $r_0$, and
therefore norm smaller than one at every radius in between. Since $B_1$ has only finitely many
monomials, it follows that $\|B_1\|_\rho$ is bounded by a constant smaller than one for
$\rho\in[a,b]$. This proves the claim and hence the proposition.
\end{proof}

\subsection{An eigenvector for the eigenvalue 1}
The solutions on the different closed annuli fit together, and in this way we obtain the
substitution of Theorem~\ref{main:A} and a nonconstant eigenvector for the eigenvalue $1$.

\begin{theorem}\label{thm:invariant}
\begin{enumerate}
\item The solutions of Proposition~\ref{prop:branch} glue to a Laurent series
$\omega=\sum_i\omega_iT^i$ with coefficients in $\Z_p$ converging on
$\cA(r_0,1)$, with $\|\omega-1\|_\rho<1$ for all $r_0<\rho<1$ and with
$\omega_0\in\Z_p^\times$. Hence
\[
           s:=T^p+p\omega/T\in\cO_{\E_{\Q_p}}^\dagger
\]
is an overconvergent substitution with $\bar s=T^p$.
\item For $x\in\cA(r_0,1)$ we have $|s(x)|<1$, and
\begin{equation}\label{modulus}
          |s(x)|=\max\{|x|^p,\,|p|/|x|\}\qquad\text{if }|x|^{p+1}\ne|p| .
\end{equation}
\item There is a function $\lambda$, analytic on $\cA(r_0,1)$, with
$\lambda/T\in1+p\cO_{\E_{\Q_p}}^\dagger$ and $\|\lambda/T-1\|_\rho<1$ for all
$r_0<\rho<1$, such that
\begin{equation}\label{matrixrow}
     (\Phi_1,p\Phi_0)=\lambda\cdot(\Phi_0\circ s,\Phi_1\circ s) .
\end{equation}
In particular, $\ph_s(h)=\frac1{ph}$.
\item The functions $\Phi_0\Phi_1$ and $\Phi_1^2+p\Phi_0^2$ are analytic on
$\cA[0,1)$ and have no common zero. They are eigenvectors of $\ph_s$ for the
eigenvalue $\mu_0=p/\lambda^2\in\R_{\Q_p}$. The function
$h$ has a simple pole at the origin, and
\[
             h+\frac1{ph}=\frac{\Phi_1^2+p\Phi_0^2}{p\,\Phi_0\Phi_1}
\]
is a nonconstant element of $\Inv{K}{\ph_s}$.
\end{enumerate}
\end{theorem}

\begin{proof}
(1) By the uniqueness in Proposition~\ref{prop:branch}, the solutions on two closed
annuli agree on their intersection. Therefore they define a function $\omega$ on
$\cA(r_0,1)$. Its coefficients lie in $\Q_p$, because the iterates of
$\Psi$ starting at zero have coefficients in $\Q_p$ and converge
coefficientwise to $\omega$. We next show that they are integral. Since
$\|\omega\|_\rho\le1$ for all $r_0<\rho<1$, we have
$|\omega_i|\rho^i\le1$ for every $i$, and letting $\rho\to1$ we get $|\omega_i|\le1$.
Moreover, we have $|\omega_0-1|\le\|\omega-1\|_\rho<1$, which implies that
$\omega_0$ is a unit. Thus $\omega$ is an integral series that
converges on an outer annulus, that is, $\omega\in\cO_{\E_{\Q_p}}^\dagger$. The
remaining assertions are now clear.

(2) Let $|x|=\rho$ with $r_0<\rho<1$. Since $\|\omega-1\|_\rho<1$, we have
$|\omega(x)|=1$, and therefore $|p\omega(x)/x|=|p|/\rho$. Both this number and
$|x^p|=\rho^p$ are smaller than one, because
$|p|/\rho<|p|/r_0=|p|^{1/(p+1)}<1$. This implies that $|s(x)|<1$. If moreover
$\rho^{p+1}\ne|p|$, then the two numbers are different, and \eqref{modulus} follows.

(3) Put $Y=s(T)$ and
\[
     \lambda=\Phi_1(T)\Phi_0(Y^p)-\Phi_0(T)\Phi_1(Y^p),
\]
which is an analytic function on $\cA(r_0,1)$ by~(2). By construction we have $B(T,\omega)=0$, that is,
$p\,\Phi_0(T)\Phi_0(Y)=\Phi_1(T)\Phi_1(Y)$. Together with $\det M(Y)=1$, this gives
\[
   \lambda\,\Phi_0(Y)=\Phi_1(T)\bigl(\Phi_0(Y)\Phi_0(Y^p)-p^{-1}\Phi_1(Y)\Phi_1(Y^p)\bigr)=\Phi_1(T),
\]
and in the same way we get $\lambda\,\Phi_1(Y)=p\,\Phi_0(T)$. This proves \eqref{matrixrow}. Taking
the ratio of the two entries, we obtain $\ph_s(h)=\frac1{ph}$.

It remains to estimate $\lambda$. We claim that
\[
  \lambda=T+\sum_{n\ge1}(-1)^n a_{n+1}(T)\,a_{n-1}(Y^p)\,
                  \frac{Y^{p^n}-T^{p^{n+1}}}{p^n}.
\]
This is proved in the same way as Lemma~\ref{lem:tele}. Indeed, for $n\ge1$ put
\[
  D'_n=(-p)^{1-n}\bigl(a_n(T)a_{n-1}(Y^p)-a_{n+1}(T)a_{n-2}(Y^p)\bigr) .
\]
Then $D'_1=T$, and
$D'_{2m+1}$ tends to $\lambda$ as $m\to\infty$. By the recursion \eqref{eq:recursion},
$D'_{n+1}-D'_n$ is the summand of index $n$, and the claim follows by summation.

We now divide each summand by $T$ and estimate it as in the proof of
Proposition~\ref{prop:branch}, where we first regard $\omega$ as an indeterminate. At
the radius $1$ its norm is at most $|p|$, since $Y^{p^n}-T^{p^{n+1}}$ is
divisible by $p^{n+1}$. At the radius $r_0$ we have $\|Y^p\|_{r_0}=|p|^{p/(p+1)}=\|T\|_{r_0}$, so
that the first inequality in \eqref{pairweights} also holds for $a_{n-1}(Y^p)$. It follows
that the norm of the divided summand at $r_0$ is at most
\[
  |p|^{\frac{n+1}2+\frac{n-1}2+\frac{p^n}{p+1}-n-\frac p{p+1}}=|p|^{(p^n-p)/(p+1)}\le1 .
\]
Using convexity as before and substituting the solution $\omega$, we obtain
\[
       \|\lambda/T-1\|_\rho\le |p|^{1-t}<1\qquad(\rho=r_0^t,\ 0<t<1).
\]
If we let $\rho$ tend to $1$ in this estimate for each coefficient, we see that all coefficients of
$\lambda/T-1$ are divisible by $p$. Thus $\lambda/T\in1+p\cO_{\E_{\Q_p}}^\dagger$, as desired.

(4) By (3) we have $\Phi_0\circ s=\Phi_1/\lambda$ and
$\Phi_1\circ s=p\Phi_0/\lambda$. It follows that
\[
 (\Phi_0\Phi_1)\circ s=\frac{p}{\lambda^2}\,\Phi_0\Phi_1,\qquad
 (\Phi_1^2+p\Phi_0^2)\circ s=\frac{p}{\lambda^2}\,(\Phi_1^2+p\Phi_0^2).
\]
Since $\lambda/T$ is a unit of $\cO_{\E_{\Q_p}}^\dagger$, the function
$\mu_0=pT^{-2}(\lambda/T)^{-2}$ lies in $\R_{\Q_p}$. Moreover, a common zero of
$\Phi_0\Phi_1$ and $\Phi_1^2+p\Phi_0^2$ would be a common zero of $\Phi_0$ and
$\Phi_1$, which is impossible because $\det M=1$.

We now turn to $h$. The relations $M(0)=I$ and $M'(0)=E_{12}$ give $\Phi_0(0)=1$,
$\Phi_1(0)=0$ and $\Phi_1'(0)=1$, which implies that $h$ has a simple pole at the origin. The
formula for $h+\frac1{ph}$ is immediate, and this function is fixed by $\ph_s$
by~(3). Moreover, it has a pole at the origin, because $\frac1{ph}$ vanishes there. By the identity
theorem, it is therefore not constant on any outer annulus, as desired.
\end{proof}

Theorem~\ref{thm:invariant} disproves Berger's conjecture, because the eigenvector
$h+\frac1{ph}$ for the eigenvalue $1$ is not constant. Part~(4) also tells us that
$\dim_{\Q_p}\R_{\Q_p}^{\ph_s=\mu_0}\ge2$, which implies
that the equivalent dimension bound of \cite[Prop.~3.2]{B} fails for the eigenvalue $\mu_0$. The
equality of fields in Theorem~\ref{main:A} will be proved in Proposition~\ref{prop:fields}.

\subsection{\texorpdfstring{The reduction of $\omega$}{The reduction of omega}}
We finally study the behavior of $s$ near the two boundary circles of $\cA(r_0,1)$. This will
show in particular that $s$ cannot be continued beyond the inner circle, which is the last assertion of
Theorem~\ref{main:A}. We choose
$\varpi\in\overline K$ with $\varpi^{p+1}=p$ and write $T=\varpi^p\widetilde T$, so that the circle
$|T|=r_0$ is given by $|\widetilde T|=1$. Let $f=\sum_i f_iT^i$ be a series over $\Q_p(\varpi)$
with $\|f\|_\rho\le1$ for all $r_0<\rho<1$. If we let $\rho$ tend to $1$ and to $r_0$ for each
coefficient, we see that this condition means that $|f_i|\le1$ and $|f_i|r_0^i\le1$ for all $i$.
Therefore these series form the ring
\[
   \Z_p[\varpi][[T,\widetilde T^{-1}]],\qquad\text{where } T\cdot\widetilde T^{-1}=\varpi^p .
\]
This ring defines the usual formal model of the open annulus $\cA(r_0,1)$. Its reduction modulo
$\varpi$ is $\F_p[[T,\widetilde T^{-1}]]/(T\,\widetilde T^{-1})$, the completed local ring of an
ordinary double point, cf.\ \cite[\S4.5]{BPR}. If we restrict to one of the two branches of the
double point, that is, if we put $\widetilde T^{-1}=0$ or $T=0$ in this quotient, then we obtain two
ring homomorphisms
\[
 f\longmapsto\bar f=\sum_i\overline{f_i}\,T^i\in\F_p[[T]],\qquad
 f\longmapsto\bar f_{\rm in}=\sum_i\overline{f_i\varpi^{pi}}\,\widetilde T^i
      \in\F_p[[\widetilde T^{-1}]].
\]
We call $\bar f$ and $\bar f_{\rm in}$ the reductions of $f$ at $|T|=1$ and at $|T|=r_0$. For a
series with coefficients in $\Z_p$, the first one is the usual reduction modulo $p$. Both maps are
continuous for the coefficientwise convergence of series. We now compute the two reductions of $\omega$.

\begin{prop}\label{prop:edges}
\begin{enumerate}
\item The reduction of $\omega$ at $|T|=r_0$ satisfies
$\bar\omega_{\rm in}=1+\widetilde T^{-(p+1)}\bar\omega_{\rm in}^{\,p+1}$.
Consequently $s$ admits no meromorphic continuation to an annulus containing
the circle $|T|=r_0$ in its interior.
\item With $\Theta$ as in Lemma~\ref{lem:Wronskian}, the reduction of
$\omega$ modulo $p$ is
\begin{equation}\label{outerres}
   \bar\omega=\begin{cases}\Theta^{-p},& p>2,\\ \Theta^{-1},& p=2,\end{cases}
\end{equation}
and $\bar\omega$ has degree $p$ over $k(T)$. In particular
$s\equiv T^p+pT^{-1}\widehat\Theta^{-p}$ modulo $p^2$ for odd $p$,
where $\widehat\Theta\in\Z_p[[T]]$ is any lift of $\Theta$.
\end{enumerate}
\end{prop}

\begin{proof}
(1) Since the series $\sum_nB_n(T,\omega)$ converges on $\cA(r_0,1)$, the coefficient of $T^i$ in
$B_n(T,\omega)$ tends to zero as $n\to\infty$, for each fixed $i$. Therefore both reductions
can be taken term by term in the equation $B(T,\omega)=0$, that is, in \eqref{tele}. By
\eqref{wtBn} and \eqref{innermonomial}, the only monomial of the polynomials $B_n$ with nonzero
reduction at $|T|=r_0$ is $p^pT^{-p-1}\omega^{p+1}=\widetilde T^{-(p+1)}\omega^{p+1}$ in $B_1$.
This proves the first assertion.

Suppose now that $s$ extends meromorphically to a closed
annulus $U$ containing the circle $|T|=r_0$ in its interior. Then so does
$\omega=(s-T^p)T/p$. We claim that $\bar\omega_{\rm in}$ is then a rational function of $\widetilde T$.
Indeed, we may choose a nonzero $u\in\cO(U)$ with
$u\omega\in\cO(U)$, and after scaling $u$ by a constant in $\C^\times$, we may assume that
$\|u\|_{r_0}=1$. For $\rho$ just above $r_0$ we have
$\|u\omega\|_\rho=\|u\|_\rho\|\omega\|_\rho=\|u\|_\rho$. Since both norms are
continuous in $\rho$, it follows that $\|u\omega\|_{r_0}=1$ as well. Thus
$u(\varpi^p\widetilde T)$ and $(u\omega)(\varpi^p\widetilde T)$ reduce modulo
the maximal ideal of $\cO_{\C}$ to nonzero Laurent polynomials
in $\widetilde T$ over $\overline k$.
In the product $u\omega$, the rescaled coefficients of $u$ tend
to zero in both directions, while those of $\omega$ are bounded.
Therefore reduction commutes with this product, which implies that $\bar\omega_{\rm in}$ is the
quotient of the two Laurent polynomials. This proves the claim. On the other hand, by the first
assertion, the function $y=\bar\omega_{\rm in}/\widetilde T$
satisfies $\widetilde T=(1+y^{p+1})/y$, which is a rational function of $y$ of degree
$p+1$. Hence $[\overline k(y):\overline k(\widetilde T)]=p+1$, and this contradicts
$y\in\overline k(\widetilde T)$.

(2) We reduce the equation $B(T,\omega)=0$ modulo $p$. Recall that
$\bar a_n(T)=T^{\ell_n}$. Put $m=p^n$ and expand
$(Y^m-T^{pm})/p^{n+1}$ with $Y=T^p+p\omega/T$ by the binomial theorem. Since
$j\binom mj=m\binom{m-1}{j-1}$, the term of degree $j\ge1$ in
$\omega$ has valuation at least $j-1-\vp(j)$. This is positive unless $j=1$, or $p=2$ and
$j=2$, so that only these terms survive in the reduction. Using $\ell_{n+1}=1+p\ell_n$ and
$m-1=(p-1)\ell_n$, we see that the linear term of
$B_n$ reduces to $(-1)^{n+1}T^{p(p+1)\ell_n}\bar\omega$. For $p=2$
the quadratic coefficient of $(Y^m-T^{2m})/2^{n+1}$ is
$(m-1)T^{2m-6}$. Multiplying it by $T^{\ell_{n+1}+2\ell_n}$, we
get the quadratic term $T^{6\cdot2^n-9}\bar\omega^2$ of
$\bar B_n$. We now sum over $n\ge1$ and include $1-\omega$. This gives
\[
 1-\Theta(T^p)\,\bar\omega=0\quad(p>2),\qquad
 1-\Theta(T^2)\,\bar\omega+T^3\,\Theta(T^4)\,\bar\omega^2=0\quad(p=2).
\]
Since $\Theta$ has coefficients in $\F_p$, we have $\Theta(T^p)=\Theta^p$, and also
$\Theta(T^4)=\Theta^4$ for $p=2$. Moreover, the relation $\ell_{n+1}=1+p\ell_n$ gives
$\Theta=1-T^{p+1}\Theta^p$. Thus the reduced equation has the solution $\Theta^{-p}$ for $p>2$ and the
solution $\Theta^{-1}$ for $p=2$. In the second case the other root is
$T^{-3}\Theta^{-3}$, which does not lie in $\F_2[[T]]$. This proves \eqref{outerres}.

It remains to compute the degree of $\bar\omega$. Dividing the relation
$\Theta=1-T^{p+1}\Theta^p$ by $\Theta^p$, we get
$\Theta^{-p}-\Theta^{1-p}=T^{p+1}$. Thus $\Theta^{-1}$ has degree at most $p$ over $k(T)$. Consider a
place of $k(T,\Theta)$ above infinity, with the
valuation that is trivial on $k$ and takes the value $-1$ at $T$. Then $\Theta^{-1}$ has
valuation $-(p+1)/p$. This implies that the ramification index is at least $p$, and hence
$[k(T,\Theta):k(T)]=p$. Moreover, we have
$k(T,\Theta)=k(T,\Theta^p)$, because
$\Theta^{-1}=\Theta^{-p}/(\Theta^{-p}-T^{p+1})$. Therefore $\bar\omega$ has degree
$p$ over $k(T)$, as desired.
\end{proof}

\section{Rational substitutions and applications}\label{sec:positive}

The substitution $s$ of Section~\ref{sec:counter} is defined on the annulus $\cA(r_0,1)$ only, and by
Proposition~\ref{prop:edges} it has no meromorphic continuation beyond the inner circle. In this
section we show that, by contrast, Berger's conjecture is true
if $s$ is a rational function. We then prove Berger's Conjecture~8.1, which completes the proof of
Theorem~\ref{main:C}, and finally we give some applications.

\subsection{Rational substitutions}

As recalled before Theorem~\ref{main:C}, Berger's theorem \cite[Th.~6.8]{B} gives
$\Inv{K}{\ph_s}=K$ for every overconvergent substitution $s\in\cO_K[[T]]$. We
now turn to rational functions.

\begin{theorem}\label{thm:rational}
Let $s$ be an overconvergent substitution of Weierstrass degree $d$ which is
the Laurent expansion near $|T|=1$ of a rational function in $K(T)$. Then
$\Inv{K}{\ph_s^{n}}=K$ for every $n\ge1$.
\end{theorem}

\begin{shortremark}
The theorem does not extend to algebraic functions. In the \hyperref[sec:counterex]{Appendix} we
construct a Frobenius lift over $\Q_3$ with reduction $T^3$ which is algebraic over $\Q_3(T)$ and
for which
Berger's conjecture fails.
\end{shortremark}

\paragraph{Idea of the proof.}
Every iterate of $s$ is again a rational function, and hence it suffices to treat the case $n=1$.
Suppose that $f\in\Inv{K}{\ph_s}$ is not constant, and let $m$ be the number of poles of $s$ in the open
unit disk, counted with multiplicity. We will show that $m=0$. Then $s$ is a power series, and
Berger's theorem gives a contradiction.

The difficulty is that $f$ is only given on an outer annulus, whereas the poles of $s$ may lie anywhere
in the open unit disk. In the first part of the proof we overcome it by finding a closed annulus
$\cA[a,b]$ near the outer boundary and a factorization
\[
                Z-f(Y)=\frac{Q_{\rm in}(Y,Z)}{Q_{\rm out}(Y,Z)}
                \qquad\text{on }\cA[a,b],
\]
where $Q_{\rm in}$ and $Q_{\rm out}$ are monic polynomials in a variable $Z$ whose coefficients are
meromorphic functions on the whole disks $\cA[0,b]$ and $\cA[a,\infty]$, respectively. To obtain it, we
fix two circles in the domain of $f$ and an iterate $s^{\circ n}$. For a point $Y$ we take the
product of the
factors $Z-f(x)$ over all points $x$ between the two circles with $s^{\circ n}(x)=Y$. As a function
of $Y$,
this product only changes when some of the points $x$ cross one of the circles. At the outer
circle, $d^n$ points cross at the same time, and $f$ takes the value $f(Y)$ at all of them because
$f\circ s=f$. At the inner circle, however, $f$ takes each value only a bounded number of times, and
the bound does not
depend on $n$. For large $n$ we can therefore separate the two contributions by comparing
multiplicities.

In the second part we show that the factorization is unique, under a mild condition on the roots,
and we take
norms along $s$. Since $f\circ s=f$, we obtain a factorization of $(Z-f(Y))^d$, which must be the
$d$-th power of the given one.
We then compare the degrees in $Z$ over the point $Y=\infty$, whose fiber consists of the poles of
$s$. The result is
\[
          m+(\deg s-d)\deg_Z Q_{\rm out}=0 .
\]
Since $\deg s\ge d$, this implies that $m=0$.

\medskip
For the rest of this subsection we keep $f$ and $m$ as above, and we fix an annulus $\cA(r,1)$ on
which $f$
is meromorphic. We work over
$\C$, where $f$ remains nonconstant by uniqueness of Laurent expansions.
All auxiliary radii below belong to $|\C^\times|$, and all closed annuli
have positive width. We use $T$ on the source, $Y$ on the target and $Z$
as a polynomial variable.

\paragraph{Norms.}
Let $R$ be a nonconstant rational function, which we regard as a finite map $R\colon\mathbf
P^1\to\mathbf P^1$, and
write $Y=R(T)$. Let $V\subset\mathbf P^1$ be a closed disk or a closed annulus, with respect to some
coordinate of
$\mathbf P^1$, and let $U$ be a union of connected
components of $R^{-1}(V)$. Then $U\to V$ is finite and flat, and its degree $\deg(U/V)$ is the
number of points of $U$ in any
fiber, counted with multiplicity. Let $\cM(U)$ be the product of the fields of meromorphic functions
on the
components of $U$. It is a finite free algebra over the field $\cM(V)$. For a monic polynomial
$Q\in\cM(U)[Z]$ we can therefore form the norm $\Nm_{U/V}(Q)\in\cM(V)[Z]$. It is a monic polynomial
of degree
$\deg(U/V)\cdot\deg_Z Q$, and it is given by the product formula
\[
  \Nm_{U/V}(Q)(y,Z)=\prod_{x\in U,\;R(x)=y}Q(x,Z)
\]
for all $y\in V$ outside a finite set. By the identity theorem, the norm is determined by this
formula. It
follows that norms are multiplicative in $Q$, that the norm for a disjoint union $U=U'\sqcup U''$ is
the product of the norms
for $U'$ and $U''$, and that norms are compatible with the restriction to a smaller disk or annulus
$V'\subset V$, where
$U$ is replaced by the inverse image of $V'$ in $U$. If $U$ is empty, the norm is $1$.

The polynomials that we will use have the following property.

\begin{lemma}\label{lem:trans}
The function $f$ is transcendental over $\C(T)$. If $R$ is a nonconstant rational
function, $U$ is a union of components of $R^{-1}(V)$ and $U\subset\cA(r,1)$, then no
root of $\Nm_{U/V}(Z-f)$ is algebraic over $\C(Y)$, where $Y=R(T)$.
\end{lemma}

\begin{proof}
Suppose that $f$ is algebraic over $\C(T)$. Since $f$ is not constant, $T$ is then algebraic over
$\C(f)$.
Now $\ph_s$ fixes the field $\C(f)$, and it follows that all the functions
$s^{\circ n}(T)$ are roots of the minimal polynomial of $T$
over $\C(f)$. But their Weierstrass degrees $d^n$ are distinct by
Lemma~\ref{lem:subst}, which is a contradiction.

Now let $R$, $U$ and $V$ be as in the second assertion. By the identity theorem,
the restriction of $f$ to any component of $U$ is transcendental over $\C(T)$.
The roots of the norm are conjugates of these restrictions over
$\cM(V)\supset\C(Y)$. If one of the roots were algebraic over $\C(Y)$, then so would be
one of the restrictions of $f$. Since $\C(Y)\subset\C(T)$, this is impossible.
\end{proof}

The same argument proves a little more. If $Q\in\cM(U)[Z]$ is monic and has no root
algebraic over $\C(T)$ on any component of $U$, then $\Nm_{U/V}(Q)$ has no root algebraic over
$\C(Y)$. We also note that
this condition on the roots is inherited by monic factors, and that it can be checked after
restriction to a
smaller connected domain $U'\subset U$, since an algebraic closure of $\cM(U)$ embeds into an
algebraic closure of $\cM(U')$
if $U$ is connected.

\paragraph{Two annuli.}
We now compare how often $f$ takes the same value on a fiber of $s^{\circ n}$ in two different regions.

\begin{lemma}\label{lem:two}
There are an integer $n\ge1$ and disjoint closed annuli
$U_1,U_2\subset\cA(r,1)$ centered at zero which $s^{\circ n}$ maps finitely onto
disjoint closed annuli $V_1$ and $V_2$, such that
\begin{equation}\label{eq:localnorms}
 \Nm_{U_1/V_1}(Z-f)=Q_f^{\,e},\qquad
 \Nm_{U_2/V_2}(Z-f)=(Z-f(Y))^{d^n},\qquad 1\le e<d^n,
\end{equation}
where $Q_f\in\cM(V_1)[Z]$ is monic and irreducible. More precisely, for every $a<1$ sufficiently
close to $1$
and every $b$ with $a^{1/d}<b<1$ we can take
\[
 V_2=\cA[a,b],\qquad U_2=\cA[a^{1/d^n},b^{1/d^n}].
\]
In particular, we may assume that $a$ is larger than the outer radius of $U_1$ and than the absolute
values of all poles of $s$ in
$\cA[0,1)$, and that $|s(x)|=|x|^d$ and $f(s(x))=f(x)$ for all $x\in\cA[a,1)$.
\end{lemma}

\begin{proof}
We first construct $U_1$. Let $U\subset\cA(r,1)$ be a closed annulus centered at zero on which
$f$ is analytic, and let $f_0$ be the constant term of its Laurent expansion. Since $f\ne f_0$, we
can shrink $U$ and
assume that $f-f_0$ has a strictly dominant monomial on $U$, of some degree $j\ne0$.
By Lemma~\ref{lem:finite}, $f$ then takes each value at most $|j|$ times on $U$.
We now choose $n$ such that $d^n>|j|$.

The crucial point is that $s^{\circ n}$, being a rational function, is still defined on the given
annulus $U$,
however large $n$ is. As before, we can choose a closed annulus $U_1\subset U$ centered at zero and
$\beta\in\C$ such that
$s^{\circ n}$ is analytic on $U_1$ and $s^{\circ n}-\beta$ has a strictly dominant monomial of nonzero
degree there. By Lemma~\ref{lem:finite}, $s^{\circ n}$ maps $U_1$ finitely onto a closed annulus
$V_1$ centered
at $\beta$. After shrinking $U_1$ once more, we may assume that the values of $|Y-\beta|$ on
$V_1$ are different from $|\beta|$ and from $1$. Then we have either $|Y|=|\beta|$ on the whole of
$V_1$, or $|Y|=|Y-\beta|$ on the whole of $V_1$. In both cases it follows that $V_1$
does not meet $\cA[a,1)$ if $a$ is sufficiently close to $1$.

The norm of $Z-f$ for $U_1\to V_1$ is the characteristic polynomial of $f\in\cM(U_1)$ over
$\cM(V_1)$, and therefore it is a power $Q_f^{\,e}$ of the minimal polynomial $Q_f$ of $f$. By the
product formula, this means that on a general fiber
of $U_1\to V_1$ each value of $f$ is taken at least $e$ times. Thus $e\le|j|<d^n$.

It remains to construct $U_2$. Let $a<1$ be so close to $1$ that $V_1$ does not meet $\cA[a,1)$ and
that the properties in the last sentence of the lemma hold.
By Lemma~\ref{lem:subst}, applied to $s$ and to $s^{\circ n}$, we may also assume that $s$ and
$s^{\circ n}$ have strictly dominant monomials of degrees $d$
and $d^n$, with coefficients of absolute value one, at all radii in $[a,1)$. Let $a^{1/d}<b<1$ and
define $V_2$ and $U_2$ as in the statement.
Then $s^{\circ n}$ maps $U_2$ finitely onto $V_2$, of degree $d^n$, by Lemma~\ref{lem:finite}.
If $x\in U_2$, then the points $x,s(x),\ldots,s^{\circ n}(x)$ all lie in $\cA[a,1)$, and therefore
$f(x)=f(s^{\circ n}(x))$. By the product formula, this proves the second equality in
\eqref{eq:localnorms}.
\end{proof}

\paragraph{Gluing over the two annuli.}
We fix $n$, $U_i$, $V_i$, $a$ and $b$ as in Lemma~\ref{lem:two}. Each of the annuli $V_1$ and $V_2$
is the intersection of
two closed disks that cover $\mathbf P^1$. For $V_2$ these disks are $\cA[0,b]$ and $\cA[a,\infty]$.
Since $V_1$ and $V_2$ are connected and disjoint,
exactly one of the two disks for $V_1$ contains $V_2$, and vice versa. Let $D_1$ be the disk for
$V_1$ that
does not contain $V_2$, let $D_2$ be the disk for $V_2$ that does not contain $V_1$, and let $D_0$
be the
intersection of the two other disks. Then $D_1$ and $D_2$ are disjoint, $D_0$ is a closed annulus in
a suitable coordinate of $\mathbf P^1$, and we have
\[
  \mathbf P^1=D_1\cup D_0\cup D_2,\qquad D_1\cap D_0=V_1,\qquad D_0\cap D_2=V_2 .
\]
Moreover, $D_1\cup D_0$ and $D_2$ are the two disks $\cA[0,b]$ and $\cA[a,\infty]$, in one of the
two possible orders.
We now define a polynomial on each of the three domains and compare them on the overlaps.

\begin{lemma}\label{lem:overlap}
There are monic polynomials $Q_1$, $Q_0$ and $Q_2$ in the variable $Z$ over
$\cM(D_1)$, $\cM(D_0)$ and $\cM(D_2)$, respectively, with no root algebraic
over $\C(Y)$, such that
\begin{enumerate}
\item on $V_1$ one of $Q_0,Q_1$ is $Q_f^{\,e}$ times the other,
\item on $V_2$ we have $Q_0=(Z-f(Y))^{d^n}Q_2$ if $V_1\subset\cA[0,b]$, and
$Q_2=(Z-f(Y))^{d^n}Q_0$ otherwise.
\end{enumerate}
\end{lemma}

\begin{proof}
Let $D$ be one of the three domains. We want to take the norm of $Z-f$ over the part $U_D$ of
$(s^{\circ n})^{-1}(D)$ that lies between two circles centered at zero in $\cA(r,1)$. For this we
have to choose the
circles in such a way that $s^{\circ n}$ maps them outside $D$. Then $U_D$ is a union of connected
components of
$(s^{\circ n})^{-1}(D)$, and we can put
\[
       Q_D=\Nm_{U_D/D}(Z-f).
\]
By Lemma~\ref{lem:trans}, no root of $Q_D$ is algebraic over $\C(Y)$.

We first choose the inner circle. The strictly dominant monomial of $s^{\circ n}-\beta$ on $U_1$ is
also strictly
dominant on a slightly larger annulus, and $|s^{\circ n}(x)-\beta|$ is a strictly
monotone function of $|x|$ there. Consider the two circles whose radii are slightly smaller and
slightly larger than all radii in $U_1$, where
the larger radius is still smaller than $a$. It follows that $s^{\circ n}$ maps one of the circles
outside $D_1$, and the other one outside the other disk for $V_1$, which contains $D_0$ and
$D_2$. We use the former circle for $D=D_1$ and the latter for $D=D_0$ and $D=D_2$.

We next choose the outer circle. For $D\subset\cA[0,b]$ we take a radius slightly larger than
$b^{1/d^n}$, and for $D\subset\cA[a,\infty]$ we take the radius $a$. Since
$|s^{\circ n}(x)|=|x|^{d^n}$ on $\cA[a,1)$ and $a^{d^n}<a$, these circles are mapped outside $D$.
The choice is the same for $D_1$ and $D_0$,
because $D_1\cup D_0$ is one of the two disks.

Now let $Q_1$, $Q_0$ and $Q_2$ be the polynomials $Q_D$ for $D=D_1,D_0,D_2$. On $V_1$, the
definitions of $Q_1$ and $Q_0$ differ only in the
inner circle. By the monotonicity above, the points of $(s^{\circ n})^{-1}(V_1)$ between the two
possible inner circles are exactly the points of $U_1$.
Therefore one of the two polynomials is $\Nm_{U_1/V_1}(Z-f)=Q_f^{\,e}$ times the other, which
proves~(1). On $V_2$, the definitions of $Q_0$ and $Q_2$ differ only in the outer circle. In the
same way, the points of
$(s^{\circ n})^{-1}(V_2)$ between the two possible outer circles are exactly the points of $U_2$,
and they contribute the factor
$\Nm_{U_2/V_2}(Z-f)=(Z-f(Y))^{d^n}$ to the polynomial on the side of $\cA[0,b]$, where the larger
circle is used. This proves~(2).
\end{proof}

\paragraph{Multiplicities.}
Since $e<d^n$, we can now extract a single factor $Z-f(Y)$ on $V_2$ without creating a
factor on $V_1$.

\begin{prop}\label{prop:factor}
With $a,b$ as in Lemma~\ref{lem:two}, there exist monic polynomials
$Q_{\rm in}\in\cM(\cA[0,b])[Z]$ and $Q_{\rm out}\in\cM(\cA[a,\infty])[Z]$, neither
having a root algebraic over $\C(Y)$, such that
\begin{equation}\label{outerratio}
                 Q_{\rm in}=(Z-f(Y))\,Q_{\rm out}\qquad\text{on }\cA[a,b].
\end{equation}
For $a\le a'<b'\le b$ and $l\ge1$, there is a unique such pair on
$\cA[0,b']$ and $\cA[a',\infty]$ with quotient $(Z-f(Y))^l$ on $\cA[a',b']$. It
consists of the restrictions of $Q_{\rm in}^{\,l}$ and $Q_{\rm out}^{\,l}$.
\end{prop}

\begin{proof}
For a monic polynomial $Q$ and an integer $i\ge1$, let $Q^{[i]}$ be the product of the distinct monic
irreducible factors of $Q$ whose multiplicity is at least $i$. This construction is compatible with
the restriction of the coefficients to
a smaller disk or annulus. Indeed, distinct monic irreducible polynomials remain coprime after an
extension of the field of coefficients, and they remain squarefree since the characteristic is zero.

By Lemma~\ref{lem:overlap}(1), the multiplicities of $Q_f$ in the two polynomials $Q_0$ and $Q_1$ on
$V_1$ are, in some order, $j_1$ and $j_1+e$ for an integer $j_1\ge0$, and all other irreducible
factors have the same multiplicity in both. It follows that
\[
      Q_0^{[i]}=Q_1^{[i]}\quad\text{on }V_1,\qquad\text{unless }j_1<i\le j_1+e .
\]
Similarly, by Lemma~\ref{lem:overlap}(2), the multiplicities of $Z-f(Y)$ in $Q_0$ and $Q_2$ on $V_2$
are, in some order, $j_2$ and $j_2+d^n$ for an integer $j_2\ge0$, and all other factors have the
same multiplicity in both. Thus, if $j_2<i\le j_2+d^n$, then one of $Q_0^{[i]}$ and
$Q_2^{[i]}$ is $Z-f(Y)$ times the other on $V_2$. Since $d^n>e$, there is an integer $i$ which
satisfies the second condition, but not the condition $j_1<i\le j_1+e$. We fix such an $i$.

Then $Q_1^{[i]}$ and $Q_0^{[i]}$ agree on $V_1$, and therefore they glue to a monic polynomial with
meromorphic coefficients on $D_1\cup D_0$.
This polynomial and $Q_2^{[i]}$ are defined on the two disks $\cA[0,b]$ and $\cA[a,\infty]$. We
denote the one on $\cA[0,b]$ by $Q_{\rm in}$ and the one on $\cA[a,\infty]$ by $Q_{\rm out}$. By
Lemma~\ref{lem:overlap}(2), the additional factor $Z-f(Y)$ occurs on the side of $\cA[0,b]$, which
proves
\eqref{outerratio}. The condition
on the roots is satisfied by the remarks after Lemma~\ref{lem:trans}.

It remains to prove the uniqueness. Let $(Q'_{\rm in},Q'_{\rm out})$ be a pair with quotient
$(Z-f(Y))^l$ on
$\cA[a',b']$. Then we have
\[
      \frac{Q'_{\rm in}}{Q_{\rm in}^{\,l}}=\frac{Q'_{\rm out}}{Q_{\rm out}^{\,l}}\qquad\text{on }\cA[a',b'].
\]
We write each side as a quotient of coprime monic polynomials, the left side over $\cM(\cA[0,b'])$
and the right side over $\cM(\cA[a',\infty])$.
They remain coprime over $\cM(\cA[a',b'])$, and by uniqueness of the reduced form the two numerators
agree on $\cA[a',b']$, and so do the two denominators. Thus their coefficients glue to
meromorphic functions on $\mathbf P^1$. These are rational functions of $Y$. Indeed, if we multiply
such a function by a polynomial in $Y$ that cancels its
finitely many poles in $\C$, then the product is analytic on $\cA[0,b']$, and on $\cA[a',\infty]$ it
has at most a pole at $\infty$. Comparing the Laurent expansions on
$\cA[a',b']$, we see that the product is a polynomial. It follows that every root of the numerators
and denominators is algebraic over $\C(Y)$. But these polynomials divide $Q'_{\rm in}$ and $Q_{\rm
in}^{\,l}$, which have no such root. Therefore they are equal to $1$, and we get
$Q'_{\rm in}=Q_{\rm in}^{\,l}$ and $Q'_{\rm out}=Q_{\rm out}^{\,l}$, as desired.
\end{proof}

\paragraph{Counting poles.}
We finally take norms along $s$ itself. This gives the formula that was announced at the beginning.

\begin{lemma}\label{lem:degree}
The pair in Proposition~\ref{prop:factor} satisfies
\[
            m+(\deg s-d)\deg_Z Q_{\rm out}=0 .
\]
\end{lemma}

\begin{proof}
We regard the coefficients of $Q_{\rm in}$ and $Q_{\rm out}$ as functions of the coordinate $T$ on
the source of $s$, and we construct from them a pair of
polynomials over functions of $Y=s(T)$. Choose $b'$ with $a<b'<b^d$, which is possible since
$a^{1/d}<b$.
\begin{enumerate}
\item Since $|s(x)|=b^d>b'$ for $|x|=b$, the inverse image of $\cA[0,b']$ under $s$ does not meet
the circle $|T|=b$. We take the norm of $Q_{\rm in}$ over its part in $|T|<b$ and the norm of
$Q_{\rm out}$ over its part in $|T|>b$. Let $Q'_{\rm in}$ be the product of the two norms.
\item Since $|s(x)|=a^d<a$ for $|x|=a$, the inverse image of $\cA[a,\infty]$ under $s$ does not meet
the circle $|T|=a$. We take the norm of $Q_{\rm in}$ over its part in $|T|<a$ and the norm of
$Q_{\rm out}$ over its part in $|T|>a$. Let $Q'_{\rm out}$ be the product of the two norms.
\end{enumerate}
By the remark after Lemma~\ref{lem:trans}, the monic polynomials $Q'_{\rm in}\in\cM(\cA[0,b'])[Z]$ and
$Q'_{\rm out}\in\cM(\cA[a,\infty])[Z]$ have no root algebraic over $\C(Y)$.

Over $V'=\cA[a,b']$, the two constructions differ only for the points with $a<|T|<b$. Since
$|s(x)|=|x|^d$ for these points, they form the annulus
$U'=\cA[a^{1/d},(b')^{1/d}]\subset\cA[a,b]$. By \eqref{outerratio} and $f\circ s=f$ we therefore get
\[
 \frac{Q'_{\rm in}}{Q'_{\rm out}}
 =\frac{\Nm_{U'/V'}(Q_{\rm in})}{\Nm_{U'/V'}(Q_{\rm out})}
 =\Nm_{U'/V'}(Z-f(T))=(Z-f(Y))^d .
\]
The uniqueness in Proposition~\ref{prop:factor} now implies that
$Q'_{\rm out}=Q_{\rm out}^{\,d}$.

It remains to compare the degrees in $Z$. The fiber of $s$ over $\infty$ consists of the poles of
$s$, counted with multiplicity.
By the choice of $a$, exactly $m$ of them satisfy $|T|<a$, and the other $\deg s-m$ satisfy $|T|>a$.
It follows that
\[
 d\deg_Z Q_{\rm out}=\deg_Z Q'_{\rm out}
 =m\deg_Z Q_{\rm in}+(\deg s-m)\deg_Z Q_{\rm out}.
\]
Since $\deg_Z Q_{\rm in}=1+\deg_Z Q_{\rm out}$ by \eqref{outerratio}, we obtain the lemma.
\end{proof}

\begin{proof}[Proof of Theorem~\ref{thm:rational}]
By Lemma~\ref{lem:subst}(3), $s$ takes suitable values at least $d$ times already on an outer
annulus, and therefore
$\deg s\ge d$. Thus both terms in Lemma~\ref{lem:degree} are nonnegative, and it follows that $m=0$.
This means that $s$ has no pole in the open unit disk.
Its Laurent expansion near $|T|=1$ is then the Taylor expansion at the origin, and we get
$s\in\cO_K[[T]]$. Now Berger's
theorem gives $\Inv{K}{\ph_s}=K$, which contradicts the choice of $f$. This proves the theorem for
$n=1$, and
the general case follows if we apply this result to the rational function $s^{\circ n}$.
\end{proof}

\subsection{Berger's Conjecture 8.1}\label{sec:largest}
We now prove Theorem~\ref{main:C}(2) in a more precise form.
In this subsection $s\in T\cO_K[[T]]$ is an overconvergent substitution of Weierstrass degree $d$.
By Weierstrass preparation, $s$ has $d$ zeros in $\cA[0,1)$, counted with
multiplicity, and all of them lie in $\overline K$. Recall that
$\rho(s)$ denotes the largest of their absolute values. Thus $\rho(s)=0$ if and only if
the origin is the only zero.

Theorem~\ref{main:C}(2) says that $f$ is a power series if $\ph_s(f)$ converges up to the largest
zeros of $s$. The next proposition
makes this precise by comparing the coefficients of $f$ and $\ph_s(f)$ in negative degrees.

\begin{prop}\label{prop:largest}
Let $s$ be as above, put $\rho=\rho(s)$, and let $f=\sum_if_iT^i\in\R_K$ and
$\ph_s(f)=\sum_ib_iT^i$. If $\rho>0$, then, allowing the value $\infty$,
\begin{equation}\label{limsup}
  \limsup_{n\to\infty}|b_{-n}|\rho^{-n}=\sup_{n\ge1}|f_{-n}|\rho^{-dn}.
\end{equation}
If $\ph_s(f)\in\R_K^{[\rho,1)}$, then $f\in\R_K^+$. In particular
Theorem~\ref{main:C}(2) holds.
\end{prop}

\begin{proof}
Since $s\in T\cO_K[[T]]$, the map $\ph_s$ sends $\R_K^+$ to itself. Therefore the coefficients
$b_{-n}$ with
$n\ge1$ do not change if we subtract from $f$ its nonnegative part, and we may
assume that $f=\sum_{n\ge1}f_{-n}T^{-n}$.

We first compare the domains of convergence of $f$ and $\ph_s(f)$.
For $\rho<r<1$ the monomial of degree $d$ is strictly dominant in $s$ at the radius $r$,
because this holds for $r$ close to $1$ and $s$ has no zero with absolute value in
$(\rho,1)$. We claim that $\ph_s(f)$ converges on $\cA(\rho,1)$ if and only if $f$
converges on $\cA(\rho^d,1)$, and that in this case $\|\ph_s(f)\|_r=\|f\|_{r^d}$ for
$\rho<r<1$. Indeed, if $f$ converges on $\cA(\rho^d,1)$, then this follows by composition and
\eqref{eq:isometry}. Conversely, suppose that $\ph_s(f)$ converges on $\cA(\rho,1)$. By
Lemma~\ref{lem:finite}, $s$ maps
every closed annulus $\cA[r,r']\subset\cA(\rho,1)$ finitely onto $\cA[r^d,(r')^d]$, of degree $d$.
The traces of $\ph_s(f)$ are compatible with restriction, and
after division by $d$ they define an analytic function on $\cA(\rho^d,1)$. Near the outer boundary
we have
$\ph_s(f)=f\circ s$, and thus this function is equal to $f$ there. By uniqueness of Laurent expansions,
$f$ converges on $\cA(\rho^d,1)$, as claimed.

Now let $\rho>0$. We first show that the left side of \eqref{limsup} is bounded by the right side.
For this
we may assume that $\sigma=\sup_{n\ge1}|f_{-n}|\rho^{-dn}$ is finite. Then $f$ converges on
$\cA(\rho^d,1)$, and the claim gives
$\|\ph_s(f)\|_r=\|f\|_{r^d}\le\sigma$ for $\rho<r<1$. It follows that $|b_{-n}|r^{-n}\le\sigma$ for all
$n\ge1$, and letting $r$ tend to $\rho$ we get $|b_{-n}|\rho^{-n}\le\sigma$, as desired.

For the other inequality, let $\sigma'$ be a real number that is larger than the left side of
\eqref{limsup}. It
suffices to show that
\begin{equation}\label{eq:coeffbound}
        |f_{-n}|\rho^{-dn}\le\sigma'\qquad\text{for all }n\ge1 .
\end{equation}
By assumption there is an integer $M\ge1$ such that $|b_{-n}|\rho^{-n}\le\sigma'$ for all $n>M$. In
particular $\ph_s(f)$ converges on $\cA(\rho,1)$,
and hence $f$ converges on $\cA(\rho^d,1)$ by the claim. We write $\ph_s(f)=g^++g^-$ with
$g^-=\sum_{n>M}b_{-n}T^{-n}$. Then
$g^+$ converges on $\cA(0,1)$, and we have $\|g^-\|_r\le\sigma'$ for $\rho<r<1$. For $N\ge1$ we
consider the function
\[
     \xi_N=s^Ng^+-\sum_{n=1}^Nf_{-n}s^{N-n},
\]
which is analytic on $\cA(0,1)$. Since $\ph_s(f)=\sum_{n\ge1}f_{-n}s^{-n}$ on $\cA(\rho,1)$, we also
have
\[
     \xi_N=\sum_{n>N}f_{-n}s^{N-n}-s^Ng^-\qquad\text{on }\cA(\rho,1).
\]
We will evaluate $\xi_N$ by means of the first formula, and estimate it by means of the second one.

We first prove \eqref{eq:coeffbound} for $n>M$. Suppose that it is false for some $n>M$. Since
$\|s\|_r=r^d$, the norm of the first sum in the second formula for
$\xi_M$ is then larger than the norm of $s^Mg^-$ at all radii $r>\rho$ close to $\rho$, and it
follows that
\[
       \|\xi_M\|_r=\sup_{n>M}|f_{-n}|\,r^{-d(n-M)} .
\]
This is a strictly decreasing function of $r$. On the other hand, $\xi_M$ is a power series, because
$s(0)=0$ and $g^+$ has no
terms of degree smaller than $-M$. Thus $\|\xi_M\|_r$ is nondecreasing in $r$, which is a contradiction.

It remains to prove \eqref{eq:coeffbound} for $n\le M$, and we use descending induction. Let $1\le
N\le M$, and suppose that \eqref{eq:coeffbound} holds for all $n>N$.
Then the second formula for $\xi_N$ implies that $\|\xi_N\|_r\le\sigma'r^{dN}$ for $\rho<r<1$, and
by continuity we get
$\|\xi_N\|_\rho\le\sigma'\rho^{dN}$. Now let $x_0$ be a zero of $s$ with $|x_0|=\rho$. The first
formula gives $\xi_N(x_0)=-f_{-N}$, and therefore
$|f_{-N}|\le\|\xi_N\|_\rho\le\sigma'\rho^{dN}$, as desired. This proves \eqref{limsup}.

Finally, suppose that $\ph_s(f)\in\R_K^{[\rho,1)}$. We have to show that $f=0$. If $\rho>0$, then
the left side of \eqref{limsup}
is zero, and it follows that every $f_{-n}$ vanishes. If $\rho=0$, then $f$ converges on $\cA(0,1)$
by the claim, and $\|f\|_{r^d}=\|\ph_s(f)\|_r$
stays bounded as $r\to0$. Since $f$ has only terms of negative degree, this again implies that $f=0$.
\end{proof}

\subsection{Applications of Theorem~\ref{thm:rational}}\label{sec:applications}

We now give three applications of Theorem~\ref{thm:rational}. The first one extends it to some
substitutions that are not rational.

\paragraph{Finite extensions of Robba rings.}
Let $u$ be an overconvergent substitution, and suppose that $Y=\psi(T)$ defines a finite
extension of Robba rings over $K$ in the sense of \cite[\S7]{B}. This means that the Robba ring in
the variable $T$ is a free module of finite rank over the Robba ring in the variable $Y$. If
\[
                \psi\circ u=s\circ\psi
\]
for a rational substitution $s$ as in Theorem~\ref{thm:rational}, then
$\Inv{K}{\ph_u^n}=K$ for every $n\ge1$ (cf.\ \cite[Cor.~7.4]{B}).
Indeed, the relation means that $\ph_u^n$ acts on the fraction field of the smaller Robba ring as
$\ph_s^n$. Let $f\in\Inv{K}{\ph_u^n}$, and let $P$ be its minimal polynomial over this field. If we
apply $\ph_u^n$ to the
coefficients of $P$, we get a monic polynomial of the same degree with root $f$, which must be equal to
$P$. Thus the coefficients of $P$ are fixed by $\ph_s^n$, and they lie in $K$ by
Theorem~\ref{thm:rational}. It follows that $f$ is algebraic over $K$, and therefore $f\in K$
by Lemma~\ref{lem:basic}(1).

For example, let $m\ge2$ be prime to $p$, let $l>d\ge2$, and take
\[
 \psi(T)=T^m,\qquad s(Y)=Y^d+\pi_KY^{d-l},\qquad
 u(T)=T^d(1+\pi_KT^{-lm})^{1/m}.
\]
The binomial series has integral coefficients, and it converges on
$\cA(|\pi_K|^{1/(lm)},1)$. Thus $u$ is an overconvergent substitution with $\bar u=T^d$, and we have
$u(T)^m=s(T^m)$.
The extension is free of rank $m$ with basis $1,T,\ldots,T^{m-1}$, and it follows that the
conjecture holds for $u$. However, $u$ is not rational. In fact, it has degree $m$ over
$K(T)$, since $Z^m-s(T^m)$ is Eisenstein at any nonzero zero of $s(T^m)$
over $\overline K$, all of which are simple.

By contrast, let $u$ be an iterate of the substitution in Theorem~\ref{main:A}. Then
$h+\frac1{ph}$ is a nonconstant element of $\Inv{K}{\ph_u}$, and it remains nonconstant after a
finite extension of $K$. Therefore, even after such an extension, no relation
$\psi\circ u=s\circ\psi$ as above can hold with a rational substitution $s$. In particular, no
invertible change of variable transforms $u$ into a rational substitution.

\medskip
The second application concerns linear difference equations. By Theorem~\ref{thm:rational}, the
field of constants of
$\ph_s^n$ in $\FrR_K$ is equal to $K$, and this gives the usual bound for the dimension of the space
of solutions.

\begin{cor}[Linear difference equations]\label{cor:linear}
Let $s$ be as in Theorem~\ref{thm:rational}, let $n\ge1$ and let
$C\in\GL_m(\FrR_K)$. Then
\[
             \dim_K\{y\in(\FrR_K)^m:\ph_s^n(y)=Cy\}\le m .
\]
If $y_1,y_2\in\GL_m(\FrR_K)$ are two fundamental solution matrices, that is, if
$\ph_s^n(y_i)=Cy_i$, then $y_1^{-1}y_2\in\GL_m(K)$.
\end{cor}

\begin{proof}
Let $z_1,\ldots,z_t$ be a maximal family of solutions that are linearly independent over $\FrR_K$. Then
$t\le m$, and every solution can be written as $y=\sum_ic_iz_i$ with $c_i\in\FrR_K$. We claim that
$c_i\in K$ (cf.\ \cite[Prop.~7.1]{B}). Indeed,
applying $\ph_s^n$ we get
\[
      C\sum_ic_iz_i=\ph_s^n(y)=C\sum_i\ph_s^n(c_i)z_i ,
\]
and since $C$ is invertible and the $z_i$ are linearly independent, it follows that
$\ph_s^n(c_i)=c_i$. Therefore $c_i\in K$ by Theorem~\ref{thm:rational}. This proves the bound for
the dimension. For the second
assertion, we take the columns of $y_1$ for the family $(z_i)$ and the columns of $y_2$ for $y$.
\end{proof}

Taking $m=1$ in Corollary~\ref{cor:linear}, we see that
$\dim_K(\FrR_K)^{\ph_s=\mu}\le1$ for every eigenvalue $\mu\in\FrR_K$ of $\ph_s$, cf.\
\cite[Prop.~3.2]{B}. In particular, a vector field
$f(T)\,\mathrm d/\mathrm dT$ commutes with $\ph_s$ if and only if
$f\in(\FrR_K)^{\ph_s=s'}$, and therefore these vector fields form a space of dimension at most
one over $K$. As a third application, we use this fact to study the question of commutativity
raised at the end of
\cite[\S3]{B}. For a series $u\in\cO_{\E_K}^\dagger$ with $\ord_T\bar u=1$ we also write
$\ph_u$ for the map $f\mapsto f\circ u$.

\begin{cor}[Centralizers]\label{cor:central}
Let $s$ be as in Theorem~\ref{thm:rational}. Consider the centralizer of $s$, that is, the group
of invertible substitutions $u\in\cO_{\E_K}^\dagger$ such that
$\ord_T\bar u=1$ and $u\circ s=s\circ u$.
Any two elements satisfying $|u-T|_1<p^{-1/(p-1)}$ commute with
each other. Every finitely generated subgroup has an abelian subgroup
of finite index.
\end{cor}

\begin{proof}
We attach to $u$ the derivation $\log\ph_u$. By the bound above all these derivations are
proportional, and
from this we deduce the corollary.

Let $u$ be an element of the centralizer with $\bar u\in T+T^2k[[T]]$. Then there is an outer
annulus such that $\|u/T-1\|_\rho<1$ for all of
its radii $\rho$. Let $U=\cA[a,b]$ be a closed annulus contained in it. The map $\ph_u$ acts on
$\cO(U)$. For $m\in\Z$, the
binomial expansion of $(u/T)^m$ in powers of $u/T-1$ has integral coefficients, and therefore
$\|u^m-T^m\|_\rho\le\|u/T-1\|_\rho\,\rho^m$ for $a\le\rho\le b$. This implies that
\begin{equation}\label{eq:opnorm}
 \|\ph_u-1\|\le\|u/T-1\|_U<1
\end{equation}
for the operator norm on $\cO(U)$. Hence the logarithm
$\nabla_u=\log\ph_u=\sum_{i\ge1}(-1)^{i-1}(\ph_u-1)^i/i$ converges. We claim that
$\nabla_u=\lim_{j\to\infty}p^{-j}(\ph_u^{p^j}-1)$. Indeed, in the binomial expansion of the right
side in powers of $\ph_u-1$, the
coefficients $p^{-j}\binom{p^j}{i}=i^{-1}\binom{p^j-1}{i-1}$ tend to $(-1)^{i-1}/i$ and have
absolute value
at most $|1/i|$. Since the maps $\ph_u^{p^j}$ are ring homomorphisms which tend to the identity, it
follows that $\nabla_u$ is a
derivation. Laurent polynomials are dense in $\cO(U)$, and thus
we have $\nabla_u=f_u(T)\,\mathrm d/\mathrm dT$ with $f_u=\nabla_u(T)$. The coefficients
of $f_u$ belong to $K$, and these functions are compatible with restriction, so that
$f_u\in\R_K$.

Since $u$ commutes with $s$, we have $\ph_u\ph_s=\ph_s\ph_u$ as maps from $\cO(s(U))$ to $\cO(U)$ if
$U$ is close enough to the outer
boundary. Passing to the limit we get
$\nabla_u\ph_s=\ph_s\nabla_u$, and applying this to $T$ we obtain
$f_u\circ s=s'f_u$. By the bound above, all functions $f_u$ lie in a $K$-vector space of dimension
at most one. In particular, the derivations $\nabla_u$ commute with each other.

We can now prove the first assertion. More generally, let $u$ and $v$ be two elements as above, let
$U$ be a closed annulus of positive width as above for both of them, and suppose
that $\|\ph_u-1\|<p^{-1/(p-1)}$ and $\|\ph_v-1\|<p^{-1/(p-1)}$ on $\cO(U)$. Then we have
$\ph_u=\exp\nabla_u$ and $\ph_v=\exp\nabla_v$ on $\cO(U)$. Since
$\nabla_u$ and $\nabla_v$ commute, it follows that $\ph_u$ and $\ph_v$ commute, that is, $u\circ
v=v\circ u$ on $U$, and then everywhere by the identity theorem. If $|u-T|_1<p^{-1/(p-1)}$ and
$|v-T|_1<p^{-1/(p-1)}$, then by \eqref{eq:opnorm} the
assumption is satisfied for every $U$ sufficiently close to the outer boundary. This proves the
first assertion.

It remains to consider a finitely generated subgroup of the centralizer. Comparing leading terms in
$\bar u\circ\bar s=\bar s\circ\bar u$ we get $\bar u'(0)^{d-1}=1$. Therefore
the elements $u$ with $\bar u'(0)=1$ form a subgroup of finite index, which is again finitely
generated, and
we may replace the given group by this subgroup. Fix a finite
set of generators that is stable under inversion. On a suitable outer annulus we have
$\|u/T-1\|_\rho<1$ for all generators $u$ and all radii $\rho$. The same then holds for all elements
$u$ of the group,
since $|u(x)|=|x|$ on this annulus. We fix a closed subannulus $U$
of positive width. By \eqref{eq:opnorm}, there is a constant $c_U<1$ such that $\|\ph_u-1\|\le c_U$
for all generators $u$.

By what we have just proved, the elements $u$ of the group with $\|\ph_u-1\|<p^{-1/(p-1)}$ on
$\cO(U)$ form an abelian subgroup. We claim that
it has finite index. Indeed, choose $l$ with
$\max(c_U,|p|)^l<p^{-1/(p-1)}$, and write $u$ as a word in the generators $u_i$. Then $\ph_u$ is a
product of
operators $1+(\ph_{u_i}-1)$, which we expand. Up to an error of norm less than $p^{-1/(p-1)}$, we
can omit all products of at least $l$ factors $\ph_{u_i}-1$, and we can reduce the
integer coefficients of the remaining products modulo $p^l$. This leaves only finitely many
possibilities for $\ph_u$. Since $\|\ph_u-\ph_v\|=\|\ph_u\ph_v^{-1}-1\|$, the claim follows, and
this completes the proof.
\end{proof}

\section{\texorpdfstring{The structure of $(\Frac\R_K)^{\ph_s=1}$}{The eigenspace for the eigenvalue
1}}\label{sec:structure}

We now return to an arbitrary overconvergent substitution $s$. In this section we prove
Theorem~\ref{main:B}, which describes the field $\Inv{K}{\ph_s}$, and we complete the proof of
Theorem~\ref{main:A}. Throughout, $d$ is the Weierstrass degree of $s$, and $r_s$ is chosen as in
Lemma~\ref{lem:subst}. The same $r_s$ works over any finite extension of $K$, since the
Gauss norms of $s$ do not change.

\subsection{Extension to a fixed annulus}
An element of $\FrR_K$ is meromorphic on some outer annulus, which depends on the element.
We first show that the eigenvectors of $\ph_s$ with constant eigenvalue, and in particular
the elements of $\Inv{K}{\ph_s}$, are all meromorphic on the same annulus.

\begin{lemma}\label{lem:extend}
Let $E/K$ be a finite extension and let $\mu\in E^\times$.
If $f\in(\FrR_E)^{\ph_s=\mu}$, then $f$ extends uniquely
to a meromorphic function on $\cA(r_s,1)$. The identity
$f(s(T))=\mu f(T)$ holds on $\cA(r_s^{1/d},1)$.
\end{lemma}

\begin{proof}
Uniqueness and the last assertion follow from the identity theorem. To prove the existence, suppose
that $f$ is meromorphic on $\cA(r,1)$ with $r_s<r<1$, and put
$r'=\max(r^d,r_s)$. We claim that $f$ extends to $\cA(r',1)$. Indeed, let $\cA[a,b]\subset\cA(r',1)$
be a closed annulus
with radii in $|\C^\times|$. By Lemma~\ref{lem:subst}(3) we have a finite flat map
\[
  Y=s(T)\colon\cA[a^{1/d},b^{1/d}]\longrightarrow\cA[a,b]
\]
of degree $d$. Its source lies in $\cA(r,1)$, and we can therefore define
\[
            \tilde f(Y)=\frac{\mu}{d}\Tr_s(f(T)).
\]
These functions have coefficients in $E$ and are compatible with restriction, as we have seen after
Lemma~\ref{lem:finite}. Thus they define a
meromorphic function $\tilde f$ on $\cA(r',1)$. Near the outer boundary we have $f(T)=\mu^{-1}f(Y)$,
so that the trace of $f$ is $d\mu^{-1}f(Y)$. It follows that $\tilde f=f$ near the outer boundary,
and then on $\cA(r,1)$ by the
identity theorem. This proves the claim. Since $r^{d^n}\to0$, we reach $\cA(r_s,1)$ after finitely
many steps, as desired.
\end{proof}

The next lemma generalizes \cite[Prop.~3.4]{B}, and it will be used several times.

\begin{lemma}\label{lem:affine}
If $f\in\R_K$ satisfies $\ph_s(f)=\mu f+b$ with $\mu,b\in K$ and
$|\mu|=1$, then $f\in K$.
\end{lemma}

\begin{proof}
Subtracting the constant coefficient of $f$ changes only $b$.
We may therefore suppose that $f$ has zero constant coefficient, and we have to show
that $f=0$. For $\rho$ sufficiently close to $1$, Lemma~\ref{lem:subst}(2) gives
\[
  \|f\|_{\rho^d}
  =\inf_{c\in K}\|f-c\|_{\rho^d}
  =\inf_{c\in K}\|\mu f+b-c\|_\rho
  =\|f\|_\rho .
\]
Hence, for $\rho$ close enough to $1$, the norm of $f$ has the same value at the three radii
$\rho^{d^2}<\rho^d<\rho$. Suppose that $f\ne0$. A monomial of $f$ that attains the norm at
the middle radius has nonzero degree, and thus its norm is strictly larger at
one of the two outer radii. This is a contradiction.
\end{proof}

We now fix one closed annulus and show that the elements of $\Inv{K}{\ph_s}$ are controlled by
their poles on it.

\begin{lemma}\label{lem:fg}
Choose $r_s<r<1$ with $r\in|\C^\times|$ and put
$U=\cA[r,r^{1/d}]$.
\begin{enumerate}
\item Every $f\in\Inv{K}{\ph_s}$ without poles on $U$ is constant.
\item For an effective divisor $D$ over $K$ on $U$, the elements of $\Inv{K}{\ph_s}$
with polar divisor on $U$ bounded by $D$ form a
$K$-vector space of dimension at most $1+\deg D$.
\item If $f\in\Inv{K}{\ph_s}\setminus K$ has polar divisor $D_f$ on
$U$, then
\[
          [\Inv{K}{\ph_s}:K(f)]\le\deg D_f .
\]
In particular $\Inv{K}{\ph_s}$ is finitely generated over $K$ and has
transcendence degree at most one.
\end{enumerate}
\end{lemma}

\begin{proof}
(1) Suppose that $f\in\Inv{K}{\ph_s}$ has no poles on $U$, and let $x\in\cA(r^{1/d},1)$. Let $n\ge1$ be
the smallest integer with $|x|^{d^n}\le r^{1/d}$. By Lemma~\ref{lem:subst}(1), the points
$x,s(x),\ldots,s^{\circ(n-1)}(x)$ have the absolute values $|x|,|x|^d,\ldots,|x|^{d^{n-1}}$,
which are all greater than $r^{1/d}$, and $|s^{\circ n}(x)|=|x|^{d^n}>r$. Thus $s^{\circ n}$
maps $x$ into $U$, and $f=f\circ s^{\circ n}$ near $x$ by Lemma~\ref{lem:extend}. This implies
that $f$ has no pole at $x$. It follows that $f$ has no poles on $\cA(r,1)$. Therefore $f$ lies
in $\R_K^{\ph_s=1}$, and hence it is constant by Lemma~\ref{lem:affine}.

(2) Let $D=\sum_xm_xx$, where $x$ runs through finitely many closed points of $U$ over $K$.
Consider the map that sends a function $f$ as in~(2) to its principal parts at these
points, that is, to the coefficients of $(T-x)^{-1},\ldots,(T-x)^{-m_x}$ in the expansion of
$f$ at $x$, which lie in $K(x)$. This map is $K$-linear, and its kernel is $K$ by~(1). Since the
point $x$ contributes $m_x[K(x):K]$ dimensions to the target, the bound follows.

(3) By Lemma~\ref{lem:basic}(1), $f$ is transcendental over $K$.
Let $f_1,\ldots,f_l\in\Inv{K}{\ph_s}$ be linearly independent over $K(f)$,
and let the effective divisor $D$ bound their poles on $U$. Then, for every $m\ge0$, the
$l(m+1)$ functions $f_if^j$ with $1\le i\le l$ and $0\le j\le m$ are linearly
independent over $K$, and their poles on $U$ are bounded by $D+mD_f$. By~(2), this implies
that
$l(m+1)\le1+\deg D+m\deg D_f$ for all $m$. Dividing by $m$ and letting $m\to\infty$, we get
$l\le\deg D_f$, as desired. The last assertion is now clear.
\end{proof}

\subsection{Rationality and stabilization}\label{sec:genus}
We can now prove Theorem~\ref{main:B}. The proof has two parts. In Steps~1 to~4 we show that
$\Inv{K}{\ph_s}$, if it is different from $K$, is the
function field of a projective line. In Steps~5 to~7 we apply this result to all iterates of $s$. We
will see that the local degrees of a single
function $f\in\Inv{K}{\ph_s}\setminus K$ on a fixed annulus bound the order
of $\ph_s$ on each of the fields $\Inv{K}{\ph_s^n}$, and this implies that these fields stabilize.

\begin{proof}[Proof of Theorem~\ref{main:B}]
\emph{Step 1. The algebraic curve.}
Suppose that $\Inv{K}{\ph_s}\ne K$, and fix $f\in\Inv{K}{\ph_s}\setminus K$.
By Lemmas~\ref{lem:basic}(1) and~\ref{lem:fg}(3), $f$ is transcendental
over $K$ and $\Inv{K}{\ph_s}$ is a finite extension of $K(f)$. Therefore it is the function field
$K(C)$ of a
normal projective curve $C$ over $K$ \cite[Tag~0BXX]{Stacks}, namely of the normalization of the
projective line with coordinate $f$ in this extension.
The curve $C$ is smooth, since it is normal and $K$ has characteristic zero, and it is
geometrically integral, since $K$ is algebraically closed in $K(C)$ by
Lemma~\ref{lem:basic}(1). We have to show that $C$ is isomorphic to $\mathbf P^1_K$.

\smallskip
\emph{Step 2. From the annulus to the curve.}
By Lemma~\ref{lem:extend}, all elements of $K(C)$ are meromorphic functions on $\cA(r_s,1)$. For a
geometric point $x$ of this annulus,
let $\cO_x\subset K(C)$ be the ring of all $g\in K(C)$ that have no pole at $x$. We claim that
$\cO_x$ is the local ring of $C$ at a closed point $P_x$, and that $\deg P_x$ divides $[K(x):K]$.
Indeed, for every nonzero $g\in K(C)$ at least one of the functions $g$ and $1/g$ has no pole at
$x$, which means that $\cO_x$ is a valuation ring of $K(C)$ containing $K$. The evaluation
$g\mapsto g(x)$ is a homomorphism $\cO_x\to K(x)$, and its kernel is the maximal ideal of $\cO_x$.
If $\cO_x$ were equal to $K(C)$, we would get an embedding of $K(C)$ into $K(x)$, which is
impossible because $K(C)$ is transcendental over $K$. By the valuative criterion of properness,
$\cO_x$ dominates the local ring of $C$ at a point $P_x$, and this point is closed because
$\cO_x\ne K(C)$. The local ring at $P_x$ is a discrete valuation ring, and since valuation rings
are maximal for domination, it is equal to $\cO_x$. Moreover, the residue field of $\cO_x$ embeds
into $K(x)$, and the claim follows.

We have thus defined a map $x\mapsto P_x$ from the geometric points of $\cA(r_s,1)$ to the closed
points of $C$. If $r_s^{1/d}<|x|<1$, then $s(x)$ also lies in $\cA(r_s,1)$, and
Lemma~\ref{lem:extend} gives $\cO_x=\cO_{s(x)}$ and hence $P_x=P_{s(x)}$. We may therefore think
of $C$ as a quotient of the annulus by $s$, although we will not need this below.

\smallskip
\emph{Step 3. The curve $C$ has genus zero.}
Let $\vartheta$ be a regular differential on $C$. We have to show that $\vartheta=0$. Since $K(C)$
is finite and separable over $K(f)$, we can write
$\vartheta=y\,\mathrm df$ with $y\in K(C)$. We consider the function
\[
     a=y\,f'\in\FrR_K,\qquad f'=\mathrm df/\mathrm dT .
\]
We claim that $a$ is analytic on $\cA(r_s,1)$, and hence that $a\in\R_K$. Indeed, by
Lemma~\ref{lem:basic}(3) a pole of $a$ would be a geometric point $x$. Since
$\vartheta$ is regular at $P_x$, we can write $\vartheta=u\,\mathrm dv$ with $u,v\in\cO_x$. Now
$g\mapsto g'$ is a $K$-linear derivation of $K(C)$ with values in $\FrR_K$, and it follows that
$a=yf'=uv'$. But $u$ and $v'$ have no pole at $x$, which proves the
claim.

Moreover, we have $y\circ s=y$ and $f\circ s=f$, and by the chain rule this implies that
\begin{equation}\label{eq:invform}
       a(s(T))\,s'(T)=a(T)\qquad\text{on }\cA(r_s^{1/d},1).
\end{equation}
In other words, the differential $a(T)\,\mathrm dT$ does not change if we replace $T$ by $s(T)$.
Write $a=\sum_{m\in\Z}a_mT^m$. We next show that the residue $a_{-1}$ vanishes.
For this we compare the residues of both sides of \eqref{eq:invform}. We have
$a(s)s'=\sum_ma_ms^ms'$, and by Lemma~\ref{lem:subst}(2) this series converges for the Gauss norms
near the outer boundary, so that
residues can be taken term by term.
For $m\ne-1$ the function $s^ms'$ is the derivative of $s^{m+1}/(m+1)$, and therefore it has residue
zero. For $m=-1$ we write $s=cT^d(1+w)$ as in Lemma~\ref{lem:subst} and get
\[
 \frac{s'}{s}=\frac dT+\bigl(\log(1+w)\bigr)' ,
\]
where the logarithm converges since $\|w\|_\rho<1$ for $r_s\le\rho<1$. Thus $s'/s$ has residue $d$.
It follows that $d\,a_{-1}=a_{-1}$, and
therefore $a_{-1}=0$.

Now $a$ has a primitive in $\R_K$, namely
\[
 b=\sum_{m\ne-1}\frac{a_m}{m+1}T^{m+1}.
\]
Indeed, at every radius $\rho\in(r_s,1)$ the numbers $|a_m|\rho^m$ decay exponentially for
$m\to\pm\infty$, whereas $|1/(m+1)|$ grows at most linearly, so
that $b$ converges on $\cA(r_s,1)$. By \eqref{eq:invform} the derivative of $\ph_s(b)-b$ is zero,
and hence $\ph_s(b)-b\in K$ by
Lemma~\ref{lem:basic}(1). Now Lemma~\ref{lem:affine} implies that $b\in K$, and thus $a=b'=0$. Since
$f'\ne0$ by Lemma~\ref{lem:basic}(1), we get $y=0$. Therefore
$\vartheta=0$, as desired.

\smallskip
\emph{Step 4. A point of odd degree.}
A smooth and geometrically integral projective curve of genus zero is isomorphic to $\mathbf P^1_K$
as soon as it has a divisor of odd degree
\cite[Tag~0C6U]{Stacks}. It therefore suffices to find a closed point of odd degree on $C$. Choose
an odd integer $j$ so large that $|\pi_K|^{1/j}>r_s$, and let $x$ be a root of the Eisenstein
polynomial
$T^j-\pi_K$. Then $x$ is a geometric point of $\cA(r_s,1)$ with $[K(x):K]=j$. By Step~2, the degree
of $P_x$ divides $j$, and thus it is odd. It follows that
$C\cong\mathbf P^1_K$, and that $\Inv{K}{\ph_s}=K(C)$ is a rational function field in one variable
over $K$.

\smallskip
\emph{Step 5. The cyclic extensions.}
We now turn to the iterates of $s$. For each $n\ge1$, the map $\ph_s$ restricts to an automorphism
of the field $\Inv{K}{\ph_s^n}$, with inverse $\ph_s^{n-1}$. Its order $m_n$ divides $n$, and its
fixed
field is $\Inv{K}{\ph_s}$. By Artin's theorem, $\Inv{K}{\ph_s^n}$ is therefore
a cyclic extension of $\Inv{K}{\ph_s}$ of degree $m_n$, whose Galois
group is generated by $\ph_s$. In particular, if $\Inv{K}{\ph_s}=K$, then
Lemma~\ref{lem:basic}(1) gives $\Inv{K}{\ph_s^n}=K$ for every $n$,
and the theorem holds with $N=1$. From now on we suppose that $\Inv{K}{\ph_s}\ne K$, and we keep the
function $f$ of Step~1.

\smallskip
\emph{Step 6. A uniform bound.}
We claim that the integers $m_n$ are bounded. Fix $U=\cA[r,r^{1/d}]$ as in Lemma~\ref{lem:fg}, and
let $e_x(f)$ denote the local degree of $f$ at a geometric point $x$ of $U$. Then
\[
                  e_{\max}=\max_{x\in U}e_x(f)<\infty .
\]
Indeed, we have $e_x(f)=1+\ord_x(f')$ if $x$ is not a pole of $f$, and the nonzero
functions $f$ and $f'$ have only finitely many zeros and poles on $U$. We will show that $m_n\le
e_{\max}$ for every $n$.

The field $\Inv{K}{\ph_s^n}$ contains $f$, and by Steps~1 to~4, applied to $s^{\circ n}$, it is a
rational function field in one variable. Thus $\ph_s$ acts
on a generator by a linear fractional transformation of order $m_n$. The $m_n$-th power of a
representing matrix is scalar, and since the characteristic is
zero, it follows that the matrix is diagonalizable over a finite extension $E/K$. After a change of the
generator, Lemma~\ref{lem:basic}(2) therefore gives
\[
 \Inv{E}{\ph_s^n}=E(f_n),\qquad
 \ph_s(f_n)=\zeta f_n,\qquad \zeta\in E^\times
 \text{ of order }m_n .
\]
The fixed field of $\ph_s$ in $E(f_n)$ is $E(f_n^{m_n})$, because $E(f_n)$ has degree $m_n$ over the
latter field. In particular $f=R(f_n^{m_n})$ for some nonconstant
$R\in E(Z)$.

The point is now that $f_n$ is an eigenvector of $\ph_s$ itself, and not only of $\ph_s^n$. By
Lemma~\ref{lem:extend}, $f_n$ is therefore meromorphic on
$\cA(r_s,1)$, and we can use the same annulus $U$ for all $n$. The function $f_n^{m_n}$ is a
nonconstant element of $\Inv{E}{\ph_s}$, and by
Lemma~\ref{lem:fg}(1) over $E$ it has a pole $x$ on $U$. Then $f_n$ also has a pole at $x$. Since
local degrees are multiplicative and $z\mapsto z^{m_n}$ has local degree $m_n$ at $\infty$, we
obtain
\begin{equation}\label{eq:degreebound}
      m_n\le e_\infty(R)\cdot m_n\cdot e_x(f_n)=e_x(f)\le e_{\max},
\end{equation}
as claimed. Note that $R(\infty)$ may be finite. This is why we have bounded the local
degrees of $f$ at all points of $U$, and not only at its poles.

\smallskip
\emph{Step 7. Stabilization.}
Let $N$ be the maximum of the integers $m_n$, and choose $n_0$ with $m_{n_0}=N$. For every $n\ge1$,
the field
$\Inv{K}{\ph_s^{nn_0}}$ contains both $\Inv{K}{\ph_s^n}$ and
$\Inv{K}{\ph_s^{n_0}}$. Hence $m_{nn_0}$ is a multiple of both $m_n$
and $N$. By maximality it is equal to $N$, and therefore $m_n$ divides $N$.
This means that $\ph_s^N$ is the identity on every field $\Inv{K}{\ph_s^n}$, and it follows that
\[
          \bigcup_{n\ge1}\Inv{K}{\ph_s^n}=\Inv{K}{\ph_s^N}.
\]
The right hand side contains $\Inv{K}{\ph_s^{n_0}}$, so that the order of
$\ph_s$ on it is exactly $N$. By Step~5, it is a cyclic extension of $\Inv{K}{\ph_s}$ of degree $N$,
and its Galois group is generated by $\ph_s$. In this group $\ph_s^n$ and $\ph_s^{\gcd(n,N)}$
generate the same subgroup. Taking fixed fields, we get
$\Inv{K}{\ph_s^n}=\Inv{K}{\ph_s^{\gcd(n,N)}}$, which completes the proof.
\end{proof}

In particular $\Inv{K}{\ph_s^n}$ has degree $\gcd(n,N)$ over
$\Inv{K}{\ph_s}$. For the substitution of Theorem~\ref{main:A} we have $N=2$, and thus the two
fields alternate according to the parity of $n$. We also remark that the fixed annulus $U$ is
essential for the bound \eqref{eq:degreebound}. The rationality of the fields alone is
not sufficient, because $\mathrm{PGL}_2(K)$ may contain elements of arbitrarily large finite order.
For instance,
if $k=\overline{\F}_p$, the Teichm\"uller lifts give roots of unity in $K$ of every
order prime to $p$.

In Step~6 we used that a nonconstant element of $\Inv{K}{\ph_s}$ has a pole on $U$. In fact, it
takes every value there.

\begin{lemma}\label{lem:values}
Let $f\in\Inv{K}{\ph_s}\setminus K$ and $a\in\mathbf P^1(\overline K)$.
Then $f$ takes the value $a$ at a geometric point of every annulus $U$
as in Lemma~\ref{lem:fg}, and hence arbitrarily close to the outer boundary.
\end{lemma}

\begin{proof}
Choose a finite extension $E/K$ with $a\in\mathbf P^1(E)$, and put $g=1/(f-a)$ if $a$ is finite and
$g=f$ if $a=\infty$. Then $g$ is a nonconstant element of $\Inv{E}{\ph_s}$. By Lemma~\ref{lem:fg}(1)
over $E$, it has a pole on $U$, and
this pole is a geometric point by Lemma~\ref{lem:basic}(3). At this point $f$ takes the value $a$.
\end{proof}

\subsection{The counterexample}
We can now compute the fields $\Inv{K}{\ph_s^n}$ for the substitution constructed in
Section~\ref{sec:counter}.

\begin{prop}\label{prop:fields}
Let $s$ and $h$ be as in Theorem~\ref{thm:invariant}.
For every $n\ge1$,
\[
       \Inv{K}{\ph_s^{2n}}=K(h),\qquad
       \Inv{K}{\ph_s^{2n-1}}=K\bigl(h+\frac{1}{ph}\bigr).
\]
Together with Theorem~\ref{thm:invariant} and Proposition~\ref{prop:edges}(1),
this proves Theorem~\ref{main:A}.
\end{prop}

\begin{proof}
All identities in Theorem~\ref{thm:invariant} hold in $\FrR_K$,
and $h$ is not constant since it has a simple pole at the origin.
From $h\circ s=\frac{1}{ph}$ we get $h\in\Inv{K}{\ph_s^{2n}}$. By
Theorem~\ref{main:B}, $\Inv{K}{\ph_s^{2n}}=K(f)$ for some $f$, and therefore $h=R(f)$
for a nonconstant rational function $R$. We claim that $\deg R=1$.
Indeed, let $a\in\mathbf P^1(\overline K)$. By Lemma~\ref{lem:values}, applied to $s^{\circ2n}$,
there is a geometric point $x$ of an outer
annulus with $f(x)=a$. By Lemma~\ref{lem:Wronskian}, $h=R\circ f$ has local degree one at $x$, and
since local degrees are multiplicative, it follows that $R$ is unramified at $a$.
Thus $R$ is unramified everywhere, and the Riemann--Hurwitz formula gives $\deg R=1$, as claimed.
It follows that $\Inv{K}{\ph_s^{2n}}=K(h)$.

For the second equality, put $j=2n-1$. The field $\Inv{K}{\ph_s^{j}}$ consists of the
elements of $\Inv{K}{\ph_s^{2j}}=K(h)$ that are fixed by $\ph_s^{j}$. Since $j$ is odd, $\ph_s^j$ acts
on $K(h)$ by the involution
$h\mapsto\frac{1}{ph}$. The fixed field of this involution is $K(h+\frac{1}{ph})$, because it
contains this function and $h$ has degree two over
$K(h+\frac1{ph})$. This proves the second equality.
\end{proof}

\subsection{Other eigenvalues}
So far we have only considered the eigenvalue $1$. We finally compute, for the counterexample, the
eigenspaces
$\R_K^{\ph_s=\mu}$ when the eigenvalue $\mu$ is a power of $-s'$. We begin with two lemmas that
hold for every overconvergent substitution $s$.

\begin{lemma}\label{lem:norms}
Let $\mu\in\R_K$ and let $f\in\R_K^{\ph_s=\mu}$ be nonzero. Then $\mu$ is
bounded and $|\mu|_1\le1$. If $|\mu|_1=1$, then $f$ is bounded and
$\dim_K\R_K^{\ph_s=\mu}\le1$.
\end{lemma}

\begin{proof}
The first assertion is \cite[Prop.~3.3]{B}. Suppose now that $|\mu|_1=1$ and put
$j=\ord_T\bar\mu$. By \cite[Lemma~2.1]{B}, the monomial of degree $j$ is strictly dominant in
$\mu$ at every radius $\rho$ close to $1$, and therefore $\|\mu\|_\rho=\rho^j$. By
Lemma~\ref{lem:subst}(2), this implies that
$\|f\|_{\rho^d}=\rho^j\|f\|_\rho$. Iterating this formula, we get
\[
 \|f\|_{\rho^{1/d^n}}=\|f\|_\rho\,\rho^{-j(d^{-1}+\cdots+d^{-n})}.
\]
The right hand side stays bounded as $n\to\infty$. It follows that all coefficients of $f$
are bounded by the same constant, that is, $f\in\E_K^\dagger$. Therefore the quotient of two
nonzero elements of $\R_K^{\ph_s=\mu}$ is an eigenvector for the eigenvalue $1$ in the field
$\E_K^\dagger\subset\R_K$, and it is constant by Lemma~\ref{lem:affine}. Thus
$\dim_K\R_K^{\ph_s=\mu}\le1$.
\end{proof}

The second lemma describes the eigenspaces in the case where $\Inv{K}{\ph_s}$ is generated by a
quotient of two eigenvectors.

\begin{lemma}\label{lem:pairs}
Let $\mu\in\R_K$ and let $f_0,f_1\in\R_K^{\ph_s=\mu}$ be nonzero, without common zero on
some outer annulus. Suppose that $f_1/f_0$ is nonconstant and that
$\Inv{K}{\ph_s}=K(f_1/f_0)$. Then $0<|\mu|_1<1$ and, for every $n\ge0$,
\[
          \R_K^{\ph_s=\mu^n}=\bigoplus_{j=0}^nK\,f_0^{\,n-j}f_1^{\,j} .
\]
\end{lemma}

\begin{proof}
Since $f_0$ and $f_1$ are linearly independent, Lemma~\ref{lem:norms} and
the injectivity of $\ph_s$ imply that $0<|\mu|_1<1$. Now let
$f\in \R_K^{\ph_s=\mu^n}$ be nonzero. Then $f/f_0^{\,n}$ lies in $\Inv{K}{\ph_s}$, and therefore we
have
\[
                   f=f_0^{\,n}\,R(f_1/f_0)\qquad\text{for some }R\in K(Z).
\]
We claim that $R$ is a polynomial of degree at most $n$. To see this, choose an outer
annulus on which this identity holds, $f,f_0,f_1$ are
analytic, and $f_0,f_1$ have no common zero. By Lemma~\ref{lem:values},
$f_1/f_0$ takes every value in $\mathbf P^1(\overline K)$ there. At a point where its
value is finite we have $f_0\ne0$, which implies that $R$ has no finite pole. Thus $R$ is a
polynomial.
At a pole $x$ of $f_1/f_0$ of order $e$, the function $f_1$ is nonzero and $f_0$
has a zero of order $e$. Therefore $\ord_x f=e(n-\deg R)\ge0$, and it follows that
$\deg R\le n$, as claimed.

This proves that $f$ lies in the indicated span. Conversely, the products
$f_0^{\,n-j}f_1^{\,j}$ belong to $\R_K^{\ph_s=\mu^n}$, and they are linearly
independent because $f_1/f_0$ is transcendental over $K$.
\end{proof}

If $\Inv{K}{\ph_s}\ne K$, then a pair as in Lemma~\ref{lem:pairs} always exists, as in
the proof of \cite[Prop.~3.2]{B}. Indeed, by Theorem~\ref{main:B} we have
$\Inv{K}{\ph_s}=K(f)$ for some $f$, and we can write $f=f_1/f_0$ with $f_0,f_1$ coprime in
the B\'ezout domain $\R_K$. Then $f_0\,\ph_s(f_1)=f_1\,\ph_s(f_0)$ implies that
$f_0\mid\ph_s(f_0)$ and $f_1\mid\ph_s(f_1)$ with the same quotient $\mu$. For the
counterexample we can give such a pair explicitly.

\begin{prop}\label{prop:eigen}
Let $s$ be the substitution of Theorem~\ref{thm:invariant}.
Put
\[
     f_0=\frac{\Phi_0\Phi_1}{\Wr},\qquad f_1=\frac{\Phi_1^2+p\Phi_0^2}{\Wr},\qquad\mu=-s' .
\]
Then $|\mu|_1=p^{-1}$ and
$\R_K^{\ph_s=(-s')^n}=\bigoplus_{j=0}^nK\,f_0^{\,n-j}f_1^{\,j}$ for
every $n\ge0$. In particular $\dim_K\R_K^{\ph_s=-s'}=2$.
\end{prop}

\begin{proof}
We first compute how $\ph_s$ acts on $\Wr$. For this we take each side of \eqref{matrixrow} as the
first row of a $2\times2$ matrix and its derivative as the second row,
and we compare the determinants. On the left side we get $\Phi_1\cdot
p\Phi_0'-p\Phi_0\cdot\Phi_1'=-p\Wr$. On the right side, the second row is
the sum of $\lambda'\cdot(\Phi_0\circ s,\Phi_1\circ s)$, which is proportional to the first row and
does not contribute, and
$\lambda s'\cdot(\Phi_0'\circ s,\Phi_1'\circ s)$. It follows that
\begin{equation}\label{detrow}
           \lambda^2\,s'\,(\Wr\circ s)=-p\,\Wr .
\end{equation}
By Theorem~\ref{thm:invariant}(4), the numerators of $f_0$ and $f_1$ are eigenvectors for the eigenvalue
$p/\lambda^2$. Together with \eqref{detrow}, this implies that
$\ph_s(f_i)=-s'f_i$ for $i=0,1$.

We now apply Lemma~\ref{lem:pairs} to this pair. By Lemma~\ref{lem:Wronskian} and
Theorem~\ref{thm:invariant}(4), $f_0$ and $f_1$ are analytic on $\cA[0,1)$ and have no
common zero. Moreover, the quotient
\[
   \frac{f_1}{f_0}=\frac{\Phi_1}{\Phi_0}+\frac{p\Phi_0}{\Phi_1}=p\Bigl(h+\frac{1}{ph}\Bigr)
\]
generates $\Inv{K}{\ph_s}$ by Proposition~\ref{prop:fields}. Therefore Lemma~\ref{lem:pairs}
gives the decomposition. Finally, all
coefficients of $s'=pT^{p-1}+p(\omega/T)'$ are divisible by $p$, and the
coefficient of $T^{p-1}$ is $p(1+p\,\omega_{p+1})$. This implies that $|s'|_1=p^{-1}$, which
completes the proof.
\end{proof}

\begin{remark}\label{rem:bound}
For the Frobenius lift $P=s\circ s$ of Theorem~\ref{main:D}, the bound of
\cite[Prop.~3.5]{B} is attained for every power of $P'$. Indeed, put
$\mu_1=p/(\lambda\cdot\lambda\circ s)$. Then $\Phi_0$ and $\Phi_1$
lie in $\R_K^{\ph_P=\mu_1}$, they have
no common zero, and $\Inv{K}{\ph_P}=K(\Phi_0/\Phi_1)$. By Lemma~\ref{lem:pairs}, it follows
that
$\R_K^{\ph_P=\mu_1^{2n}}=\bigoplus_{j=0}^{2n}K\,\Phi_0^{2n-j}\Phi_1^j$. Moreover, \eqref{detrow} at
$T$ and at $s(T)$ gives
$P'=\mu_1^2\,\Wr/(\Wr\circ P)$, and therefore multiplication by $\Wr^{-n}$ identifies
$\R_K^{\ph_P=\mu_1^{2n}}$ with $\R_K^{\ph_P=(P')^n}$. Hence
$\dim_K\R_K^{\ph_P=(P')^n}=2n+1$. We now compare this with Berger's bound. Since
$\bar P=T^{p^2}\in k[[T^p]]$, the
substitution $P$ is a $p$-power lift in the sense of \cite{B}. The valuation of $(P')^n$ is
$n$ times that of $P'$, which implies that
the least admissible integer in Berger's bound is $2n+2$. Thus the
dimension bound of \cite[Prop.~3.5]{B} for $\mu=(P')^n$ is exactly
$2n+1$.
\end{remark}

\section{The field of norms and the Galois action}\label{sec:tower}

In this section we prove Theorem~\ref{main:D}. Here and up to Section~\ref{sec:kedlaya}, $s$ and
$h$ are as in Theorem~\ref{thm:invariant}, and we keep the notation introduced before
Theorem~\ref{main:D}. Thus $K=\Q_{p^2}$, $q=p^2$ and $k=\F_{p^2}$. We write $f^\iota$ for the
series obtained by applying $\iota$ to the coefficients of a series $f$, and for
$\alpha\in\cO_K^\times$ we put $\eta_\alpha=\alpha/\iota(\alpha)$.

The strategy is as follows. The group $\cO_K^\times$ acts on the open disk $\cA[0,1)$, and the period
map $h$ is equivariant for this action. We show that $s$ commutes with the action up to the
conjugation $\iota$ (Lemma~\ref{lem:equiv}), and that $s$ maps the zeros of $\Phi_0$ and $\Phi_1$ to
each other (Lemma~\ref{lem:levels}). By \cite{Yu}, these zeros generate the extension
$L$. A compatible system of zeros therefore gives a uniformizer of the field of norms of $L/K$, on
which the Galois group acts by the same power series as $\cO_K^\times$ acts on the disk. Finally, we
pass to
the fixed field of $\Delta$ and obtain the anticyclotomic extension.

\subsection{The two extensions}
We first recall the description of the extensions $L$ and $\Kac$ defined in the introduction.
Let $K_{\rm LT}$ be the Lubin--Tate extension of $K$ for the uniformizer $p$. The character
$\chi_{\rm LT}$ identifies $\Gal(K_{\rm LT}/K)$ with $\cO_K^\times$, and the kernel of
$\eta$ corresponds to $\Z_p^\times$. Thus $L$ is the subfield of $K_{\rm LT}$ fixed by
$\Z_p^\times$. By functoriality of local reciprocity \cite[Ch.~XIII, Prop.~11]{Serre},
$\iota$ acts on $\Gal(L/K)\simeq\cO_K^\times/\Z_p^\times$ by $\alpha\mapsto\iota(\alpha)$, and this is
the inversion because $\alpha\,\iota(\alpha)\in\Z_p^\times$.

Since $K/\Q_p$ is unramified, Hilbert's Theorem~90 shows that the map
$\alpha\mapsto\eta_\alpha$ identifies $\cO_K^\times/\Z_p^\times$ with the group of elements of
norm one in $\cO_K^\times$. Therefore $\Delta$ corresponds to the roots of unity of norm one in
$K$, that is, to $\mu_{p+1}$ for odd $p$ and to $\mu_6$ for $p=2$. Up to finite groups,
$\cO_K^\times$ and $\Z_p^\times$ are free $\Z_p$-modules of rank two and one
\cite[Ch.~XIV, Prop.~10]{Serre}, and it follows that $\Gal(\Kac/K)\simeq\Z_p$. Thus $\Kac$ is a
$\Z_p$-extension of $K$ on whose Galois group $\iota$ acts by inversion. For odd $p$ it is the
only one with this property \cite[\S1, p.~5]{P}.

\subsection{The action on the deformation disk}

We now introduce the series $\gamma_\alpha$ of Theorem~\ref{main:D}. By Remark~\ref{rem:GH},
$[\Phi_0:\Phi_1]$ is the Gross--Hopkins period map in
height two. We use \cite[\S25]{HG} for the base field $\Q_p$, the uniformizer $p$ and
the quadratic extension $K$, with $T$ as deformation parameter. The affine coordinate
$w$ of loc.\ cit.\ is then $\Phi_1/\Phi_0=1/h$. The action of the unramified torus on the
formal deformation disk fixes the origin. For $\alpha\in\cO_K^\times$
it is given by an integral series $\gamma_\alpha\in T\cO_K[[T]]$ with
\begin{equation}\label{gamma}
  h\circ\gamma_\alpha=\eta_\alpha h .
\end{equation}
Indeed, these are the action and equivariance of
\cite[Props.~14.7, 14.13, 23.5 and (25.11)--(25.13)]{HG}, where one takes
$\beta=0$ in (25.13), and the identity there extends from a neighborhood
of zero to $\cA[0,1)$ by the identity theorem. Since $1/h=T+O(T^2)$, the relation \eqref{gamma}
determines $\gamma_\alpha$ uniquely, and the linear coefficient of $\gamma_\alpha$ is
$\eta_\alpha^{-1}$.
Moreover, the action is continuous in the coefficients, has kernel $\Z_p^\times$,
and satisfies
\[
 \gamma_\alpha\circ\gamma_\beta=\gamma_{\alpha\beta},
 \qquad \gamma_\alpha^\iota=\gamma_{\iota(\alpha)} .
\]
The next lemma shows that $s$ commutes with this action up to the conjugation $\iota$.

\begin{lemma}\label{lem:equiv}
On $\cA(r_0,1)$ we have
\begin{equation}\label{sgamma}
               s\circ\gamma_\alpha=\gamma_{\iota(\alpha)}\circ s .
\end{equation}
\end{lemma}

\begin{proof}
Put $T_\alpha=\gamma_\alpha(T)$. Since the coefficients of $\gamma_\alpha$ are integral and its linear
coefficient is a unit, $T\mapsto T_\alpha$ is an automorphism of every closed annulus
$\cA[a,b]\subset\cA(r_0,1)$ which preserves absolute values. We may therefore use $T_\alpha$ as a
parameter on these annuli, and the idea is to apply the uniqueness in Proposition~\ref{prop:branch} in
this parameter.

We first claim that both sides of \eqref{sgamma} are of the form considered in
Section~\ref{sec:branch}, that is, they can be written as
\[
   T_\alpha^p+p\omega_i/T_\alpha\quad(i=1,2),\qquad
   \|\omega_i\|_\rho\le1\quad\text{for all }r_0<\rho<1 .
\]
For the left side this is clear, with $\omega_1=\omega\circ\gamma_\alpha$. For the right side, recall
that $\gamma_{\iota(\alpha)}=\gamma_\alpha^\iota$. Since $\iota$ lifts the Frobenius of $k$, we have
$\gamma_\alpha^\iota(T^p)\equiv\gamma_\alpha(T)^p=T_\alpha^p$ modulo $p$. Moreover, the coefficients of
$\gamma_\alpha^\iota$ are integral, and therefore
\[
 \|\gamma_\alpha^\iota(s(T))-\gamma_\alpha^\iota(T^p)\|_\rho
       \le\|s-T^p\|_\rho=|p|/\rho .
\]
This proves the claim.

Next we show that both sides of \eqref{sgamma} have the same image under $h$. Indeed, the relations
$h\circ s=\frac1{ph}$ and \eqref{gamma} give
\[
   h\circ s\circ\gamma_\alpha=\frac{1}{p\,(h\circ\gamma_\alpha)}=\frac1{p\,\eta_\alpha h}
   =\eta_{\iota(\alpha)}\cdot\frac1{ph}=h\circ\gamma_{\iota(\alpha)}\circ s .
\]
Thus, if $Y$ is one of the two sides of \eqref{sgamma}, then $h(Y)=\frac{1}{p\,h(T_\alpha)}$. As we
saw in
Section~\ref{sec:branch}, this means that $B(T_\alpha,\omega_i)=0$ for $i=1,2$. By the uniqueness in
Proposition~\ref{prop:branch}, we obtain $\omega_1=\omega_2$, as desired.
\end{proof}

\subsection{Quasi-canonical liftings}\label{sec:zeros}

We now turn to the zeros of the periods. For $n\ge1$ put
\[
 \cO_n=\Z_p+p^n\cO_K,\qquad
 e_n=[\cO_K^\times:\cO_n^\times]=(p+1)p^{n-1}.
\]
We read the index of $\Phi_i$ modulo $2$. Thus $\Phi_{n-1}$ is $\Phi_0$ for odd $n$ and
$\Phi_1$ for even $n$. We recall the
following facts about the quasi-canonical liftings of level $n$.
\begin{enumerate}
\item On the circle $\vp(T)=1/e_n$ the function $\Phi_{n-1}$ has $e_n$ simple zeros. We
call them the \emph{zeros of level $n$}.
They parametrize the quasi-canonical liftings with endomorphism
order $\cO_n$. As $n$ varies, these points and the simple zero of $\Phi_1$
at $0$ exhaust the zeros of $\Phi_0$ and $\Phi_1$ in $\cA[0,1)$
\cite[(25.8)--(25.9) and the paragraph following]{HG},
\cite[\S6, p.~302 and \S11, p.~312]{Yu}.
\item For any zero $t$ of level $n$, the field $L_n=K(t)$ is the ring class
field corresponding to $p^\Z\cO_n^\times$, and $t$ is a uniformizer
\cite[Th.~1 and \S6, p.~302]{Yu}. Thus $L_n/K$ is totally ramified
of degree $e_n$ and $\bigcup_n L_n=L$. The zeros of level $n$ form one conjugacy
class over $K$. They also form one conjugacy class over $\Q_p$, since $\vp(t)=1/e_n$ and
$\Phi_{n-1}$ has coefficients in $\Q_p$.
\item For $\alpha\in\cO_K^\times$ the series $\gamma_\alpha$ permutes the zeros of level $n$.
This action is transitive, and the stabilizer of each zero is
$\cO_n^\times=\Z_p^\times(1+p^n\cO_K)$ \cite[Th.~3.2 and Rem.~3.3]{We}, see also
\cite[second corollary to Th.~1]{Yu}. Here the embedding of $K$ into the endomorphism algebra
depends on the parity of $n$, but the two embeddings differ by $\iota$, and
$\iota(\cO_n)=\cO_n$.
\end{enumerate}

We can now describe the action of $s$ on the zeros.

\begin{lemma}\label{lem:levels}
For every $n\ge1$, the substitution $s$ sends the zeros of level $n+1$ onto the zeros of
level $n$. It sends the zeros of level $1$ to zero.
\end{lemma}

\begin{proof}
By Theorem~\ref{thm:invariant}(3), the function $\lambda$ has no zeros on $\cA(r_0,1)$. Therefore
\eqref{matrixrow} shows that $s$ maps the zeros of $\Phi_0$ in this annulus to zeros of $\Phi_1$, and
conversely. Let $t$ be a zero of level $n+1$. Then $t$ is a zero of $\Phi_n$, and it follows that $s(t)$
is a zero of $\Phi_{n-1}$. Moreover, by \eqref{modulus} we have $\vp(s(t))=p/e_{n+1}=1/e_n$. Thus $s(t)$
is a zero of level $n$. The surjectivity follows from \eqref{sgamma} and the transitivity in~(3).

Now let $t$ be a zero of level $1$. Then $s(t)$ is
a zero of $\Phi_1$ of absolute value at most $|p|^{p/(p+1)}$. But
all nonzero zeros of $\Phi_1$ have strictly larger absolute value, and therefore $s(t)=0$.
\end{proof}

By Lemma~\ref{lem:levels} we can choose zeros $t_n$ of level $n$ with
$s(t_{n+1})=t_n$ for all $n\ge1$. We use them to describe the Galois group of $L/K$. We claim that the
rule
\begin{equation}\label{label}
       \sigma_\alpha(t_n)=\gamma_{\iota^{n-1}(\alpha)}(t_n)
\end{equation}
defines an isomorphism
$\cO_K^\times/\Z_p^\times\simeq\Gal(L/K)$, $\alpha\mapsto\sigma_\alpha$.
Indeed, at level $n$ the right side is a conjugate of the generator $t_n$ of $L_n$,
and therefore it determines an automorphism of $L_n/K$. Since the series $\gamma_\alpha$ commute
with each other and have coefficients in $K$, the resulting map from $\cO_K^\times$ to $\Gal(L_n/K)$
is a homomorphism. By~(3) it is surjective with kernel
$\cO_n^\times$. If we apply $s$ to \eqref{label} for $n+1$ and use \eqref{sgamma} and $\iota^2=1$,
we get
\eqref{label} for $n$, so that these maps are compatible for varying $n$. Since
$\bigcap_n\cO_n^\times=\Z_p^\times$, the claim follows.
We will see in Proposition~\ref{prop:period} that
$\sigma_\alpha$ is equal to the element $g_\alpha$ defined by $\chi_{\rm LT}$
in the introduction.

\subsection{The field of norms}\label{sec:fon}

We next relate the zeros $t_n$ to the field of norms $X_K(L)$ of $L/K$, which we view inside
the tilt $\tE$ of $\Cp$. Let $\tE^+$ be the valuation ring of $\tE$. For $y\in\tE$ we write
$y^\sharp$ for its
image under the multiplicative map $\tE\to\Cp$, and we put
$y^{(j)}=(y^{p^{-j}})^\sharp$ and $\vflat(y)=\vp(y^\sharp)$. Set
\[
  \delta=1/p,\qquad I_\delta=\{y\in\cO_{\Cp}:\vp(y)\ge\delta\}.
\]
As in \cite[\S3]{B14}, we identify $\tE^+$ with $\varprojlim_{y\mapsto y^p}\cO_{\Cp}/I_\delta$ by
means of the coordinates $y^{(j)}\bmod I_\delta$.

We now recall how the field of norms is embedded into $\tE$. Let $K_\infty/K$ be an infinite
totally ramified abelian $p$-adic Lie extension. By a theorem of Sen it is strictly APF
\cite[1.2.2]{W}. Therefore it is the union of its tower of elementary extensions
$K_1\subset K_2\subset\cdots$, where $K_1/K$ is the maximal tame subextension \cite[1.4.1]{W}.
Suppose that $[K_{n+1}:K_n]=p$ for all $n\ge1$. Then Wintenberger's embedding
\cite[Prop.~4.2.1]{W} identifies $X_K(K_\infty)$ with a subfield of $\tE$, compatibly with the
action of $\Gal(K_\infty/K)$. By \cite[Cor.~4.12]{CD}, its valuation ring consists of
all $y\in\tE^+$ such that for every $n\ge1$ the coordinate $y^{(n-1)}$ is congruent to an
element of $\cO_{K_n}$ modulo elements of valuation at least $\delta'$, where
$0<\delta'\le\delta$ is sufficiently small (see also \cite[Th.~1.3.2]{Sch}).

In particular, compatible uniformizers in the tower give a uniformizer of the field of norms. More
precisely, suppose that $\pi_n$ are uniformizers of $K_n$ with
$\pi_{n+1}^p\equiv\pi_n\bmod I_\delta$ for all $n\ge1$. Then the element $y\in\tE^+$ with
$y^{(n-1)}\equiv\pi_n\bmod I_\delta$ for all $n\ge1$ is a uniformizer of $X_K(K_\infty)$.
Indeed, it lies in the valuation ring, and for large $n$ the valuation of $y^{(n-1)}$ is
$\vp(\pi_n)$, which is the smallest positive valuation of an element of $\cO_{K_n}$.

We apply this to $L/K$. By local class field theory \cite[Ch.~XV, Th.~2]{Serre}, the
ramification groups of $\Gal(L/K)$ in the upper numbering are the images of the groups
$1+p^n\cO_K$. Therefore $(L_n)_{n\ge1}$ is the tower of elementary extensions of $L/K$. The
zeros $t_n$ are uniformizers of the fields $L_n$. Since $t_n=s(t_{n+1})$, the required congruence
follows from
\[
 \vp(t_n-t_{n+1}^p)
  =\vp\bigl(p\,\omega(t_{n+1})/t_{n+1}\bigr)
  =1-1/e_{n+1}>\delta .
\]
Thus $X_K(L)$ has a uniformizer $x$ with
\begin{equation}\label{xcoord}
      x^{(n-1)}\equiv t_n\pmod{I_\delta}\quad(n\ge1),\qquad
      \vflat(x)=1/(p+1).
\end{equation}
Here the valuation follows from $\vp(t_1)=1/(p+1)<\delta$. We can now prove the first part of
Theorem~\ref{main:D}.

\begin{proof}[Proof of Theorem~\ref{main:D}(1)]
We first show that the Galois group acts on $x$ by the series $\gamma_\alpha$.
We identify the residue field with $k$ at level $1$. Then a constant $a\in k$
has coordinate $[a^{p^{1-n}}]=\iota^{n-1}([a])$ modulo $I_\delta$ at
level $n$, where brackets denote Teichm\"uller lifts. It follows that for every
$f\in\cO_K[[T]]$ we have
\[
   (\bar f(x))^{(n-1)}
          \equiv f^{\iota^{n-1}}(t_n)\pmod{I_\delta},
\]
since only finitely many terms contribute at each level. We apply this to
$f=\gamma_\alpha$. By \eqref{label}, the right side is then equal to $\sigma_\alpha(t_n)$, which by
\eqref{xcoord} is
congruent to $g(x)^{(n-1)}$ if $g|_L=\sigma_\alpha$. Therefore we get
\begin{equation}\label{eq:galaction}
     g(x)=\bar\gamma_\alpha(x)\qquad
      (g\in G_K,\ g|_L=\sigma_\alpha).
\end{equation}

We next consider the Frobenius. Applying \eqref{sgamma} twice, we see that $P=s\circ s$
commutes with every $\gamma_\alpha$. By Lemma~\ref{lem:subst} it is overconvergent,
and it reduces to $T^{q}$. Since we also have $\gamma_\alpha\circ\gamma_\beta=\gamma_{\alpha\beta}$, the
series $\gamma_\alpha$ and $P$ define an overconvergent lift of the field of norms of $L/K$, in which
$\sigma_\alpha$ acts by $\gamma_\alpha$. Moreover, we have $\Inv{K}{\ph_s^2}=K(h)$ by
Proposition~\ref{prop:fields}. It remains to know that
$\sigma_\alpha=g_\alpha$. This is part of Proposition~\ref{prop:period}, whose
proof uses only \eqref{xcoord} and \eqref{eq:galaction} from this
subsection.
\end{proof}

\subsection{The anticyclotomic tower}

We finally descend from $L$ to its subfield $\Kac=L^\Delta$. In this subsection $p$ is odd. We will
see that
$\Delta$ acts on the parameter $T$ by the rotations $T\mapsto\zeta T$ with $\zeta\in\mu_{p+1}$, and this
is why the parameter for $\Kac$ is $X=T^{p+1}$. For $\zeta\in\mu_{p+1}$ we have
\begin{equation}\label{tame}
     \Phi_0(\zeta T)=\Phi_0(T),\qquad \Phi_1(\zeta T)=\zeta \Phi_1(T).
\end{equation}
Indeed, since $p^n\equiv(-1)^n$ modulo $p+1$, the recursion \eqref{eq:recursion} shows by induction that
$a_n(\zeta T)=a_n(T)$ for even $n$ and $a_n(\zeta T)=\zeta a_n(T)$ for odd $n$, and \eqref{tame} follows
by passing to the limit in \eqref{eq:periodlimits}. In particular we have $h(\zeta
T)=\zeta^{-1}h(T)$. By
the uniqueness in \eqref{gamma}, this implies that $\gamma_{[a]}(T)=[a^{p-1}]T$ for $a\in k^\times$, and
thus we obtain all rotations $T\mapsto\zeta T$. Since $\iota(\zeta)=\zeta^p=\zeta^{-1}$, we now get
$s(\zeta T)=\zeta^{-1}s(T)$ from \eqref{sgamma}, and every
$\gamma_\alpha$ commutes with the rotations. It follows that
\[
  S(T^{p+1})=s(T)^{p+1},\qquad G_\alpha(T^{p+1})=\gamma_\alpha(T)^{p+1},\qquad
  H(T^{p+1})=h(T)^{p+1}
\]
define series or meromorphic functions of $X$. In particular $S$ is an
overconvergent substitution over $\Q_p$ with $\bar S=X^p$, the series
$G_\alpha\in X\cO_K[[X]]$ has linear coefficient $\eta_\alpha^{-(p+1)}$,
and $H$ has a simple pole at zero. Moreover, the relations between $s$, $\gamma_\alpha$ and $h$
imply that
\begin{equation}\label{descending}
 S\circ G_\alpha=G_\alpha^\iota\circ S,\qquad
 H\circ S=\frac1{p^{p+1} H},\qquad H\circ G_\alpha=\eta_\alpha^{p+1} H .
\end{equation}
We can now deduce the fields $\Inv{K}{\ph_S^n}$ from the corresponding fields for $s$.

\begin{prop}\label{prop:fieldsS}
For every $n\ge1$ we have
\[
 \Inv{K}{\ph_S^{2n}}=K(H),\qquad
 \Inv{K}{\ph_S^{2n-1}}=K\Bigl(H+\frac1{p^{p+1} H}\Bigr).
\]
\end{prop}

\begin{proof}
If we substitute $X=T^{p+1}$, then $\Inv{K}{\ph_S^{2n}}$ is embedded into the subfield of
$\Inv{K}{\ph_s^{2n}}$ consisting of the functions that do not change under $T\mapsto\zeta T$ for
$\zeta\in\mu_{p+1}$. By Proposition~\ref{prop:fields} and
\eqref{tame}, this subfield is $K(h)^{\mu_{p+1}}=K(h^{p+1})$. Conversely, $H$ is fixed by
$\ph_S^{2n}$ by
\eqref{descending}, and the substitution sends it to $h^{p+1}$. This implies the first
equality. For the odd iterates, we take the elements fixed by
the involution $H\mapsto1/(p^{p+1}H)$ of $K(H)$, as in the proof of
Proposition~\ref{prop:fields}.
\end{proof}

We now have everything we need to prove the second part of Theorem~\ref{main:D}.

\begin{proof}[Proof of Theorem~\ref{main:D}(2)]
We first find a uniformizer of the field of norms of $\Kac/K$. Since the upper numbering of the
ramification groups is compatible with quotients \cite[Ch.~IV, Prop.~14]{Serre},
$(L_n^\Delta)_{n\ge1}$ is the tower of elementary extensions of $\Kac/K$. By \eqref{label} and the
formula for $\gamma_{[a]}$ above,
the subgroup $\Delta$ acts on $t_n$ by the $p+1$
rotations, and therefore $t_n^{p+1}$ belongs to $L_n^\Delta$. Since the rotations act
faithfully at each
level, we have $[L_n^\Delta:K]=p^{n-1}$. Moreover $\vp(t_n^{p+1})=1/p^{n-1}$, and it follows
that $t_n^{p+1}$ is a uniformizer of $L_n^\Delta$. By the congruences for $t_n$ and $x$ in
Section~\ref{sec:fon}, we also have
\[
   t_{n+1}^{p(p+1)}\equiv t_n^{p+1}\bmod I_\delta,\qquad
   (x^{p+1})^{(n-1)}\equiv t_n^{p+1}\bmod I_\delta .
\]
By the criterion given there, this implies that
$x^{p+1}$ is a uniformizer of $X_K(\Kac)$ inside $\tE$.

It remains to check the properties of a lift. The series $G_\alpha$ depends only on the class
of $\alpha$ modulo $\Delta$.
Raising \eqref{eq:galaction} to the power $p+1$, we get
$g(x^{p+1})=\bar G_\alpha(x^{p+1})$ for $g|_L=\sigma_\alpha$. By \eqref{descending},
$S\circ S$ commutes with every $G_\alpha$. It is overconvergent and reduces to
$X^{q}$. Therefore these series define an overconvergent lift of the field of norms of $\Kac/K$, and
we have
$\Inv{K}{\ph_S^2}=K(H)$ by Proposition~\ref{prop:fieldsS}, as desired.
\end{proof}

\section{Periods and locally analytic vectors}\label{sec:periods}

In this section we first identify the value of $h$ at the lifted parameter with a quotient
of Lubin--Tate periods. We then use the explicit lifts of Theorem~\ref{main:D} and the cyclotomic
extension to examine some arguments of
\cite{P} and \cite{K}. Until Section~\ref{sec:kedlaya} we keep
$K=\Q_{p^2}$ and $q=p^2$. Recall that $x\in\tE$ is the
uniformizer of $X_K(L)$ in \eqref{xcoord}, with $\vflat(x)=1/(p+1)$.

\subsection{Witt vectors and periods}
We first recall the period rings that we need, following \cite{CC}, \cite{FF} and \cite{KN}.
Recall that $\tA=W(\tE)$, and put $\Ainf=W(\tE^+)$.
The Witt vector Frobenius $\ph$ acts on $K=W(\F_{p^2})[1/p]$ by
$\iota$. Therefore the Frobenius $\ph_q=\ph^2$ is $K$-linear. The action of
$G_K$ commutes with both.

\paragraph{Overconvergent Witt vectors.}
For $a\in\tE$ let $[a]$ denote its
Teichm\"uller lift. An element $y\in\tA$ has a unique Teichm\"uller
expansion $y=\sum_{j\ge0}p^j[y_j]$ with digits $y_j\in\tE$.
For $r>0$ put
\[
  w_r(y)=\inf_{j\ge0}\{j+r\,\vflat(y_j)\},\qquad |y|_r=p^{-w_r(y)}
\]
and
\[
 \begin{aligned}
 W^{r-}(\tE)&=\{y\in \tA:w_r(y)>-\infty\},\\
 W^{r}(\tE)&=\{y\in \tA:j+r\,\vflat(y_j)\longrightarrow+\infty\}.
 \end{aligned}
\]
Here we follow the radius convention of \cite[\S1.7]{KN}. By
\cite[Lemmas~1.7.2 and~1.7.4, Exercise~1.7.6]{KN}, $|\cdot|_r$ is a
multiplicative norm on $W^{r-}(\tE)$, both rings are complete for this
norm, and $W^{r-}(\tE)\subset W^{r'}(\tE)$ for $0<r'<r$. It follows that the ring of
overconvergent Witt vectors \cite[\S II.1]{CC} is
\[
 \tA^\dagger=\bigcup_{r>0}W^{r}(\tE)
             =\bigcup_{r>0}W^{r-}(\tE).
\]
We have $w_{r/p}(\ph(y))=w_r(y)$, and $w_r(g(y))=w_r(y)$ for $g\in G_K$. Moreover, for
$y\in p^j\tA$ with $j\ge0$, \cite[Rem.~1.7.3]{KN} applied to $p^{-j}y$ gives
\begin{equation}\label{shrink}
 w_{r'}(y)\ge \frac{r'}r\,w_r(y)+\Bigl(1-\frac{r'}r\Bigr)j\qquad (0<r'\le r).
\end{equation}

\paragraph{The ring $\mathbf B$ and the Lubin--Tate period.}
We also need rings in which $p$ is inverted.
Let $\mathbf B^{\rm b}\subset\tA[1/p]$ be the subring of elements
$\sum_{j\gg-\infty}p^j[y_j]$ with $\inf_j\vflat(y_j)>-\infty$. For
$0<r_1\le\infty$ let $\mathbf B_{(0,r_1)}$ be its completion for the norms
$|\cdot|_r$ with $0<r<r_1$, and put $\mathbf B=\mathbf B_{(0,\infty)}$. This is the
ring $B$ of \cite[Def.~1.5]{FF} for the field $K$ and the uniformizer $p$, with Frobenius
$\ph_q$.
The norms are multiplicative and log convex in $r$, and the restriction
maps to shorter intervals are injective
\cite[Prop.~1.4]{FF}, \cite[Lemmas~4.2.3 and~5.2.5]{KL}.
In particular $\mathbf B_{(0,r_1)}$ is a domain.
For $r_1<\infty$ the expansion of each element of $W^{r_1-}(\tE)$
converges in $\mathbf B_{(0,r_1)}$ by \eqref{shrink}, which gives an embedding of
$W^{r_1-}(\tE)$ into $\mathbf B_{(0,r_1)}$.
Frobenius
identifies $\mathbf B_{(0,r_1)}$ with $\mathbf B_{(0,r_1/p)}$. Finally, Fontaine's homomorphism
$\theta\colon\Ainf\to\Cp$ extends to $\mathbf B^{\rm b}$ by
$\theta(\sum_jp^j[y_j])=\sum_jp^jy_j^\sharp$ and satisfies
$\vp(\theta(y))\ge w_1(y)$. By continuity it therefore extends to $W^{1}(\tE)$ and to
$\mathbf B_{(0,r_1)}$ for $r_1>1$.

We can now introduce the Lubin--Tate period.
Choose a generator of the Tate module of a Lubin--Tate formal
$\cO_K$-module for $p$, and let $\tLT\in\mathbf B$ be the
corresponding period. It satisfies \cite[\S3]{Bmv}
\[
 \ph_q(\tLT)=p\,\tLT,\qquad \theta(\tLT)=0,\qquad
 g(\tLT)=\chi_{\rm LT}(g)\tLT\quad(g\in G_K).
\]
The fundamental exact sequence of Fargues and Fontaine
\cite[Ths.~4.6 and 5.1]{FF}, applied to the point defined by
$\theta$ with multiplicity one, gives
\begin{equation}\label{FFseq}
     \ker\bigl(\theta\colon\mathbf B^{\ph_q=p}\longrightarrow\Cp\bigr)=K\,\tLT .
\end{equation}
In other words, $\tLT$ is characterized up to a constant in $K^\times$ by the equations
$\ph_q(\tLT)=p\,\tLT$ and $\theta(\tLT)=0$.
Since $\ph|_K=\iota$, we also have
$g(\ph(\tLT))=\iota(\chi_{\rm LT}(g))\,\ph(\tLT)$.

\paragraph{Evaluation of Laurent series.}
We evaluate Laurent series at Witt vectors as in \cite[\S2.2]{KN}.
Let $y\in\tA$ have a nonzero reduction $\bar y\in\tE$ with $\vflat(\bar y)>0$. Suppose that
$y\in W^r(\tE)$ and $w_r(y-[\bar y])>r\vflat(\bar y)$ for all $0<r<r_1$.
Then $y/[\bar y]$ is a principal unit for each of these norms, and thus
$w_r(y^i)=ir\vflat(\bar y)$ for $i\in\Z$. If $f=\sum_i f_iT^i$ over $K$ converges on
$\cA(|p|^{r_1\vflat(\bar y)},1)$, its value $f(y)$ therefore converges in
$\mathbf B_{(0,r_1)}$, with
\begin{equation}\label{evalbound}
 w_r(f(y))\ge\inf_i\bigl(\vp(f_i)+ir\vflat(\bar y)\bigr).
\end{equation}
If the coefficients of $f$ are integral, then the value belongs to $W^r(\tE)$ for
each $r<r_1$ by completeness. Evaluation is compatible with products, and with
composition on the corresponding domains. In particular we have
$\ph(f(y))=f^\iota(\ph(y))$ and $g(f(y))=f(g(y))$ for $g\in G_K$.

\subsection{Lifting the parameter to Witt vectors}\label{sec:lift}
We next lift the uniformizer $x$ to a Witt vector $\vL$ on which Frobenius acts by $s$.
For this we apply Berger's construction \cite[\S3, p.~33]{B14} to $P=s\circ s$
and the action \eqref{eq:galaction}. It gives a unique lift
$\vL\in\tA^{G_L}$ of $x$ satisfying $\ph_q(\vL)=P(\vL)$, with
\begin{equation}\label{eq:wittaction}
       g(\vL)=\gamma_\alpha(\vL)\qquad(g|_L=\sigma_\alpha).
\end{equation}
Here the series are evaluated in the weak topology as in \cite[\S3]{B14}.
In other words, $\vL$ is the unique fixed point of the contracting map
$\ph_q^{-1}\circ P$ on the lifts of $x$ in $\tA^{G_L}$. Since the coefficients of $s$ lie in $\Z_p$ and
$\bar s=T^p$, this map is the square of $\ph^{-1}\circ s$.
Thus $\ph^{-1}\circ s$ preserves the fixed point, and it follows that
\[
           \ph(\vL)=s(\vL),\qquad
           \vL=\lim_{j\to\infty}(\ph^{-1}\circ s)^{\circ 2j}([x])
\]
in the $p$-adic topology. In order to evaluate the functions $\Phi_0$, $\Phi_1$ and $\lambda$ at
$\vL$, we
have to know for which $r$ the element $\vL$ lies in $W^r(\tE)$, and how close it is to $[x]$. This
is the
content of the next lemma. It also says that the map $\theta$ sends $\vL$ and its images under powers of
$\ph^{-1}$ to the zeros $t_n$ chosen in Section~\ref{sec:zeros}.

\begin{lemma}\label{lem:lift}
For every $0<r<p$ one has $\vL\in W^r(\tE)$ and
\begin{equation}\label{eq:liftbound}
     w_r(\vL-[x])\ge 1-\frac r{p(p+1)}>\frac r{p+1}.
\end{equation}
Moreover $\theta(\ph^{1-n}(\vL))=t_n$ for every $n\ge1$.
\end{lemma}

\begin{proof}
We first prove \eqref{eq:liftbound}. The second inequality is clear for $r<p$. The first
inequality, imposed for all $0<r<p$,
is a condition on each digit, and therefore it is closed under $p$-adic limits. Since it holds for
$[x]$ in place of $\vL$, it suffices to show that it is preserved by the map $\ph^{-1}\circ s$.

Let $y$ be a lift of $x$ that satisfies the first inequality for all $0<r<p$. Then $y\in W^r(\tE)$ for
$r<p$, as we see by using the bound at a slightly larger radius. We claim that $\ph^{-1}(s(y))$
satisfies
the inequality as well. Indeed, by \eqref{evalbound}
and Theorem~\ref{thm:invariant}(1) we have
\[
 w_{r/p}(y)=\frac{r}{p(p+1)},\qquad
 w_{r/p}(\omega(y))\ge0 .
\]
This evaluation agrees with the evaluation in the weak topology, since norm convergence
in $W^{r/p}(\tE)$ implies convergence of each digit
\cite[proof of Lemma~1.7.4]{KN}. In the expansion of $y^p-[x]^p$
in powers of $y-[x]$, the terms of degree less than $p$ have
$w_{r/p}\ge1$, and the last one has $w_{r/p}\ge p-r/(p(p+1))$.
Since $s(y)=y^p+p\omega(y)/y$, it follows that
\[
 w_r(\ph^{-1}(s(y))-[x])=w_{r/p}(s(y)-[x]^p)\ge 1-\frac r{p(p+1)},
\]
which proves the claim and hence \eqref{eq:liftbound}.

We now prove the second assertion. Put $\tilde t_n=\theta(\ph^{1-n}(\vL))$. We have to show that
$\tilde t_n=t_n$, and we first show that the two elements are close to each other. By
\eqref{eq:liftbound}, we have
\[
 \vp(\tilde t_n-x^{(n-1)})\ge w_{p^{1-n}}(\vL-[x])
       \ge 1-\frac{p^{-n}}{p+1}>\delta .
\]
Together with \eqref{xcoord}, this implies that $\tilde t_n\equiv t_n\bmod I_\delta$ and $\vp(\tilde
t_n)=1/e_n<\delta$.
Moreover, applying $\theta\circ\ph^{-n}$ to the equation $\ph(\vL)=s(\vL)$, we get
$\tilde t_n=s(\tilde t_{n+1})$, just as $t_n=s(t_{n+1})$. We claim that
\[
   \vp(\tilde t_n-t_n)\ge\vp(\tilde t_{n+1}-t_{n+1})+\tfrac12\qquad(n\ge1).
\]
To see this, we estimate the divided differences of the two terms of $s=T^p+p\omega/T$ at the points
$\tilde t_{n+1}$ and $t_{n+1}$. These points have valuation $1/e_{n+1}$, and their difference has
valuation at least $\delta=1/p$. By the binomial theorem, the divided difference of $T^p$ has
valuation at least
$\min(1,(p-1)\delta)\ge1/2$.
For $T^i$ with $i\in\Z$ the divided difference has valuation at least $(i-1)/e_{n+1}$, by the
geometric sum formula. Since $\|\omega\|_\rho=1$ for $\rho=|p|^{1/e_{n+1}}$, it follows that
the divided difference of $p\omega(T)/T$ has valuation at least
$1-2/e_{n+1}>1/2$. This proves the claim. Iterating it, we get
$\vp(\tilde t_n-t_n)\ge\vp(\tilde t_{n+j}-t_{n+j})+j/2\ge\delta+j/2$
for every $j\ge1$, and therefore $\tilde t_n=t_n$, as desired.
\end{proof}

Note that $\vL\ne[x]$. Otherwise we would have $s([x])=\ph([x])=[x]^p$, but
$s([x])-[x]^p=p\,\omega([x])/[x]$ is nonzero because $\vflat(\bar\omega(x))=0$.

\subsection{A quotient of Lubin--Tate periods}

We can now compare the values of $\Phi_0$ and $\Phi_1$ at $\vL$ with the Lubin--Tate periods. The idea
is as follows. By \eqref{matrixrow}, Frobenius exchanges the values $\Phi_0(\vL)$ and $\Phi_1(\vL)$
up to the
factors $\lambda(\vL)$ and $p$. We first remove the factor $\lambda(\vL)$ by a suitable unit $b$. Then
$b\,\Phi_0(\vL)$ satisfies the two equations which characterize $\tLT$ up to a constant.

\begin{prop}\label{prop:period}
There exist $b\in\bigcap_{0<r<p}\bigl(W^{r}(\tE)\bigr)^\times$ and $c\in K^\times$
such that in $\mathbf B_{(0,1)}$ we have
\begin{equation}\label{periods}
      b\,\Phi_0(\vL)=c\,\tLT,\qquad b\,\Phi_1(\vL)=\iota(c)\,\ph(\tLT).
\end{equation}
In particular the quotient $h(\vL)=\Phi_0(\vL)/\Phi_1(\vL)$ is the element
$(c/\iota(c))\cdot\tLT/\ph(\tLT)$ of the fraction field of $\mathbf B$.
Moreover, $\sigma_\alpha=g_\alpha$. In other words, for $g\in G_K$
we have $g|_L=\sigma_\alpha$ if and only if
$\alpha\equiv\chi_{\rm LT}(g)$ modulo $\Z_p^\times$.
\end{prop}

\begin{proof}
We first construct the element $b$. By Theorem~\ref{thm:invariant}(3),
\eqref{evalbound} and \eqref{eq:liftbound}, we have $w_r(\lambda(\vL)/\vL-1)>0$ for
$0<r<p$. This implies that $\lambda(\vL)$ is a unit of $W^r(\tE)$ for all these $r$. We claim
that there
is $b\in(\tA^\dagger)^\times$ with $\ph(b)=\lambda(\vL)\,b$. Indeed, we apply the
equivalence of Kedlaya and Liu
\cite[Th.~8.5.3(a),(e)]{KL}, for the perfect field $\tE$ and rank one, to the
$\ph$-module over $\tA^\dagger$
with Frobenius matrix $\lambda(\vL)^{-1}$. Since $\tE$ is algebraically closed,
the corresponding $\Z_p$-local system is constant, and a fixed basis
gives $b$.
Now let $0<r<p$. Then $b^{\pm1}\in W^{r/p^j}(\tE)$ for $j$
large, and iterating $b=\ph^{-1}(\lambda(\vL)\,b)$ we see that
$b^{\pm1}\in W^r(\tE)$.

We next show that $b\,\Phi_0(\vL)$ is a multiple of $\tLT$. Since $\Phi_0$ and $\Phi_1$
converge on $\cA[0,1)$, we can evaluate them at $\vL$ for all $0<r<p$. Thus
$u_0=b\,\Phi_0(\vL)$ and $u_1=b\,\Phi_1(\vL)$ lie in $\mathbf B_{(0,p)}$. Evaluating
\eqref{matrixrow} at $\vL$ and using $\ph(\vL)=s(\vL)$, we find
\begin{align*}
 \ph(u_0)&=\lambda(\vL)\,b\,\Phi_0(s(\vL))=b\,\Phi_1(\vL)=u_1,\\
 \ph(u_1)&=\lambda(\vL)\,b\,\Phi_1(s(\vL))=p\,u_0
\end{align*}
in $\mathbf B_{(0,1)}$, and therefore $\ph^2(u_0)=p\,u_0$ in $\mathbf B_{(0,1/p)}$. It follows
that the elements
$p^m\ph^{-2m}(u_0)\in\mathbf B_{(0,p^{2m+1})}$, $m\ge0$, are compatible under
restriction. Hence they define an element of $\mathbf B$, still denoted
$u_0$, with $\ph^2(u_0)=p\,u_0$. By Lemma~\ref{lem:lift} we have
$\theta(u_0)=\theta(b)\,\Phi_0(t_1)=0$. On the other hand, $t_2$ is a zero of $\Phi_1$, and hence it
is not a zero of
$\Phi_0$. Since $b$ is a unit, it follows that
$\theta(\ph^{-1}(u_0))=\theta(\ph^{-1}(b))\,\Phi_0(t_2)\ne0$, and in
particular $u_0\ne0$. By \eqref{FFseq}, this implies that
$u_0=c\,\tLT$ with
$c\in K^\times$, and thus $\ph(u_0)=\iota(c)\ph(\tLT)$. Since the restriction
of $\ph(u_0)$ to $\mathbf B_{(0,1)}$ is $u_1$, this proves \eqref{periods}.

It remains to compare $\sigma_\alpha$ with $g_\alpha$. Let $g\in G_K$ restrict to
$\sigma_\alpha$. We evaluate the identity
$\Phi_0(\gamma_\alpha)\,\Phi_1=\eta_\alpha\,\Phi_0\,\Phi_1(\gamma_\alpha)$, which is \eqref{gamma},
at $\vL$. If we use
\eqref{eq:wittaction} and multiply by $g(b)\,b$, we get
$g(u_0)\,u_1=\eta_\alpha\,u_0\,g(u_1)$. By \eqref{periods},
the left side is $\chi_{\rm LT}(g)\,u_0u_1$ and the right side is
$\eta_\alpha\,\iota(\chi_{\rm LT}(g))\,u_0u_1$. Since $\mathbf B$ is a domain and
restriction is injective, we have $u_0u_1\ne0$, and therefore
$\eta_\alpha=\eta_{\chi_{\rm LT}(g)}$. As $\sigma_\alpha=\sigma_\beta$ if and only if
$\alpha\equiv\beta$ modulo $\Z_p^\times$, the equivalence follows.
\end{proof}

If we replace the generator of the Tate module by its product with the unit
$p^{-\vp(c)}c$, then $\tLT/\ph(\tLT)$ is multiplied by $c/\iota(c)$. Thus one may take
the scalar factor $c/\iota(c)$ to be $1$ in the formula for $h(\vL)$. We add two remarks on this
formula.

First, the proposition also describes the lift for $\Kac$. For odd $p$ the image of $X=T^{p+1}$ is
$\vac=\vL^{p+1}$.
It satisfies $\vac\equiv[x^{p+1}]\pmod p$, $\ph(\vac)=S(\vac)$, and
$g(\vac)=G_\alpha(\vac)$ for $g|_L=g_\alpha$. Moreover, we have
\[
   H(\vac)=\Bigl(\frac c{\iota(c)}\cdot\frac{\tLT}{\ph(\tLT)}\Bigr)^{p+1}.
\]
The group $G_K$ acts on the quotient $\tLT/\ph(\tLT)$ through $\eta$.
Since the restriction of $\eta$ to $G_{\Kac}$
has order exactly $p+1$, the least positive exponent for which a power of this quotient
descends to $\Kac$ is $p+1$.

Second, $h(\vL)$ does not lie in $\Frac(\tA^\dagger)$. In order to compare these elements, we
pass to the fraction field of the union of the rings $\mathbf B_{(0,r_1)}$
under restriction as $r_1$ decreases. The embeddings above are injective
and compatible with Frobenius. If $h(\vL)$ belonged to $\Frac(\tA^\dagger)$,
it would be fixed there by $\ph^2$ by \eqref{periods}. But
$\Frac(\tA^\dagger)\subset\tA[1/p]$, where a $\ph^2$-fixed element has all
its Teichm\"uller digits in $\F_{p^2}$ and hence lies in $K$. This is
impossible, since $h(\vL)$ is nonzero and $G_K$ acts on it through the nontrivial
character $\eta$.

\subsection{The anticyclotomic extension in Poyeton's argument}\label{sec:poyeton}

We now compare our results with version 5 of \cite{P}, where $p$ is odd. The coefficient field is
still $K=\Q_{p^2}$, and $q=p^2$. Theorem~8.5 of \cite{P} asserts that $\Kac/K$ has no
overconvergent lift of the field of norms, whereas Theorem~\ref{main:D}(2) gives such a lift. In
this subsection we use our explicit lifts to find the steps of the argument in \cite{P} that do
not apply here. As in \cite{P}, we call a vector locally analytic in this subsection if the Mahler
coefficients of its orbit map satisfy the integral condition of \cite[Def.~2.2]{P} for one of the
norms $|\cdot|_r$. We will compare this condition with other notions of analyticity in
Section~\ref{sec:kedlaya}.

An overconvergent lift of the field of norms
in the sense of \cite[\S5]{P} consists of series $F_g$ and $P$ as in the
introduction such that $P$ belongs to the ring $A_K^{\dagger,r}$ of
overconvergent series, for some $r>0$. Up to the normalization of $r$, this
means that for some $r>0$ the numbers $\vp(P_i)+ir$, where
$P=\sum_iP_iT^i$, are nonnegative and tend to infinity as $i\to\pm\infty$.
Both lifts in Theorem~\ref{main:D} have this property. Indeed, the coefficients $P_{-i}$,
$i>0$, are divisible by $p$ and satisfy $\vp(P_{-i})\ge c_1i-c_2$ for some
constants $c_1>0$ and $c_2\ge0$, and therefore it suffices to take $r$ small enough.

Two descriptions in \cite[\S1]{P} give different fields. On the one hand, the unique
pro-dihedral $\Z_p$-extension is $\Kac$. On the other hand, the kernel of
$\eta$ cuts out $L$, which has degree $p+1$ over $\Kac$. Theorem~\ref{main:D} provides
lifts for both extensions. We examine the arguments for them separately, since $\Gal(L/K)$ has torsion.
For $\Kac$ we first exhibit a nonconstant locally analytic vector, and then we show that
\cite[Lemma~8.1]{P} does not hold. For $L$ we discuss the double zeros in \cite[Lemma~8.3]{P}.

\paragraph{A nonconstant locally analytic vector for $\Kac$.}
For this extension, the ring $\tA^\dagger_K$ of \cite[\S3.2]{P} is
$\tA^\dagger_{\Kac}:=(\tA^\dagger)^{G_{\Kac}}$.
The element $\vac=\vL^{p+1}$ reduces to the uniformizer
$x^{p+1}$ of $X_K(\Kac)$ and satisfies
$\ph_q(\vac)=(S\circ S)(\vac)$ and $g(\vac)=G_\alpha(\vac)$ for
$g|_L=g_\alpha$. Thus it is the parameter of \cite[Prop.~5.2]{P}
for the lift in Theorem~\ref{main:D}(2). It is not constant, since its reduction is not constant.
We claim that $\vac$ is a locally analytic vector.

We verify this directly, as in \cite[Prop.~5.7]{P}. Choose $\alpha$ whose image $g_\alpha$
generates $\Gal(\Kac/K)$ topologically. We first estimate the operator $g_\alpha-1$ on analytic
functions. On the closed disk of radius
$0<\rho<1$ the action is substitution by $G_\alpha$.
Since $G_\alpha'(0)=\eta_\alpha^{-(p+1)}\equiv1\bmod p$, we have
\[
  \|g_\alpha-1\|_\rho\le\frac{\|G_\alpha-X\|_\rho}{\rho}
  \le\max\{p^{-1},\rho\}<1 .
\]
Indeed, factoring $G_\alpha^i-X^i$ gives the bound
$\rho^{i-1}\|G_\alpha-X\|_\rho$ for $i\ge1$.

We now evaluate at $\vac$. By \eqref{eq:liftbound}
we have $|\vac|_r=p^{-r}$ for $0<r<p$. The orbit of $\vac$ is continuous in this
norm, as one sees by truncating the Teichm\"uller expansion in $W^r(\tE)$ and using
that $G_K$ acts by isometries. Applying \eqref{evalbound} at radius $p^{-r}$ gives
the following estimate for its $j$-th Mahler coefficient,
\[
       |(g_\alpha-1)^j\vac|_r
                   \le p^{-r}\max\{p^{-1},p^{-r}\}^{j} .
\]
In particular $w_r((g_\alpha-1)^j\vac)/r\ge j+1$ for $0<r\le1$.
Since $p^{\lfloor\log_p j\rfloor}\le j$ for $j\ge1$, this shows that $\vac$ is
$0$-analytic for the normalized valuation of \cite[\S3.2]{P},
and hence also analytic for the nonpositive parameter chosen in
\cite[\S6]{P}. The reduction of $\vac$ is a uniformizer, so it has
the minimal positive valuation required in \cite[Def.~6.4]{P} by
\cite[Cor.~6.2]{P}. Moreover $\vac/[x^{p+1}]$ is a principal unit at
these radii by \eqref{eq:liftbound}.

\paragraph{The character in \cite[Lemma~8.1]{P}.}
We now indicate where the argument of \cite[\S8]{P} fails for $\Kac$. The proof of
\cite[Lemma~8.1]{P} uses
that the quotient $\tLT/\ph(\tLT)$ is fixed by $G_{\Kac}$. But this group acts on the quotient
through the
character $\eta$, which is trivial on $G_L$ and not on $G_{\Kac}$. More precisely,
let $f_{\rm id}(\vac)\ne0$ be as in \cite[Prop.~7.10]{P}, where the function $f_{\rm id}$ is
denoted by $S_{\rm id}$, and put
$a=f_{\rm id}(\vac)/\tLT$. Both $f_{\rm id}(\vac)$ and its Frobenius image
are fixed by $G_{\Kac}$, and therefore
\[
  g\left(\frac{\ph(a)}a\right)
       =\eta(g)\frac{\ph(a)}a \qquad(g\in G_{\Kac}).
\]
Since the restriction of $\eta$ to $G_{\Kac}$ has order $p+1$, it follows that $\ph(a)/a$ is not
fixed by
$G_{\Kac}$. On the other hand, by \cite[Lemma~8.1]{P} it should belong to
$\bigcup_{m\ge0}\ph_q^{-m}(B_K^\dagger)$, and all elements of this union are fixed by $G_{\Kac}$.
Thus the lemma
does not hold in this situation.

For completeness, we also make the functions in this computation
explicit, and we check that they have the properties stated in \cite[Prop.~7.10]{P}. Take
$f_{\rm id}(X)=\Phi_0(T)$ and $f_\iota(X)=T^p \Phi_1(T)$,
which are functions of $X=T^{p+1}$ by \eqref{tame}. The second function is denoted by $S_\iota$ in
loc.\ cit.
By \eqref{periods}, their values at $\vac$ divided by the
respective periods $\tLT$ and $\ph(\tLT)$ are $c/b$ and
$\iota(c)\vL^p/b$. These are overconvergent
units after inverting $p$, and they are fixed by $G_{K_{\rm LT}}$.

It remains to consider the product of the two functions. For the generator $g_\alpha$ chosen above put
$\nabla=\log g_\alpha$ and $\kappa=\log(\eta_\alpha^{p+1})\ne0$. According to \cite[Prop.~7.10]{P}, the
quotient of $f_{\rm id}f_\iota$ by $\nabla X$ should be a unit. We claim that
\[
       \nabla X=\kappa H/H'=-\kappa T^p\Phi_0 \Phi_1/\Wr,\qquad
       \frac{f_{\rm id}f_\iota}{\nabla X}=-\Wr/\kappa .
\]
Indeed, the binomial limit in the proof of Corollary~\ref{cor:central}
uses only $\|g_\alpha-1\|_\rho<1$ and the bound
$|p^{-n}\binom{p^n}{j}|\le|1/j|$ for $j\ge1$. It gives
\[
 \nabla X=\lim_{n\to\infty}p^{-n}\bigl(G_\alpha^{\circ p^n}(X)-X\bigr).
\]
Since $H$ has a pole at zero, taking reciprocals in \eqref{descending}
gives an identity in $K[[X]]$,
\[
    (1/H)\circ G_\alpha^{\circ p^n}=\eta_\alpha^{-(p+1)p^n}/H .
\]
We subtract $1/H$, divide by $p^n$ and pass to the limit coefficient by
coefficient. This gives $(1/H)'\nabla X=-\kappa/H$, and hence
$\nabla X=\kappa H/H'$. Differentiating $H(T^{p+1})=h(T)^{p+1}$
and using $h'=-\Wr/\Phi_1^2$, we obtain the remaining identities.
Now $\Wr$ is a unit in the variable $X$. Indeed, differentiating
\eqref{tame} we see that $\Wr(\zeta T)=\Wr(T)$ for $\zeta\in\mu_{p+1}$, and it follows from
Lemma~\ref{lem:Wronskian} that $\Wr\in 1+X\Z_p[[X]]$. Thus $f_{\rm id}f_\iota/\nabla X$ is a unit, as
required.

\paragraph{The double zero in \cite[Lemma~8.3]{P}.}
On $L$ the quotient $\tLT/\ph(\tLT)$ does descend, so that the obstruction from the character $\eta$
disappears. Here we can test the differentiation
step of \cite[Lemma~8.3]{P}, without applying results that require
a $\Z_p$-extension to $L/K$. We use the coordinate $\vL$ and $\ph_q=\ph^2$. The argument
in \cite[\S8]{P} starts from a pair of functions whose values have the quotient $\tLT/\ph(\tLT)$.
By Proposition~\ref{prop:period} we may take the pair $\Phi_0$, $(c/\iota(c))\Phi_1$.
The function considered there, namely the square of the first function divided by the
Wronskian of the pair, is then a nonzero constant multiple of $f=h^2/h'$.
Differentiating $h\circ\gamma_\alpha=\eta_\alpha h$, we get
\[
       f\circ\gamma_\alpha=\eta_\alpha\,\gamma_\alpha' f .
\]
The character $g_\alpha\mapsto\eta_\alpha$ is nontrivial on every
open subgroup of $\Gal(L/K)$. On the other hand, the proof of \cite[Lemma~8.3]{P} evaluates the
derivative of
this equation at a zero of $f$ which is fixed by $\gamma_\alpha$. If the zero is simple, this gives
$\eta_\alpha=1$.
Here, however, the points $\theta(\ph_q^{-m}(\vL))=t_{2m+1}$ are double zeros of $f$
by Lemmas~\ref{lem:lift} and~\ref{lem:Wronskian}. If $\gamma_\alpha$ fixes such a
zero $t_{2m+1}$, then the derivative of the equation gives only $0=0$ at $t_{2m+1}$,
while a comparison of the quadratic coefficients gives
\[
              \gamma_\alpha'(t_{2m+1})^2=\eta_\alpha\,\gamma_\alpha'(t_{2m+1}).
\]
This means that $\gamma_\alpha'(t_{2m+1})=\eta_\alpha$, which is compatible with $\eta_\alpha\ne1$.
Such $\alpha$ exist. For example, $\alpha=1+p^{2m+1}\xi$ with
$\xi\in\cO_K\setminus\Z_p$
fixes $t_{2m+1}$ by the description of the stabilizers in Section~\ref{sec:zeros}, and it satisfies
$\eta_\alpha\ne1$. Thus no contradiction arises.

\paragraph{The deduction of \cite[Th.~9.2]{P}.}
The deduction in \cite[\S9]{P} requires that all locally analytic
vectors in $\tA^\dagger_{\Kac}$ are constants, and
the vector $\vac$ contradicts this hypothesis of
\cite[Prop.~9.1]{P}. However, the existence of one nonconstant locally analytic vector does
not imply that every representation descends. We therefore draw no conclusion
here about the truth of \cite[Th.~9.2]{P} in the formulation of
\cite[Conj.~3.10]{P}.

\subsection{Locally analytic vectors in Kedlaya's conjecture}\label{sec:kedlaya}

We finally turn to Kedlaya's conjecture \cite[Conj.~12.13]{K}. We first recall the notions of locally
analytic and pro-analytic vectors, and we compute the locally analytic vectors for the cyclotomic
extension of $\Q_p$. We then discuss an estimate in \cite{K}, and finally we give an example in
which the
conjecture fails for locally analytic vectors.

In this subsection $K$ is a finite extension of $\Q_p$ and
$K_\infty/K$ is as in \cite[Hyp.~11.2 and 12.1]{K}, with
$L_\infty=K_\infty$ in the notation of that paper. Moreover, in our examples $K_\infty/K$ is
totally ramified and $\Gamma=\Gal(K_\infty/K)$ is a $p$-adic Lie group.
We put $\tA^{\dagger,r}=W^{r-}(\tE)$, reading the maximum in
\cite[Def.~12.5]{K} as the supremum of \cite[Lemma~1.7.2]{KN}, and
\[
  \tA^{\dagger,r}_{K_\infty}=(\tA^{\dagger,r})^{G_{K_\infty}},\qquad
  D^r_{K_\infty}(\Lambda)=(\Lambda\otimes_{\Z_p}\tA^{\dagger,r})^{G_{K_\infty}}
\]
for a finite free $\Z_p$-representation $\Lambda$ of $G_K$.
Let $\widetilde\R^r$ be the completion of $\mathbf B^{\rm b}$ for the
norms $|\cdot|_{r'}$ with $0<r'\le r$. Both $\tA^{\dagger,r}$ and
$\widetilde\R^r$ map to $\mathbf B_{(0,r)}$. We compare them there
because the terms of a Teichm\"uller expansion in $W^{r-}(\tE)$ need
only be bounded at $r$, whereas in $W^r(\tE)$ they tend to zero.
The arguments apply with either convention.

\paragraph{Locally analytic and pro-analytic vectors.}
Let $V=\varprojlim_iV_i$ be a Fr\'echet
representation of
$\Gamma$, where the $V_i$ are the completions for a defining sequence of seminorms.
A vector $v\in V$ is \emph{locally analytic} if there are an open subgroup $\Gamma'$
of $\Gamma$, a chart $c\colon \Gamma'\simeq\Z_p^m$ and elements $v_{\mathbf k}\in V$ with
$v_{\mathbf k}\to0$ and
$g(v)=\sum_{\mathbf k}c(g)^{\mathbf k}v_{\mathbf k}$ for all $g\in \Gamma'$
(see \cite{Em}). It is \emph{pro-analytic} if its image in $V_i$ is locally analytic for
every $i$, so that $\Gamma'$ may depend on $i$ \cite[Def.~2.3]{Bmv}. Thus
$V^{\rm la}\subset V^{\rm pa}$, and Berger observes that $V^{\rm la}$ is
too small in general \cite[\S2]{Bmv}.

Definitions~12.9 and 12.12 of \cite{K} ask for one compact open pro-$p$
subgroup $\Gamma'$ such that $z\mapsto\exp(z)(v)$ is analytic on $\log\Gamma'$, with
values in $\widetilde\R^r$ or in $\Lambda\otimes_{\Z_p}\widetilde\R^r$. By
\cite[Rem.~12.11]{K} these definitions are in the style of \cite{Em}, and we
therefore read them as defining locally analytic vectors in the above
sense. For $W^{r-}(\tE)$ we require the orbit series with coefficients
in the indicated completion to represent the orbit after restriction to
$\mathbf B_{(0,r)}$. This weaker requirement suffices for our purposes. We write
$D^r_{K_\infty}(\Lambda)^{\rm la}$ and
$(\tA^{\dagger,r}_{K_\infty})^{\rm la}$ for the spaces of these vectors.
The results below concern this reading of \cite[Conj.~12.13]{K}, and they say
nothing about its analogue for pro-analytic vectors. By Example~\ref{ex:cyclo} below, the two
notions differ already in the cyclotomic case.

In particular, the results below do not apply to the version of the conjecture in
\cite[Conj.~3.10]{P}, which also concerns pro-analytic vectors. There the radius $r$ is fixed, and
one imposes the integral condition of \cite[Def.~2.2]{P} for the norm $|\cdot|_r$. Since
$j/p\le p^{\lfloor\log_pj\rfloor}\le j$ for $j\ge1$, this means that the valuations $w_r$ of the
Mahler coefficients of the orbit map grow at least linearly. By \eqref{shrink}, the same is then
true for the valuations $w_{r'}$ with $0<r'\le r$, where the slope is multiplied by $r'/r$. By the
usual criterion \cite[Cor.~2.3]{P}, the orbit map is therefore locally analytic for each of the
norms $|\cdot|_{r'}$, on a subgroup that may shrink with $r'$. In other words, the vectors
considered in \cite[Conj.~3.10]{P} are pro-analytic. For elements of the ring
$(\tA^\dagger)^{G_{K_\infty}}$, that is, after taking the union over all radii, the integral
condition is even equivalent to pro-analyticity by \cite[Prop.~3.7]{P}.

We will detect locally analytic vectors by means of the following evaluation maps.
For $n\ge0$ put $\theta_n=\theta\circ\ph^{-n}$. This map is Galois equivariant
and satisfies $\vp(\theta_n(y))\ge w_{p^{-n}}(y)$, and thus it is continuous on
$\mathbf B_{(0,r)}$ for $p^{-n}<r$. The maps $\theta_n$ for large $n$ detect the first digit of an
element. More
precisely, if $0\ne y\in\tA^{\dagger,r}$ and $y_j$ is its first
nonzero digit, then for all large $n$ we have
\begin{equation}\label{firsteval}
       \vp(\theta_n(y))=j+p^{-n}\vflat(y_j).
\end{equation}
Indeed, the term of index $j$ has this valuation, which tends to $j$.
For $i>j$, the valuation of $p^i(y_i^{p^{-n}})^\sharp$ is at least
$(1-p^{-n}/r)(j+1)+(p^{-n}/r)w_r(y)$ by \eqref{shrink}.
Since this lower bound tends to $j+1$, the equality \eqref{firsteval} follows.

\paragraph{The cyclotomic case.}
Take $K=\Q_p$, $\Kcyc=\Q_p(\mu_{p^\infty})$ and
$\varepsilon=(1,\zeta_p,\zeta_{p^2},\ldots)\in\tE$ for compatible
primitive roots of unity. In the strict sense just specified, we claim that
\begin{equation}\label{cycloint}
                    (\tA^{\dagger,r}_{\Kcyc})^{\rm la}=\Z_p.
\end{equation}
Indeed, let $y\in(\tA^{\dagger,r}_{\Kcyc})^{\rm la}$. By Poyeton \cite[Prop.~8.1]{Pper} for the
multiplicative
Lubin--Tate group over $\Q_p$, the locally analytic vectors of
$\widetilde{\mathbf B}^{\dagger}_{\rm rig,\Q_p}$ for the cyclotomic
action are entire series in $t=\log[\varepsilon]$ over $\Q_p$.
This applies to $y$ after restriction to a
smaller positive radius, because the orbit is analytic on one subgroup for
all the norms, and its coefficients are fixed by $G_{\Kcyc}$ by
uniqueness. Thus we can write $y=f(t)$ in this ring. For all sufficiently
large $n$ we have $\theta_n(t)=\log(\zeta_{p^n})=0$, which implies that
$\theta_n(y)=f(0)$. If $y\ne f(0)$, we could apply \eqref{firsteval} to $p^m(y-f(0))$
with $m$ large enough to clear denominators, and we would get $\theta_n(y)\ne f(0)$ for large $n$.
Therefore
$y=f(0)\in\Z_p$, as desired.

The following example shows that pro-analytic vectors behave differently.

\begin{example}\label{ex:cyclo}
The element $\vcyc=[\varepsilon]-1\in\Ainf^{G_{\Kcyc}}$ is pro-analytic
by \cite[Prop.~4.1]{Bmv} applied to the multiplicative formal group
and the polynomial $Y$ (see also \cite[Rem.~3.9]{P} for odd $p$).
Here the compact intervals in that proposition suffice by restriction
and Frobenius. However, \eqref{cycloint} shows that $\vcyc$ is not locally analytic.
We can also see this directly. For $\Gamma'=1+p^m\Z_p$ with $m\ge1$ ($m\ge2$ if $p=2$)
and $n>m$ with $p^{-n}<r$, evaluation by $\theta_n$ gives the orbit
\[
             z\longmapsto\zeta_{p^n}^{\exp z}-1
                    \qquad (z\in p^m\Z_p).
\]
It is constant on $p^n\Z_p$ and nonconstant on $p^m\Z_p$, and therefore it
cannot be a single power series on that disk.
\end{example}

The vector $\vac$ of Section~\ref{sec:poyeton} behaves in the same way. By the estimate given
there it is pro-analytic, but it is not locally analytic in the strict sense, since
$\theta_n(\vac)=t_{n+1}^{p+1}$ generates the subextension of degree $p^n$ of $\Kac/\Q_{p^2}$.

\paragraph{The estimate in \cite[Lemma~12.7]{K}.}
We next show that the estimate in \cite[Lemma~12.7]{K} does not imply local analyticity.
The binomial expansion of a procyclic action has terms
$\binom zj(g-1)^jf$, and on the closed unit disk the Gauss norm of
$\binom zj$ is $|j!|^{-1}$. A bound $|(g-1)^jf|_{r'}\le c^{r'j}|f|_{r'}$
therefore guarantees convergence as a restricted power series when
$c^{r'}<p^{-1/(p-1)}$. However, for fixed $0<c<1$ this condition is not satisfied when
$r'$ is small. To see that this is a genuine obstruction,
we give an example in which the hypothesis of \cite[Lemma~12.7]{K} holds but the conclusion
fails. The strict inequality (12.6.1) of \cite{K} cannot hold for the zero vector, so we
require it only for nonzero vectors.

Take $m_0=1$ for odd $p$ and $m_0=2$ for
$p=2$. We replace the base by $\Q_p(\mu_{p^{m_0}})$, so that
$\Gamma=1+p^{m_0}\Z_p$, and we take the free rank-one module
$\widetilde\R^r$ with its identity presentation. To define the
action on all of $\widetilde\R^r$, we lift a generator of $\Gamma$ to the absolute Galois
group. The pro-$p$ factor of the closed procyclic group it generates
maps isomorphically to $\Gamma$, which gives a continuous section.
The resulting semilinear action preserves all the norms $|\cdot|_{r'}$. It is also
continuous, because $G_K$ acts continuously on $\tE$, the Teichm\"uller map is continuous, and
the finite sums $\sum_jp^j[y_j]$ are dense.

We now define the compact subgroup to which we want to apply the lemma.
Choose $a\ge0$ such that $\nu r<1$ for $\nu=p^{1-a}/(p-1)$,
and put $y=\ph^{-a}(\vcyc)=[\varepsilon^{p^{-a}}]-1$. The first digit $\bar y$ of $y$ has valuation
$\nu$ by the cyclotomic valuation formula, and the higher digits
are integral. It follows that $|y-[\bar y]|_{r'}\le p^{-1}<p^{-\nu r'}=|y|_{r'}$ for
$0<r'\le r$. Under this condition, \cite[Lemma~2.2.8(b) and its proof]{KN}, applied to
$\vcyc=\ph^a(y)$, gives
\[
    \Bigl|\sum_{j\ge0}b_jy^j\Bigr|_{r'}=\max_j |b_j|\,p^{-\nu r'j}
        \qquad (b_j\in\Z_p,\ 0<r'\le r).
\]
Therefore $\Z_p[[y]]$ is a compact additive subgroup, as a continuous image of
$\prod_{j\ge0}\Z_p$, and it is stable because
$g(y)=(1+y)^{\chi_{\rm cyc}(g)}-1$ by continuity from integer exponents.

It remains to verify the estimate in the hypothesis of the lemma.
For $0<c<1$ take $n\ge m_0$ with $p^{-\nu n}<c$ and let
$g\in1+p^n\Z_p$. Iterating $(1+Z)^p-1\in Z(p,Z)$, we get
$(1+y)^{p^n}-1\in y(p,y)^n$. Expanding with exponent
$(\chi_{\rm cyc}(g)-1)/p^n$, we obtain
$|(g-1)y|_{r'}\le p^{-\nu r'(n+1)}$. By differences of powers and the
Gauss formula, this implies that the supremum $C_0$ of $|(g-1)f|_{r'}/|f|_{r'}$ over
$0\ne f\in\Z_p[[y]]$ is at most $p^{-\nu nr'}$. Write $C_m$ for the
corresponding supremum with $g^{p^m}$ in place of $g$. Stability and the binomial
formula give $C_{m+1}\le\max(p^{-1}C_m,C_m^p)$. By induction, it follows that
\[
  C_m\le\max_{0\le i\le m}p^{i-m}p^{-\nu nr'p^i}
      <\max_{0\le i\le m}p^{i-m}c^{r'p^i}.
\]
This proves the required estimate simultaneously for all $r'$, $m$, $g$ and $f$
in the indicated ranges. Nevertheless, Example~\ref{ex:cyclo} applies to $y$
with $\zeta_{p^{n+a}}$ in place of $\zeta_{p^n}$. Thus for every open subgroup $\Gamma'$,
analyticity on $\Gamma'$
fails for some $r'=p^{-n}$, contrary to the conclusion of the lemma. Note that no
affinoid model is needed for this argument, and we draw no conclusion here
about \cite[Conj.~12.10]{K}.

\paragraph{A counterexample to \cite[Conj.~12.13]{K} for locally analytic vectors.}
By \eqref{cycloint}, there are very few locally analytic vectors in the cyclotomic case. If a
representation
$\Lambda$ becomes trivial over the cyclotomic extension, but not over a smaller extension
$K_\infty$, it may
therefore happen that $D^r_{K_\infty}(\Lambda)$ has no nonzero locally analytic vectors at all. The
following
proposition gives an example.

\begin{prop}\label{prop:short}
Let $p=3$, $K=\Q_3$, $\Kcyc=\Q_3(\mu_{3^\infty})$, and let $K_\infty=(\Kcyc)^{\{\pm1\}}$,
the fixed field of $-1\in\Z_3^\times=\Gal(\Kcyc/K)$. Let $\Lambda=\Z_3(\chi)$, where
$\chi\colon G_K\to\{\pm1\}$ is the quadratic character cutting out
$\Q_3(\mu_3)$. Then
$D^r_{K_\infty}(\Lambda)^{\rm la}=0$ while $D^r_{K_\infty}(\Lambda)\ne0$, for every $r>0$.
Hence \cite[Conj.~12.13]{K} fails for locally analytic vectors.
\end{prop}

\begin{proof}
The extension $K_\infty/K$ is totally ramified with group
$\Gamma\cong1+3\Z_3\cong\Z_3$. Let $e$ be a basis of $\Lambda$ and let $\tau\in G_K$ be a lift
of $-1\in\Gal(\Kcyc/K)$. Since $\chi$ is trivial on $G_{\Kcyc}$ and $\chi(\tau)=-1$, a vector
$e\otimes y$ is
fixed by $G_{K_\infty}$ if and only if $y$ is fixed by $G_{\Kcyc}$ and $\tau(y)=-y$.

We first show that $D^r_{K_\infty}(\Lambda)\ne0$. Indeed, the element
$y=[\varepsilon]-[\varepsilon^{-1}]$ satisfies the two conditions, and $y\ne0$ because its
first digit $\varepsilon-\varepsilon^{-1}$ is nonzero.

Now suppose that $e\otimes y\in D^r_{K_\infty}(\Lambda)$ is locally analytic, and take an
open subgroup $1+3^m\Z_3$ of $\Gamma$ on which its orbit is analytic. We lift this subgroup
to the identical subgroup of $\Gal(\Kcyc/K)$. Since $\chi$ is
trivial there, it follows that $y$ is locally analytic for the full cyclotomic tower.
By \eqref{cycloint}, this implies that $y\in\Z_3$. But $\tau(y)=-y$, and therefore $y=0$, as desired.
\end{proof}

More explicitly, Proposition~\ref{prop:short} shows that the map
in \cite[Conj.~12.13]{K},
\[
 D^r_{K_\infty}(\Lambda)^{\rm la}\otimes_{(\tA^{\dagger,r}_{K_\infty})^{\rm la}}
 \tA^{\dagger,r}_{K_\infty}\longrightarrow D^r_{K_\infty}(\Lambda),
\]
has zero source and nonzero target.
For pro-analytic vectors the subgroup may shrink with the norm,
and therefore \eqref{cycloint} does not apply. In fact,
$[\varepsilon]-[\varepsilon^{-1}]=\vcyc-\tau(\vcyc)$ is pro-analytic by
Example~\ref{ex:cyclo}.
For the anticyclotomic extension, the version of the conjecture in \cite[Conj.~3.10]{P} is settled
neither by the above example with a quadratic character, nor by the failure of the hypothesis in
\cite[Prop.~9.1]{P}.

\begin{appendices}
  \renewcommand{\thesection}{}
\counterwithin{theorem}{section}
\renewcommand{\thetheorem}{\Alph{section}.\arabic{theorem}}
\renewcommand{\theprop}{\thetheorem}   
\renewcommand{\theremark}{\thetheorem} 

\counterwithin{equation}{section}
\renewcommand{\theequation}{\Alph{section}.\arabic{equation}}

\section{An algebraic counterexample at \texorpdfstring{$p=3$}{p=3}}
\label{sec:counterex}

By Theorem~\ref{thm:rational}, Berger's conjecture holds for rational substitutions. In this
appendix we show that rational functions cannot be replaced by algebraic functions in this
theorem. More precisely, for $p=3$ we construct an overconvergent substitution $s_*$ over
$\Q_3$ which is algebraic over $\Q_3(T)$ and for which $\ph_{s_*}$ has a nonconstant eigenvector
for the eigenvalue $1$. As in Section~\ref{sec:counter}, this eigenvector is obtained from a function
$h_*$ on which $\ph_{s_*}$ acts by an involution, namely $\ph_{s_*}(h_*)=-3/h_*$. Throughout we
assume that
$p=3$, and we keep $K$ as in the introduction.

The formulas below come from elliptic curves. The periods of the Legendre family
$y^2=x(x-1)\bigl(x-\frac{1-T}2\bigr)$, regarded as functions of $T$, satisfy the
differential equation \eqref{legendre} below, and the functions $A_*$ and $B_*$ of the next
proposition parametrize the classical modular equation of degree three
\[
 \Bigl(\frac{1-A_*}2\cdot\frac{1-B_*}2\Bigr)^{1/4}+\Bigl(\frac{1+A_*}2\cdot\frac{1+B_*}2\Bigr)^{1/4}=1
\]
for this family. Here the two fourth roots are taken to be
$(t-1)(t+3)/(4t)$ and $-(t-3)(t+1)/(4t)$, respectively, as one checks
by factoring. We use this equation only as motivation.

\begin{prop}\label{prop:four}
Put
\[
 A_*(t)=\frac18\Bigl(-t-\frac{18}t+\frac{27}{t^3}\Bigr),\qquad
 B_*(t)=A_*\Bigl(-\frac3t\Bigr)=\frac18\Bigl(-t^3+6t+\frac3t\Bigr).
\]
\begin{enumerate}
\item There is a unique $u\in\cO_{\E_{\Q_3}}^\dagger$ with $A_*(u)=T$ and $\bar u=T$. The series
$s_*=B_*(u)$ is an overconvergent substitution over $\Q_3$ with $\bar s_*=T^3$, and it is algebraic
of degree four over $K(T)$.
\item There is a function $h_*\in\Frac\R_{\Q_3}^+$, of local degree one at every point of
$\cA[0,1)$, such that $\ph_{s_*}(h_*)=-3/h_*$. Consequently $h_*-3/h_*$ is a nonconstant
element of $\Inv{K}{\ph_{s_*}}$.
\end{enumerate}
\end{prop}

\begin{proof}
(1) The equation $A_*(t)=T$ is equivalent to
\[
              t^4+8T\,t^3+18\,t^2-27=0 .
\]
Since $8\equiv-1$ modulo $3$, it reduces to $t^3(t-T)=0$, and $T$ is a simple root of the reduced
equation. The discrete valuation ring $\cO_{\E_{\Q_3}}^\dagger$ is henselian
\cite[\S2]{K}. It follows that there is a unique solution $u\in\cO_{\E_{\Q_3}}^\dagger$ with
$\bar u=T$. In particular $u$ is a unit, and therefore $s_*=B_*(u)$ belongs to
$\cO_{\E_{\Q_3}}^\dagger$ as well. Its reduction is $\bar u^3=T^3$, so that $s_*$ is an
overconvergent substitution.

It remains to compute the degree of $s_*$. Both $T=A_*(u)$ and $s_*=B_*(u)$ are elements of the
rational function field $K(u)$, and $K(u)$ has degree four over $K(T)$ because $A_*$ has degree
four. At the place $u=0$ of $K(u)$, the function $T$ has a pole of order three, while $s_*$ has a
simple pole. Therefore the place of $K(T,s_*)$ below it has ramification index three over $K(T)$,
which implies that $K(T,s_*)$ has degree at least three over $K(T)$. Since this degree divides
four, it is equal to four, as desired.

(2) We construct $h_*$ from two solutions of the differential equation
\begin{equation}\label{legendre}
                    \bigl((1-T^2)f'\bigr)'=\tfrac14f .
\end{equation}
Let $f_0$ be the even and $f_1$ the odd power series solution with $f_0(0)=f_1'(0)=1$. Comparing
coefficients in \eqref{legendre}, we see that the coefficients $b_n$ of a solution satisfy
$(n+1)(n+2)\,b_{n+2}=(n+\frac12)^2\,b_n$. It follows that
$f_0={}_2F_1(\frac14,\frac14;\frac12;T^2)$ and $f_1=T\cdot{}_2F_1(\frac34,\frac34;\frac32;T^2)$ are
hypergeometric series, with the coefficients
\[
 b_{2m}=4^m\binom{-1/4}m^{\!2}\binom{2m}m^{\!-1},\qquad
 b_{2m+1}=\frac{4^m}{2m+1}\binom{-3/4}m^{\!2}\binom{2m}m^{\!-1}.
\]
Both generalized binomial coefficients lie in $\Z_3$. For $m\ge1$,
Legendre's formula gives
\[
 \vp\binom{2m}m
 =\sum_{j\ge1}\left(\left\lfloor\frac{2m}{3^j}\right\rfloor
             -2\left\lfloor\frac{m}{3^j}\right\rfloor\right)
 \le\lfloor\log_3(2m)\rfloor ,
\]
since each summand is zero or one. Thus $|b_n|\le n^2$ for $n\ge1$,
and both solutions converge on $\cA[0,1)$.

We will use the Wronskian in the following form. If $y$ and $\tilde y$ are two solutions of a
differential equation $(wy')'=qy$, then the function $w\,(y\tilde y'-y'\tilde y)$ is constant,
because its derivative is zero. For \eqref{legendre}, we evaluate this constant at $T=0$ and obtain
\begin{equation}\label{eq:wrstar}
                  (1-T^2)(f_0f_1'-f_0'f_1)=1 .
\end{equation}

The main step is to compare the compositions of $f_0$ and $f_1$ with $A_*$ and $B_*$. Note that
$A_*$ and $B_*$ map the annulus $\cA(|3|,1)$ into $\cA[0,1)$. We claim that there is a constant
$c\in\Q_3^\times$ such that on this annulus
\begin{equation}\label{eq:modular}
          t\,f_0(B_*)=c\,f_1(A_*),\qquad t\,f_1(B_*)=-\frac3c\,f_0(A_*).
\end{equation}
To prove this, we show that the functions $t\,f_i(B_*)$ and $f_i(A_*)$ satisfy the same differential
equation, and then we compute their Wronskians. Put
\[ w_*=\frac{1-A_*^2}{A_*'}=\frac{(t^2-1)(t^2-9)}{8t^2}. \]
A direct computation shows that
\[ \frac{1-B_*^2}{B_*'}=\frac{t^2}3\,w_*,\qquad \frac{4w_*'}t+\frac{3B_*'}{t^2}=A_*' . \]
Let $f$ be a solution of \eqref{legendre}. We claim that $y=f(A_*)$ and $y=t\,f(B_*)$ both satisfy
the equation
\[ (w_*y')'=\tfrac14A_*'\,y . \]
Indeed, for $y=f(A_*)$ this follows from \eqref{legendre} and the chain rule. For $y=t\,f(B_*)$ we
get in
the same way
\[ t(w_*y')'-w_*'y=\bigl(t^2w_*(y/t)'\bigr)'=\frac{3B_*'}{4t}\,y , \]
and therefore $(w_*y')'=\bigl(\frac{w_*'}t+\frac{3B_*'}{4t^2}\bigr)y=\frac14A_*'y$, as claimed.

We now apply this to $y=f_1(A_*)$ and $\tilde y=t\,f_0(B_*)$. By the general fact on Wronskians recalled
above, the function $w_*(y\tilde y'-y'\tilde y)$ is constant. On the other hand, it is an odd
function of $t$. Indeed,
$A_*$ and $B_*$ are odd, and hence $y$ and $\tilde y$ are odd as well, while $w_*$ is even. It
follows that $y\tilde y'-y'\tilde y=0$, that is, $\tilde y/y$ is equal to a constant $c$. Since $y$
and $\tilde y$ are nonzero series over $\Q_3$, we have $c\in\Q_3^\times$. This proves the first
identity in \eqref{eq:modular}. If we replace $t$ by $-3/t$, then $A_*$ and $B_*$ are exchanged, and
we obtain the second one.

We can now define $h_*=c\,f_1/f_0$. Dividing the two identities in \eqref{eq:modular}, we get
$h_*(B_*)=-3/h_*(A_*)$. Since $\bar u=T$, we have $|u(T)|=|T|$ on some outer annulus, and we may
substitute $t=u(T)$. This gives $h_*(s_*(T))=-3/h_*(T)$, that is, $\ph_{s_*}(h_*)=-3/h_*$. By
\eqref{eq:wrstar}, the Wronskian of $f_0$ and $f_1$ has no zero in $\cA[0,1)$, and it follows as in
the proof of Lemma~\ref{lem:Wronskian} that $h_*$ has local degree one at every point. Finally,
$\ph_{s_*}$ exchanges $h_*$ and $-3/h_*$, and therefore it fixes $h_*-3/h_*$. This function has a
simple pole at the origin, because $h_*$ has a simple zero there. It follows that it is
nonconstant, as desired.
\end{proof}

\begin{remark}\label{rem:four}
Since $h_*-3/h_*$ is fixed by every power of $\ph_{s_*}$, no iterate of $s_*$ is a rational
function by Theorem~\ref{thm:rational}. Moreover, the proof of Proposition~\ref{prop:fields}
applies to $h_*$ as well. It shows that, for every $m\ge1$,
\[
 \Inv{K}{\ph_{s_*}^{2m}}=K(h_*),\qquad \Inv{K}{\ph_{s_*}^{2m-1}}=K\bigl(h_*-\frac3{h_*}\bigr).
\]
This allows us to compare $s_*$ with the substitution $s$ of Theorem~\ref{thm:invariant} for $p=3$.
We claim that
$s_*$ and $s$ are not conjugate by an invertible overconvergent change of variable over $\Q_3$.
Indeed, let
$K=\Q_3$. Such a change of variable would identify the fields
$\Inv{K}{\ph_{s_*}^2}$ and $\Inv{K}{\ph_s^2}$ together with the involutions induced by $\ph_{s_*}$ and
$\ph_s$. But the fixed points of the involution $h_*\mapsto-3/h_*$ are defined over
$\Q_3(\sqrt{-3})$, while those of $h\mapsto1/(3h)$ are defined over $\Q_3(\sqrt3)$. These two
quadratic fields are different, because $-1$ is not a square in $\Q_3$.
\end{remark}
\end{appendices}


\section*{Acknowledgements}
The author would like to thank his supervisor Gergely Z\'abr\'adi for suggesting this problem and
helpful discussion. I also thank Xiangsen Qin and Ruichuan Zhang for discussion.

\section*{AI declaration}
The author wrote the paper and takes full responsibility for its contents. GPT-6 Astra and Claude
Opus 5.6 were used throughout the preparation of this paper including to develop and check
mathematical arguments and to suggest improvements to the exposition.

\phantomsection

\end{document}